\documentclass[12pt,a4paper]{article}
\usepackage[english]{babel}
\usepackage{graphicx}
\usepackage[svgnames]{xcolor}
\usepackage{indentfirst}
\usepackage[colorlinks=true,linkcolor=blue,citecolor=blue]{hyperref}
\usepackage{listings} 
\usepackage{amsmath, amsthm, amssymb, amsfonts}
\usepackage{mathrsfs}
\usepackage{bbm}
\usepackage{blkarray}
\usepackage{amsthm} 
\usepackage{graphicx,geometry}
\usepackage{enumitem}
\usepackage{subfig}
\usepackage{mathtools}
\usepackage{float}
\usepackage{lpic}
\usepackage{tikz}
\usetikzlibrary{decorations.pathreplacing}
\usepackage{dsfont}
\usetikzlibrary{math,patterns}
\makeatletter

\def\env@sqcases{%
  \let\@ifnextchar\new@ifnextchar
  \left\lbrack
  \def\arraystretch{1.2}%
  \array{@{}l@{\quad}l@{}}%
}
\makeatother

\usepackage{titlesec}

\ifdefined\IfSocketPlugExistsTF
  \IfSocketPlugExistsTF{build/column/outputbox}{floats-footnotes}
    {\AssignSocketPlug{build/column/outputbox}{floats-footnotes}}{}
\fi

\titleformat{\paragraph}
{\normalfont\normalsize\bfseries}{\theparagraph}{1em}{}
\titlespacing*{\paragraph}
{0pt}{3.25ex plus 1ex minus .2ex}{1.5ex plus .2ex}

\newtheorem{theorem}{Theorem}[section]
\newtheorem{lemma}[theorem]{Lemma}
\newtheorem{proposition}[theorem]{Proposition}

\newtheorem{theoremA}{Theorem}

\newtheorem{theoremB}[theoremA]{Theorem}

\theoremstyle{definition}
\newtheorem{definition}[theorem]{Definition}
\newtheorem{remark}[theorem]{Remark}
\newtheorem{example}[theorem]{Example}

\usepackage{wrapfig}
\usepackage{esint}

\newcommand{\R}{\mathbb{R}}

\newcommand{\BUC}{\mathrm{BUC}}
\newcommand{\norm}[1]{\left\|#1\right\|}
\newcommand{\abs}[1]{\left|#1\right|}
\newcommand{\E}{\mathbf{E}}
\newcommand{\X}{\Omega}
\newcommand{\linfty}{X}
\newcommand{\Ea}{\mathbf{E}_{1/2}}

\newcommand{\cbar}{\bar{c}}
\newcommand{\dmu}{\,d\mu}

\newcommand{\esssup}{\operatornamewithlimits{ess\,sup}}
\newcommand{\essinf}{\operatornamewithlimits{ess\,inf}}

\newcommand{\Z}{\mathbb{Z}}

\usepackage{todonotes} 
\usepackage{fullpage}

\usepackage[title]{appendix}

\usepackage{cite}

\begin{document}

\title{
A graphon model of gravitational fingering: well-posedness and infinite
propagating terraces
}

\author{Yu.~Petrova\thanks{Department of Mathematics, Institute of Mathematics
and Statistics, University of São Paulo (IME-USP), São Paulo, Brazil.
E-mail: \texttt{yulia.petrova@ime.usp.br}.}
\and
S.~Tikhomirov\thanks{Department of Mathematics, Institute of Mathematics
and Statistics, University of São Paulo (IME-USP), São Paulo, Brazil.
E-mail: \texttt{sergey.tikhomirov@ime.usp.br}.}
\and
Ya.~Efendiev\thanks{Department of Mathematics \& ISC, Texas A\&M University,
College Station, TX, USA. E-mail: \texttt{efendiev@math.tamu.edu}.}
}

\maketitle

\vspace{-20pt}

\begin{abstract}
We study gravitational fingering for two miscible fluids that move
in a family of vertical tubes and exchange mass between them. The aims of the
paper are threefold. First, we introduce a nonlocal model of gravitational
fingering on a graphon
for a measurable family
of tubes with transverse connections described by a connected graphon.
Second, we prove global well-posedness of the equivariant model, in which all
tubes interact in the same way. The
solution satisfies a maximum principle due to the upwind choice of the
transverse flux. Third, we show that the mixing zone can have a rich
structure: we construct propagating terraces, that is, consecutive traveling
waves separated by regions of constant intermediate concentrations. For two
tubes we recover the known terrace of two traveling waves, for $N$ tubes of
positive weight we obtain $N$ waves, and for a partition of the tubes into
infinitely many groups of positive weight we obtain infinitely many waves.

\end{abstract}



\setcounter{tocdepth}{2}
\tableofcontents

\section{Introduction}
\label{sec:introduction}

\begin{figure}[!b]
\centering
\input{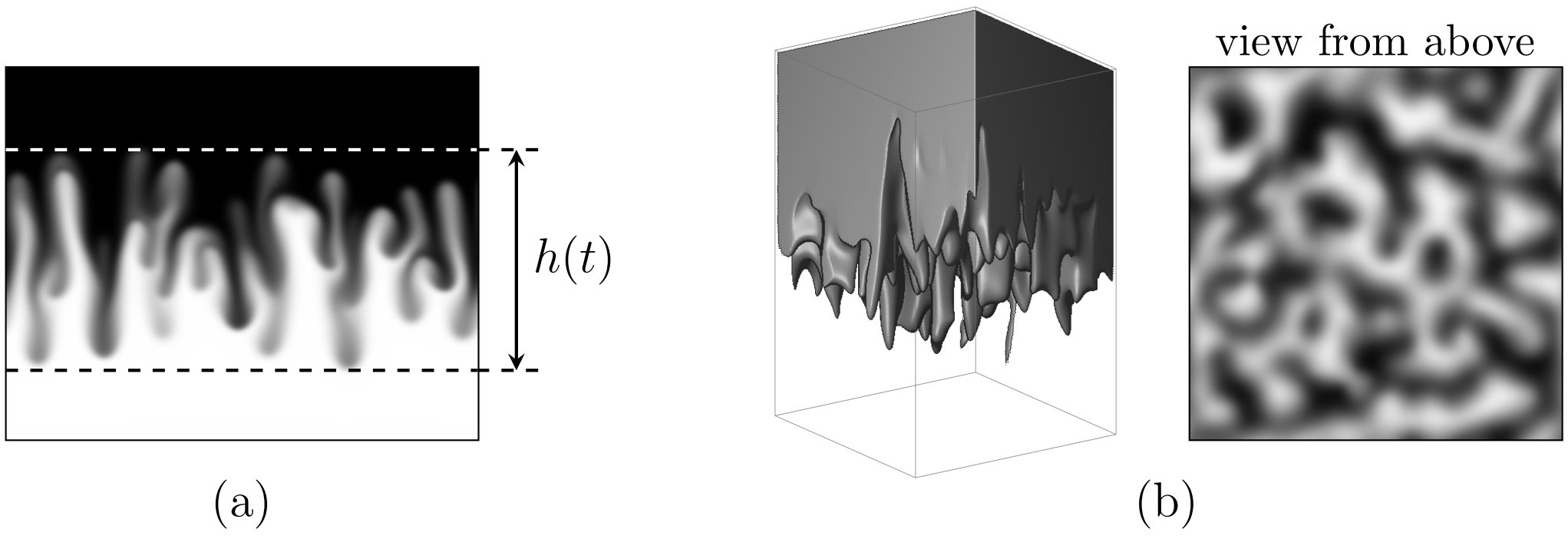}
\caption{Gravitational fingering in numerical solutions (black: heavier fluid;
white: lighter fluid). (a)~Planar IPM~\eqref{eq:intro-IPM}, with mixing-zone
height $h(t)$. (b)~Three-dimensional analogue: the region occupied by the
heavier fluid and a horizontal section.}
\label{fig:intro-fingering}
\end{figure}

In this paper we introduce and study a simplified semi-discrete model of gravitational
fingering, a phenomenon that occurs when a heavier fluid lies above a lighter
one in a porous medium. The interface between the two fluids is unstable:
fingers of the heavier fluid go down and fingers of the lighter fluid go up.
The region that they occupy is called the \emph{mixing zone}
(Figure~\ref{fig:intro-fingering}(a) in two dimensions,
Figure~\ref{fig:intro-fingering}(b) in three dimensions). In laboratory and
numerical experiments the vertical size $h(t)$ of this zone grows
approximately linearly in time at intermediate
times~\cite{Wooding-1969,Manickam-Homsy-1995,Boffetta-Borgnino-Musacchio-2020,
Boffetta-Musacchio-2022}.

For miscible fluids, a standard model of gravitational fingering is the
incompressible porous medium (IPM) equation, written here in two dimensions,
\begin{equation}
\label{eq:intro-IPM}
\begin{aligned}
\partial_t c+\operatorname{div}(\mathbf u\,c)&=\varepsilon\Delta c,\\
\operatorname{div}\mathbf u&=0,\\
\mathbf u&=-\nabla p-(0,c),
\end{aligned}
\end{equation}
in the strip $(x,y)\in[0,1]\times\R$, periodic in the horizontal variable $x$,
with $y$ directed upwards. Here $c$ is the concentration, equal to $1$ in the
heavier and to $-1$ in the lighter fluid, $\mathbf u=(w,u)$ is the velocity,
with horizontal component $w$ and vertical component $u$, and $p$ is the
pressure; the third equation is Darcy's law in the field of gravity.
The constant $\varepsilon\ge0$ is the diffusion coefficient.

Without diffusion, that is, for $\varepsilon=0$, the IPM equation has been
studied intensively.
Smooth solutions exist locally in time~\cite{Cordoba-Gancedo-Orive-2007}, and
globally near stable stratified states, where the lighter fluid lies above the
heavier one~\cite{Elgindi-2017,Castro-Cordoba-Lear-2019,
Bianchini-Crin-Barat-Paicu-2024}. There are solutions
whose derivatives grow without bound as $t\to\infty$, provided that they
remain smooth~\cite{Kiselev-Yao-2023}, and recently finite-time blow-up from
smooth initial data was shown, first for the IPM equation with a smooth
source~\cite{Cordoba-Martinez-Zoroa-2024,Alpoge-Buckmaster-Coiculescu-2026}
and then without a source on the torus~\cite{Dai-2026,Zheng-2026}. Weak solutions are not
unique~\cite{Cordoba-Faraco-Gancedo-2011}. In the unstable case, where the
heavier fluid lies above the lighter one, the growth of the mixing zone was
described by a relaxed problem~\cite{Otto99,Castro-Faraco-Gebhard-2025} and by weak solutions whose
mixing zone has size at most $4t$~\cite{Szekelyhidi-2012,Castro-Cordoba-Faraco-2021}.
With diffusion, $\varepsilon>0$, strong solutions exist globally and are
unique for sufficiently regular finite-energy initial data, in the whole space
and on the torus~\cite[the case $\alpha=2$]{Castro-Cordoba-Gancedo-Orive-2009}.

In this paper we consider the case $\varepsilon>0$ and focus on how the size
$h(t)$ of the mixing zone grows in time. The same question arises for viscous
fingering, when a less viscous fluid displaces a more viscous
one~\cite{Saffman-Taylor-1958}. There too the mixing zone grows approximately
linearly at intermediate times, in laboratory
experiments~\cite{Blackwell-Rayne-Terry-1959,Malhotra-Sharma-Lehman-2015} and
in numerical
simulations~\cite{Tan-Homsy-1988,Nijjer-Hewitt-Neufeld-2018,Bakharev-et-al-2022};
the speed of its growth is studied
in~\cite{Yortsos-Salin-2006,Booth-2010,Starkov-et-al-2023,Bakharev-et-al-2024,
Mendonca-et-al-2026}.
Viscous fingering plays an important role in petroleum
engineering~\cite{Homsy-1987,Lake-1989,Sorbie-1991}. It occurs both for
miscible fluids, such as oil and a
solvent~\cite{Koval-1963,Todd-Longstaff-1972} or a polymer solution and
water~\cite{Abdul-Hamid-Muggeridge-2018,Claridge-1978,Bakharev-et-al-2022},
and for immiscible ones, such as oil and
water~\cite{Bakharev-et-al-2020,Sorbie-et-al-2020}.
There the size of the mixing zone is of practical interest: in enhanced oil
recovery methods it affects the choice of the injection scheme, for example
how much polymer solution is injected ahead of the
water~\cite{Abdul-Hamid-Muggeridge-2018,Claridge-1978,Tikhomirov-et-al-2021,Bakharev-et-al-2023}.

Rigorous results on the size $h(t)$ of the mixing zone are few. Menon and
Otto~\cite{otto-menon-2005} gave upper bounds for its growth, valid for every
$\varepsilon>0$ (in dimension $2$ or $3$):
\begin{align*}
 h(t)&\le4t \tag*{(estimate for IPM)}\\
 h(t)&\le2t \tag*{(estimate for TFE)}
\end{align*}
for the IPM equation~\eqref{eq:intro-IPM} and for a reduced model, the
transverse flow equilibrium (TFE) model~\eqref{eq:intro-TFE}
below (see~\cite{otto-menon-2006} for the TFE model with a mobility that
depends on the concentration).\footnote{The bounds are written in the scaling $-1\le c\le1$ used
here; see~\cite{two-tubes-2025-SIMA}.}
Both bounds concern large $t$: the first follows from an energy estimate and
holds in an averaged sense, the second is pointwise.
Matching lower bounds have not been proved: the actual speed of growth of the
mixing zone has not been determined rigorously, even for the TFE model.

The TFE model assumes rapid horizontal pressure equilibration, so that
$p$ is independent of $x$ to leading order. Under the zero-flux condition
$\int_0^1u\,dx=0$, Darcy's law implies $\partial_yp=-\bar c$, yielding
\begin{equation}
\label{eq:intro-TFE}
\begin{aligned}
\partial_t c+\operatorname{div}(\mathbf u\,c)&=\varepsilon\Delta c,\\
\operatorname{div}\mathbf u&=0,\\
u&=\bar c-c,\qquad \bar c(y,t)=\int_0^1c(x,y,t)\,dx.
\end{aligned}
\end{equation}
Thus fluid descends where $c>\bar c$ and rises where $c<\bar c$.
The horizontal velocity is determined by incompressibility and
$\int_0^1w\,dx=0$, inherited from Darcy's law with periodic pressure.

Wooding~\cite{Wooding-1969} derived $u=\bar c-c$ for long, thin fingers;
in petroleum engineering this assumption is known as vertical
equilibrium~\cite{Yortsos-1995}.
Formally, TFE approximates IPM in narrow strips or when horizontal
permeability greatly exceeds vertical permeability;
see~\cite{Yortsos-1995} for viscous displacement and
\cite[Appendix~B]{two-tubes-2025-SIMA} for IPM.
Numerical comparisons for two-phase flow are given
in~\cite{Armiti-Juber-Rohde-2019}.
For IPM, this limit remains unproved. To our knowledge, such convergence
has been established only for two-phase Brinkman flow without gravity,
with additional regularizing terms in the saturation
equation~\cite{Armiti-Juber-2022}.

\begin{figure}[!b]
\centering
\begin{tikzpicture}[x=1cm,y=1cm,>=stealth]
\definecolor{trcol}{rgb}{0.70,0.13,0.13}
\colorlet{tubegray}{black!40}
\colorlet{lfaceX}{black!34}\colorlet{lfaceY}{black!58}\colorlet{lfaceB}{black!46}
\begin{scope}[shift={(1.9,1.15)}]
  \draw[gray,dashed] (0,1.0) ellipse[x radius=1.8,y radius=0.45];
  \draw[->,very thick,trcol] (1.787,0.945) arc[start angle=-7,end angle=43,x radius=1.8,y radius=0.45];
  \draw[<->,very thick,trcol] (0.761,1.408) arc[start angle=65,end angle=115,x radius=1.8,y radius=0.45];
  \draw[<-,very thick,trcol] (-1.316,1.307) arc[start angle=137,end angle=187,x radius=1.8,y radius=0.45];
    \fill[white] (0.888,0.364) rectangle ++(0.34,1.95);
    \fill[tubegray] (0.888,1.264) rectangle (1.228,2.314);
    \draw (0.888,0.364) rectangle ++(0.34,1.95);
    \fill[white] (-1.228,0.364) rectangle ++(0.34,1.95);
    \fill[tubegray] (-1.228,1.864) rectangle (-0.888,2.314);
    \draw (-1.228,0.364) rectangle ++(0.34,1.95);
    \fill[white] (-1.882,-0.139) rectangle ++(0.34,1.95);
    \fill[tubegray] (-1.882,0.961) rectangle (-1.542,1.811);
    \draw (-1.882,-0.139) rectangle ++(0.34,1.95);
    \fill[white] (1.542,-0.139) rectangle ++(0.34,1.95);
    \fill[tubegray] (1.542,1.211) rectangle (1.882,1.811);
    \draw (1.542,-0.139) rectangle ++(0.34,1.95);
    \fill[white] (-0.170,-0.450) rectangle ++(0.34,1.95);
    \fill[tubegray] (-0.170,0.200) rectangle (0.170,1.500);
    \draw (-0.170,-0.450) rectangle ++(0.34,1.95);
  \draw[<->,very thick,trcol] (0.343,0.558) arc[start angle=-79,end angle=-29,x radius=1.8,y radius=0.45];
  \draw[<->,very thick,trcol] (-1.574,0.782) arc[start angle=209,end angle=259,x radius=1.8,y radius=0.45];
  \node[below,font=\small] at (0.000,-0.450) {$1$};
  \node[below,font=\small] at (1.712,-0.139) {$2$};
  \node[below,font=\small] at (-1.712,-0.139) {$5$};
  \node[above,font=\small] at (1.058,2.314) {$3$};
  \node[above,font=\small] at (-1.058,2.314) {$4$};
\end{scope}
\begin{scope}[shift={(5.45,2.40)}]
  \foreach \k in {0,...,4} \coordinate (v\k) at ({-90+72*\k}:1.10);
  \draw[very thick,trcol] (v0) -- (v1) -- (v2) -- (v3) -- (v4) -- cycle;
  \foreach \k in {0,...,4} \fill (v\k) circle (2.3pt);
  \node[below,font=\small] at (v0) {$1$};
  \node[right,font=\small] at (v1) {$2$};
  \node[left,font=\small] at (v4) {$5$};
  \node[right,font=\small] at (v2) {$3$};
  \node[left,font=\small] at (v3) {$4$};
\end{scope}
\node[font=\small] at (5.45,0.45) {cycle};
\node[font=\small] at (5.45,3.8) {view from above};
\node at (3.4,-0.6) {(a)};
\begin{scope}[shift={(7.60,-0.05)}]
\input{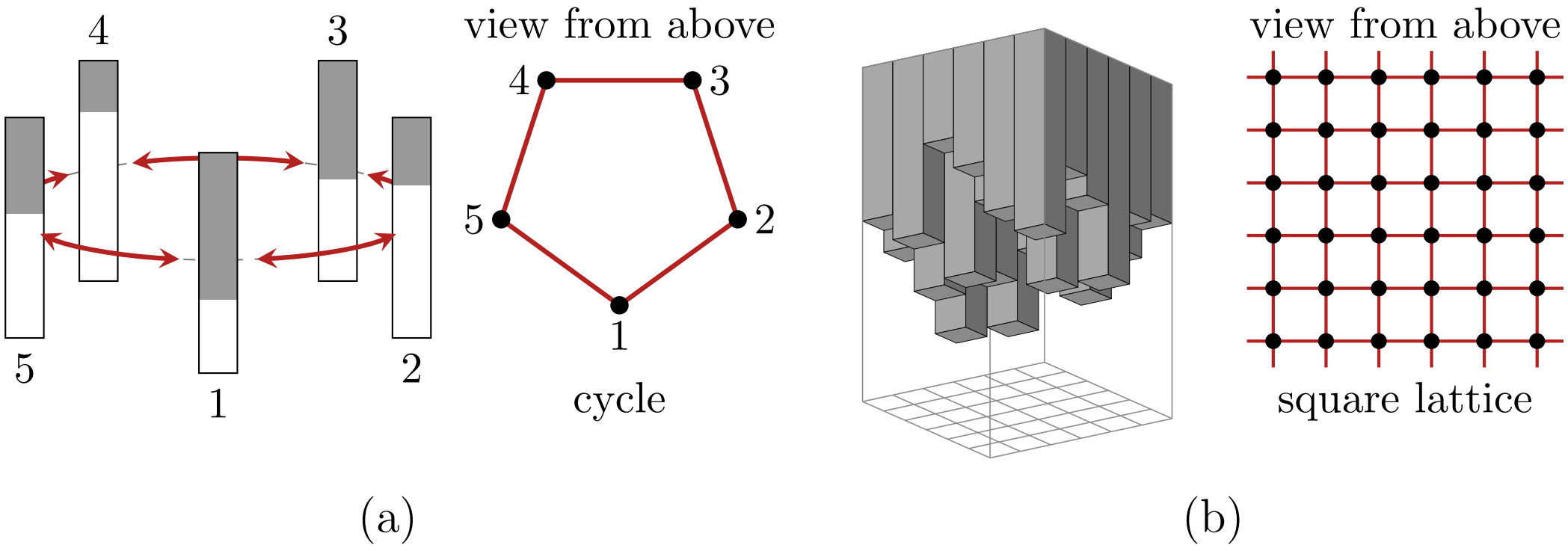}
\end{scope}
\begin{scope}[shift={(11.00,0.75)}]
\draw[thick,trcol] (0,0.233) -- (2.800,0.233) (0.233,0) -- (0.233,2.800) (0,0.700) -- (2.800,0.700) (0.700,0) -- (0.700,2.800) (0,1.167) -- (2.800,1.167) (1.167,0) -- (1.167,2.800) (0,1.633) -- (2.800,1.633) (1.633,0) -- (1.633,2.800) (0,2.100) -- (2.800,2.100) (2.100,0) -- (2.100,2.800) (0,2.567) -- (2.800,2.567) (2.567,0) -- (2.567,2.800);
\fill (0.233,0.233) circle (2.0pt);
\fill (0.233,0.700) circle (2.0pt);
\fill (0.233,1.167) circle (2.0pt);
\fill (0.233,1.633) circle (2.0pt);
\fill (0.233,2.100) circle (2.0pt);
\fill (0.233,2.567) circle (2.0pt);
\fill (0.700,0.233) circle (2.0pt);
\fill (0.700,0.700) circle (2.0pt);
\fill (0.700,1.167) circle (2.0pt);
\fill (0.700,1.633) circle (2.0pt);
\fill (0.700,2.100) circle (2.0pt);
\fill (0.700,2.567) circle (2.0pt);
\fill (1.167,0.233) circle (2.0pt);
\fill (1.167,0.700) circle (2.0pt);
\fill (1.167,1.167) circle (2.0pt);
\fill (1.167,1.633) circle (2.0pt);
\fill (1.167,2.100) circle (2.0pt);
\fill (1.167,2.567) circle (2.0pt);
\fill (1.633,0.233) circle (2.0pt);
\fill (1.633,0.700) circle (2.0pt);
\fill (1.633,1.167) circle (2.0pt);
\fill (1.633,1.633) circle (2.0pt);
\fill (1.633,2.100) circle (2.0pt);
\fill (1.633,2.567) circle (2.0pt);
\fill (2.100,0.233) circle (2.0pt);
\fill (2.100,0.700) circle (2.0pt);
\fill (2.100,1.167) circle (2.0pt);
\fill (2.100,1.633) circle (2.0pt);
\fill (2.100,2.100) circle (2.0pt);
\fill (2.100,2.567) circle (2.0pt);
\fill (2.567,0.233) circle (2.0pt);
\fill (2.567,0.700) circle (2.0pt);
\fill (2.567,1.167) circle (2.0pt);
\fill (2.567,1.633) circle (2.0pt);
\fill (2.567,2.100) circle (2.0pt);
\fill (2.567,2.567) circle (2.0pt);
\end{scope}
\node[font=\small] at (12.40,0.45) {square lattice};
\node[font=\small] at (12.40,3.8) {view from above};
\node at (10.70,-0.6) {(b)};
\end{tikzpicture}
\caption{The semi-discrete model (schematic). (a)~$N$ vertical tubes on a
circle, drawn for $N=5$: each tube exchanges fluid with its two neighbors
(arrows), and the graph of these connections is a cycle. (b)~Three-dimensional
analogue: tubes on a square lattice; each vertex is a tube, connected to its
four neighbors.}
\label{fig:intro-model}
\end{figure}

The fingers in Figure~\ref{fig:intro-fingering}(a) elongate much faster in the
vertical direction than in the horizontal one. This suggests a further
simplification: we discretize in the horizontal direction only and keep the
vertical variable $y$ continuous, so that the strip is replaced by $N$
vertical tubes (Figure~\ref{fig:intro-model}(a)). Concentration is transported
and diffuses along each tube. Fluid exchanged between neighboring tubes
carries the concentration of the tube it leaves (an \emph{upwind} exchange).
Nearest-neighbor connections on the periodic strip form a cycle.
This model, in an IPM and a TFE
version, was formulated in~\cite{n-tubes-2024-Oberwolfach}.
In three dimensions the same construction gives tubes on a square lattice
(Figure~\ref{fig:intro-model}(b)).

For such semi-discrete models one can look for traveling waves; their speeds
give the rate at which the two fluids spread in the model.
Intertube exchange produces intermediate concentrations that can slow the
fingers~\cite[Section~1.1 and Appendix~C]{two-tubes-2025-SIMA}.
Related models arise in stratified reservoirs~\cite{Zapata-Lake-1981,Yortsos-1995},
combustion~\cite{DaMota-Schecter-2006} and foam
flow~\cite{Castrillon-Vasquez-et-al-2022,Castrillon-Vasquez-et-al-2024} in
layered porous media,
and multilane traffic~\cite{Holden-Risebro-2019}.

\begin{figure}[!b]
\centering
\input{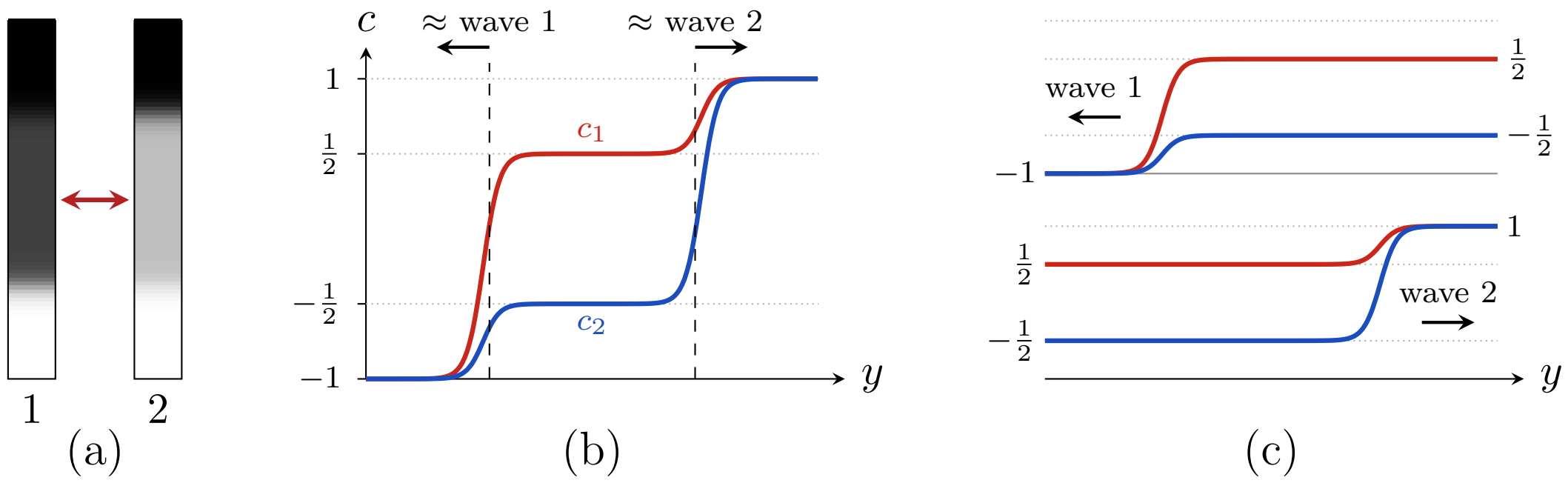}
\caption{(a)~Two tubes (black: $c=1$, the heavier fluid; white: $c=-1$, the
lighter fluid). (b)~A solution at a fixed time: the concentrations $c_1$,
$c_2$ in the two tubes. (c)~The propagating terrace is not a solution but two
traveling waves, each defined for all $y$; the solution in~(b) is close to
wave~1 on the left and to wave~2 on the right.}
\label{fig:intro-two-tubes}
\end{figure}

The two-tube model describes a simple fingering pattern: the heavier fluid
moves down in one tube, while the lighter fluid moves up in the other
(Figure~\ref{fig:intro-two-tubes}(a)). Two traveling waves were proved to exist
for the TFE model, and for the IPM model when the tubes are sufficiently
close; the two IPM waves converge to the two TFE waves as the distance between
the tubes tends to
zero~\cite[Theorems~2.2 and~2.4]{two-tubes-2025-SIMA}. Numerical simulations further
suggest that solutions approach these waves for typical initial
data~\cite{two-tubes-2025-SIMA}.

A sequence of traveling waves separated by constant states is called a
\emph{propagating terrace} (Figure~\ref{fig:intro-two-tubes}(c)). For scalar
reaction--diffusion equations,
terraces describe transitions through intermediate stationary
states~\cite{DGM-terraces-2014,giletti2020,giletti2022}.
Propagating terraces and related sequences of fronts appear
in~\cite{Risler-2016,Girardin-Lam-2019,Scheel-2017}.
Related notions have been studied under the names of minimal
decompositions~\cite{fife-mcleod-1977}, stacked
fronts~\cite{Iida-Lui-Ninomiya-2011}, wave
trains~\cite{RTV-1996}, and minimal systems of
waves~\cite[Section~I.1.5]{VVV-1994}.
These notions need not have identical definitions. Here we use the term
\emph{propagating terrace} in the sense of Definition~\ref{def:cascade}.

We study a substantially more general TFE model than the two-tube model
and prove that it admits terraces consisting of infinitely many
traveling waves. Such infinite terraces are uncommon in the
reaction--diffusion literature and provide a way to describe much more
complex fingering patterns.

We formulate this generalization as a \emph{TFE model on a graphon}, allowing
finitely or infinitely many tubes. For finitely many tubes, their connections
form a weighted graph, with edge weights specifying the conductances. More
generally, the tubes are labeled by the points of a probability space, and a
symmetric nonnegative kernel $K(x_1,x_2)$, called a \emph{graphon}, specifies
the conductance between them~\cite{Lovasz2012,Janson2013,Medvedev2014}.
We ask two questions:
\begin{enumerate}[label=\textup{(Q\arabic*)},itemsep=1pt,topsep=7pt]
\item \emph{Is the Cauchy problem for the TFE model on a graphon well posed?}
\item \emph{How many waves can a propagating terrace have, and how fast does
it spread?}
\end{enumerate}

We answer these questions in the case when the graphon $K$ is constant; for
finitely many tubes this is the complete graph
(Figure~\ref{fig:intro-complete-graphs}).
The main results are global well-posedness with a maximum principle
(Theorem~\ref{thm:A}), which answers~(Q1), and the existence of propagating terraces
with one traveling wave for each group of an ordered partition of the tubes,
in particular of terraces of infinitely many waves (Theorem~\ref{thm:B}), which
answers~(Q2).

The paper is organized as follows.
Section~\ref{sec:model-main-results} presents the equivariant TFE model and
states the main results: global well-posedness (Theorem~\ref{thm:A}) and the existence
of propagating terraces, also with infinitely many waves (Theorem~\ref{thm:B}).
Section~\ref{sec:model} formulates the IPM model on
a graphon, derives its formal TFE limit, and states the solvability of the
transverse-flux equation (Theorem~\ref{thm:graphon-flux-solvability}).
Section~\ref{sec:gwp} proves Theorem~\ref{thm:A}. Section~\ref{sec:TW-TFE-main} proves
Theorem~\ref{thm:B} and studies the properties of the terraces, with two numerical
examples in Subsection~\ref{sec:examples}. Appendix~\ref{app:graphon-flux}
proves Theorem~\ref{thm:graphon-flux-solvability}.

\section{The model and main results}
\label{sec:model-main-results}

\begin{figure}[!b]
\centering
\begin{tikzpicture}[x=1cm,y=1cm,scale=0.9,>=stealth]
\definecolor{trcol}{rgb}{0.70,0.13,0.13}
\begin{scope}[shift={(1.2,1.25)}]
  \foreach \k in {0,1} \coordinate (a\k) at ({180*\k}:0.95);
  \draw[thick,trcol] (a0) -- (a1);
  \foreach \k in {0,1} \fill (a\k) circle (2.3pt);
\end{scope}
\node[font=\small] at (1.2,-0.45) {$N=2$};
\begin{scope}[shift={(3.9,1.25)}]
  \foreach \k in {0,1,2} \coordinate (b\k) at ({-90+120*\k}:0.95);
  \foreach \a/\b in {0/1,0/2,1/2} \draw[thick,trcol] (b\a) -- (b\b);
  \foreach \k in {0,1,2} \fill (b\k) circle (2.3pt);
\end{scope}
\node[font=\small] at (3.9,-0.45) {$N=3$};
\begin{scope}[shift={(6.6,1.25)}]
  \foreach \k in {0,...,3} \coordinate (c\k) at ({45+90*\k}:0.95);
  \foreach \a/\b in {0/1,0/2,0/3,1/2,1/3,2/3} \draw[thick,trcol] (c\a) -- (c\b);
  \foreach \k in {0,...,3} \fill (c\k) circle (2.3pt);
\end{scope}
\node[font=\small] at (6.6,-0.45) {$N=4$};
\begin{scope}[shift={(9.3,1.25)}]
  \foreach \k in {0,...,4} \coordinate (d\k) at ({-90+72*\k}:0.95);
  \foreach \a/\b in {0/1,0/2,0/3,0/4,1/2,1/3,1/4,2/3,2/4,3/4} \draw[thick,trcol] (d\a) -- (d\b);
  \foreach \k in {0,...,4} \fill (d\k) circle (2.3pt);
\end{scope}
\node[font=\small] at (9.3,-0.45) {$N=5$};
\node at (10.95,1.25) {$\cdots$};
\fill[black!25] (12.6,0.15) rectangle (14.8,2.35);
\draw (12.6,0.15) rectangle (14.8,2.35);
\node at (13.7,1.25) {$K\equiv\kappa$};
\node[above,font=\small] at (13.7,2.35) {$x_1$};
\node[left,font=\small] at (12.6,1.25) {$x_2$};
\node[font=\small] at (13.7,-0.45) {continuum of tubes};
\end{tikzpicture}
\caption{Examples of semi-discretizations in the variable $x$ to which
Theorems~\ref{thm:A} and~\ref{thm:B} apply: every pair of tubes is connected. The
complete graph with $N=2,3,4,5$ tubes; a continuum of tubes with the constant
graphon $K\equiv\kappa$.}
\label{fig:intro-complete-graphs}
\end{figure}
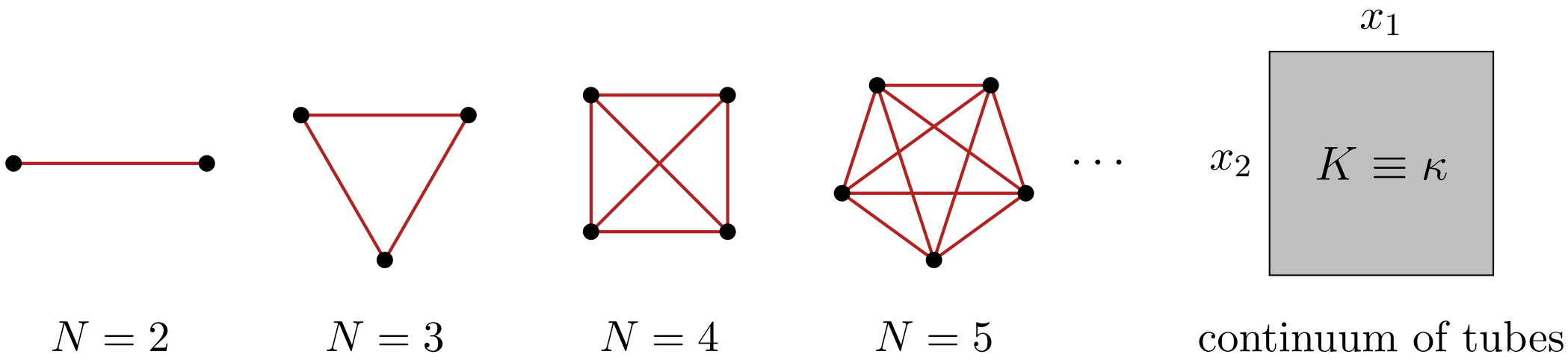

Consider tubes labeled by the points $x$ of a probability space
$(\X,\mathscr{F},\mu)$;
the label $x$ takes the place of the horizontal coordinate
of~\eqref{eq:intro-IPM}. We call $x$, and $x_1$, $x_2$ when two tubes are
involved, the \emph{tube variables}. The measure $\mu$ gives the weights of
the tubes, that is, their shares of the total cross-section, and
$y\in\R$ is the vertical coordinate. The unknown is the concentration
$c(x,y,t)$, equal to $1$ in the heavier fluid and to $-1$ in the lighter one. A
symmetric nonnegative kernel $K(x_1,x_2)$, the graphon, gives the conductance
of the connection between the tubes $x_1$ and $x_2$, as a density with respect
to $\mu\otimes\mu$: for finitely many tubes of weights $\mu_i$, the
conductance between the tubes $i$ and $j$ is $\mu_i\mu_jK(i,j)$. For the cycle of
Figure~\ref{fig:intro-model}(a), $K$ vanishes except for neighboring tubes;
for the complete graph with tubes of equal weight, $K$ is a positive
constant (Figure~\ref{fig:intro-complete-graphs}). This setting
contains two tubes, $N$ tubes with arbitrary weights, a countable family of
tubes and a continuum of tubes in the same notation. It needs no order,
distance or smooth structure on the set of tubes.

In Section~\ref{sec:model} we formulate an IPM model for tubes on a graphon
and pass formally to the limit in which the transverse connections become
short. In the limit the vertical velocity is $u=\bar c-c$, as
in~\eqref{eq:intro-TFE}, and the flux between the tubes is found from the
concentration by solving a linear equation on the tube space. We prove that
this equation has a unique bounded solution if the graphon is bounded and
connected and the total conductance of every tube is bounded away from zero
(Theorem~\ref{thm:graphon-flux-solvability}). This closes the TFE model on
such graphons; see~\eqref{eq:TFE-general-problem}. The passage to the limit
itself is formal: we do not prove convergence of solutions of the IPM model.

For constant conductance, $K\equiv\kappa>0$, the flux is explicit, and the
model reads
\begin{subequations}
\label{eq:intro-TFE-graphon}
\begin{align}
&\partial_t c
 +\underbrace{\partial_y(uc)\vphantom{\int_\X}}_{\substack{\text{vertical}\\ \text{transport}}}
 -\underbrace{\partial_{yy}^2c\vphantom{\int_\X}}_{\mathclap{\text{diffusion}}}
 =-\underbrace{\int_\X\bigl[w^+(x,x_2)\,c(x)+w^-(x,x_2)\,c(x_2)\bigr]\,d\mu(x_2)}_{\text{exchange between the tubes}},
\label{eq:intro-TFE-graphon-concentration}\\[2pt]
&\partial_yu(x)+\int_\X w(x,x_2)\,d\mu(x_2)=0,
\label{eq:intro-TFE-graphon-incompressibility}\\
&u=\bar c-c,\qquad \bar c=\int_\X c\,d\mu,\qquad
 w(x_1,x_2)=\partial_yc(x_1)-\partial_yc(x_2),
\label{eq:intro-TFE-graphon-velocity-flux}
\end{align}
\end{subequations}
where $w^+=\max\{0,w\}$ and $w^-=\min\{0,w\}$, and the variables $y,t$ are
omitted.
System~\eqref{eq:intro-TFE-graphon} is the counterpart of the TFE
model~\eqref{eq:intro-TFE}, line by line. The horizontal velocity $w$ becomes
the flux $w(x_1,x_2)$ from tube $x_1$ to tube $x_2$.
\begin{itemize}
\item[\eqref{eq:intro-TFE-graphon-concentration}] The horizontal part $\partial_x(wc)$ of the
transport becomes the exchange term. The use of $w^{\pm}$ means that the flux
carries the concentration of the tube that it leaves, as in an upwind
finite-volume scheme~\cite{Eymard-Gallouet-Herbin-2000}. Diffusion acts only
along the tubes; there is no diffusion between the tubes. Its positive
coefficient can be normalized to $1$: if $c$
solves~\eqref{eq:intro-TFE-graphon} with $\varepsilon\partial_{yy}^2c$ in
place of $\partial_{yy}^2c$, then $c(x,\varepsilon y,\varepsilon t)$
solves~\eqref{eq:intro-TFE-graphon}.
\item[\eqref{eq:intro-TFE-graphon-incompressibility}] In the incompressibility condition
$\partial_xw+\partial_yu=0$, the horizontal divergence $\partial_xw$ becomes
the total flux $\int_\X w(x,x_2)\,d\mu(x_2)$ out of tube $x$.
\item[\eqref{eq:intro-TFE-graphon-velocity-flux}] The law $u=\bar c-c$ keeps its form; the horizontal
average is replaced by the average $\bar c=\int_\X c\,d\mu$ over the tube
space. The formula for $w$ holds for constant conductance: it is given by the
transverse Darcy law in the TFE limit and incompressibility
(Subsection~\ref{subsec:TFE-graphon-limit}). Its integral over $x_2$ is
$\partial_y(c-\bar c)=-\partial_yu$, so this flux
satisfies~\eqref{eq:intro-TFE-graphon-incompressibility}.
\end{itemize}
The equations do not depend on $\kappa$,
and they do not change under measure-preserving relabelings of the tubes: all
tubes interact in the same way. We call this case \emph{equivariant}.
For $N$ tubes of weights $\mu_1,\dots,\mu_N$ the integrals are sums:
$\bar c=\sum_j\mu_jc_j$, and the exchange term of tube $i$ is
$-\sum_j\mu_j\bigl(w_{ij}^+c_i+w_{ij}^-c_j\bigr)$ with
$w_{ij}=\partial_yc_i-\partial_yc_j$. For two tubes of equal weight this is
the two-tubes TFE model of~\cite{two-tubes-2025-SIMA}. For three tubes of
equal weight it is the three-tubes TFE model
of~\cite{n-tubes-2024-Oberwolfach}, since the cycle with three vertices is
the complete graph. All the results below
concern the equivariant
model~\eqref{eq:intro-TFE-graphon}, that is, for finitely many tubes, the
complete graph; a general graphon appears only in Section~\ref{sec:model}.

We now state the two main results.
We denote by $\BUC^1(\R;L^\infty(\X,\mu))$ the space of bounded uniformly
continuous functions $f\colon\R\to L^\infty(\X,\mu)$ that have a bounded
uniformly continuous strong derivative. Such
functions are regular in $y$ and only bounded and measurable in $x$. In
Theorem~\ref{thm:A}, solutions of~\eqref{eq:intro-TFE-graphon} are understood in the mild sense, through the
Duhamel formula for the heat semigroup (Definition~\ref{def:mild}).

\begin{theoremA}[global well-posedness and maximum principle]\label{thm:A}
Let $(\X,\mu)$ be a probability space and let
$c_0\in\BUC^1(\R;L^\infty(\X,\mu))$. Then system~\eqref{eq:intro-TFE-graphon}
has a unique global mild solution
$c\in C\bigl([0,\infty);\BUC^1(\R;L^\infty(\X,\mu))\bigr)$ with $c(0)=c_0$.
Moreover:
\begin{enumerate}[label=\textup{(\roman*)},itemsep=1pt,topsep=3pt]
\item if $a\le c_0\le b$ for some constants $a\le b$, then $a\le c(t)\le b$
for all $t\ge0$;
\item the norm of $c(t)$ in $\BUC^1(\R;L^\infty(\X,\mu))$ is bounded
uniformly in $t\ge0$;
\item on every bounded time interval, the solution depends Lipschitz
continuously on $c_0$ in the norm of $\BUC^1(\R;L^\infty(\X,\mu))$, on bounded
sets of initial data.
\end{enumerate}
\end{theoremA}

Theorem~\ref{thm:A} is proved in Section~\ref{sec:gwp}, where it is restated as
Theorem~\ref{thm:global}. The proof combines local heat-semigroup
theory, a maximum principle obtained from a
Nagumo tangency condition established using the upwind exchange, and a
uniform bound on the vertical derivative.

For the wave profiles, we use $\BUC^2(\R;L^\infty(\X,\mu))$, the space of
functions whose values and first two strong $L^\infty$-valued derivatives
are bounded and uniformly continuous in the profile variable $\xi$.
For background on traveling waves,
see~\cite[Section~8.6]{Dafermos-2005}, \cite[Section~5.4]{Henry-1981},
\cite[Chapter~24]{smoller2012shock} and~\cite{VVV-1994}.

\begin{definition}\label{def:traveling-wave}
A \emph{traveling wave} of speed $v\in\R$ connecting $g^-$ to $g^+$, where
$g^-,g^+\in L^\infty(\X,\mu)$ and $g^-\ne g^+$, is a profile
$\tilde g\in\BUC^2(\R;L^\infty(\X,\mu))$ such that
\[
 g(x,y,t)=\tilde g(x,y-vt)
\]
satisfies~\eqref{eq:intro-TFE-graphon} for every $y\in\R$ and $t\ge0$, with
derivatives taken strongly in $L^\infty(\X,\mu)$, and
$\tilde g(\cdot,\xi)\to g^\mp$ in $L^\infty(\X,\mu)$ as
$\xi\to\mp\infty$.
We write $g^-\xrightarrow{TW}g^+$ for this connection.
\end{definition}

Such a wave is a classical solution of~\eqref{eq:intro-TFE-graphon}.
By~\cite[Corollary~4.2.2]{Pazy} it satisfies the Duhamel
formula~\eqref{eq:duhamel}, and so it is the mild solution of
Theorem~\ref{thm:A} with initial datum~$\tilde g$.

\begin{definition}\label{def:cascade}
Let $I\subset\mathbb Z$ be a nonempty interval of integers, finite or
infinite. A family of traveling waves $(\tilde g_k,v_k)_{k\in I}$ with end
states $g_k^\pm$ is a \emph{propagating terrace} (or simply a \emph{terrace})
if
\[
 v_k<v_{k+1},\qquad g_k^+=g_{k+1}^-
 \quad\text{whenever } k,k+1\in I.
\]
Let $1\le p\le\infty$ and $g^-,g^+\in L^\infty(\X,\mu)$. The terrace
\emph{connects $g^-$ to $g^+$ in the $L^p$ sense} if
\begin{itemize}
 \item when $\ell:=\inf I$ is finite, $g^-=g_\ell^-$; when $\inf I=-\infty$,
       $g_k^-\to g^-$ in $L^p(\mu)$ as $k\to-\infty$;
 \item when $r:=\sup I$ is finite, $g^+=g_r^+$; when $\sup I=\infty$,
       $g_k^+\to g^+$ in $L^p(\mu)$ as $k\to\infty$.
\end{itemize}
If $I$ is finite, no limit is involved, and we say simply that the terrace
connects $g^-$ to $g^+$.
\end{definition}

Inside each wave the limits as $\xi\to\pm\infty$ are taken in
$L^\infty(\X,\mu)$. Along an infinite terrace this is too strong: for the
waves of Theorem~\ref{thm:B}(ii),
\[
 \norm{g_k^+-1}_{L^\infty(\X,\mu)}\to1\quad\text{as } k\to+\infty,
 \qquad
 \norm{g_k^-+1}_{L^\infty(\X,\mu)}\to1\quad\text{as } k\to-\infty,
\]
because for every $k$ a set of tubes of positive measure is
still far from the final state. For $p<\infty$ the norm of $L^p(\X,\mu)$
weighs the tubes by their cross-sections, so convergence in $L^p$ means that
the share of such tubes tends to zero.

\begin{theoremB}[propagating terraces]\label{thm:B}
Let $I=\{1,\ldots,N\}$ with $N\ge2$, or $I=\Z$, and let $\{E_k\}_{k\in I}$ be
a partition of $\X$ into measurable sets of positive measure
$\mu_k:=\mu(E_k)$. Denote
\begin{equation}\label{eq:Ck}
A_k:=\bigcup_{i\in I,\ i\le k}E_i,\quad a_k:=\mu(A_k),\quad
C_k(x):=
\begin{cases}
a_k,&x\in A_k,\\
a_k-1,&x\in\X\setminus A_k, 
\end{cases} 
\qquad k\in I
\end{equation}
and, if $I$ is finite, $a_0:=0$ and $C_0:=-1$.
Then for every $k\in I$ there exists a traveling wave $TW_k$
of~\eqref{eq:intro-TFE-graphon} of speed $v_k$ connecting $C_{k-1}$ to
$C_k$. The speeds satisfy $v_k<v_{k+1}$ whenever
$k,k+1\in I$, so these waves form a propagating terrace, which connects
$-1$ to $1$ in the $L^p$ sense for every $1\le p<\infty$. Moreover:
\begin{enumerate}[label=\textup{(\roman*)},itemsep=1pt,topsep=3pt]
\item if $I=\{1,\ldots,N\}$, the terrace consists of $N$ waves,
\[
 -1=C_0\xrightarrow{TW_1}C_1\xrightarrow{TW_2}\cdots\xrightarrow{TW_N}C_N=1,
 \qquad v_N-v_1=1-\tfrac12(\mu_1+\mu_N);
\]
\item if $I=\Z$, the terrace consists of infinitely many waves,
\[
 \cdots\xrightarrow{TW_{k-1}}C_{k-1}\xrightarrow{\,TW_k\,}C_k
 \xrightarrow{TW_{k+1}}C_{k+1}\xrightarrow{TW_{k+2}}\cdots,
 \qquad v_k\to\pm\tfrac12\ \text{ as } k\to\pm\infty.
\]
\end{enumerate}
\end{theoremB}

For two tubes of equal weight, Theorem~\ref{thm:B} recovers the terrace
of~\cite{two-tubes-2025-SIMA}. The key elements in the construction of an infinite terrace are
special traveling waves of a three-tube model
(Lemma~\ref{lem:three-tube-transition}). 
The full proof of Theorem~\ref{thm:B} is presented in
Subsection~\ref{sec:cascade-construction}.

The spreading rate determined by these speeds is $1-1/N$ for $N$ tubes
of equal weight and $1$ for a bi-infinite terrace.
The terrace connecting $-1$ to $1$ is not unique: Theorem~\ref{thm:B} gives one
for every ordered partition of the tubes.
Theorem~\ref{thm:B} constructs families of exact traveling waves with matching
intermediate states; it does not establish convergence of solutions of
the Cauchy problem to these terraces. The existence of other terraces,
their stability and the selection by initial data remain open.

For scalar reaction--diffusion equations $u_t=u_{yy}+f(u)$, infinite
terraces are included in the framework of minimal systems of waves developed
in~\cite{Volpert-1989,VVV-1994}, and their asymptotic dynamics were further
studied in~\cite{polacik2017,polacik2020}. The intermediate stationary
states are zeros of~$f$, so an infinite terrace requires infinitely many
such zeros. In the scalar case such a terrace can have infinitely many
fronts only if their speeds accumulate at zero: in the minimal propagating
terrace of~\cite[Section~2.1]{polacik2020}, the speeds tend to zero along
every infinite sequence of fronts ordered by their
values~\cite[Proposition~2.12(i)]{polacik2020}.

In Theorem~\ref{thm:B}, the intermediate states $C_k$ are functions of the tube
variable and depend on the ordered partition. Each group of tubes has its
own wave; for $I=\Z$, the resulting terrace has neither a first nor a last
wave, and the speeds tend to $-\tfrac12$ as $k\to-\infty$ and to
$\tfrac12$ as $k\to+\infty$.
A related recent construction gives an infinite sequence of shocks for a
system of two conservation laws~\cite{PSM-2026}.

\begin{figure}[!b]
\centering
\input{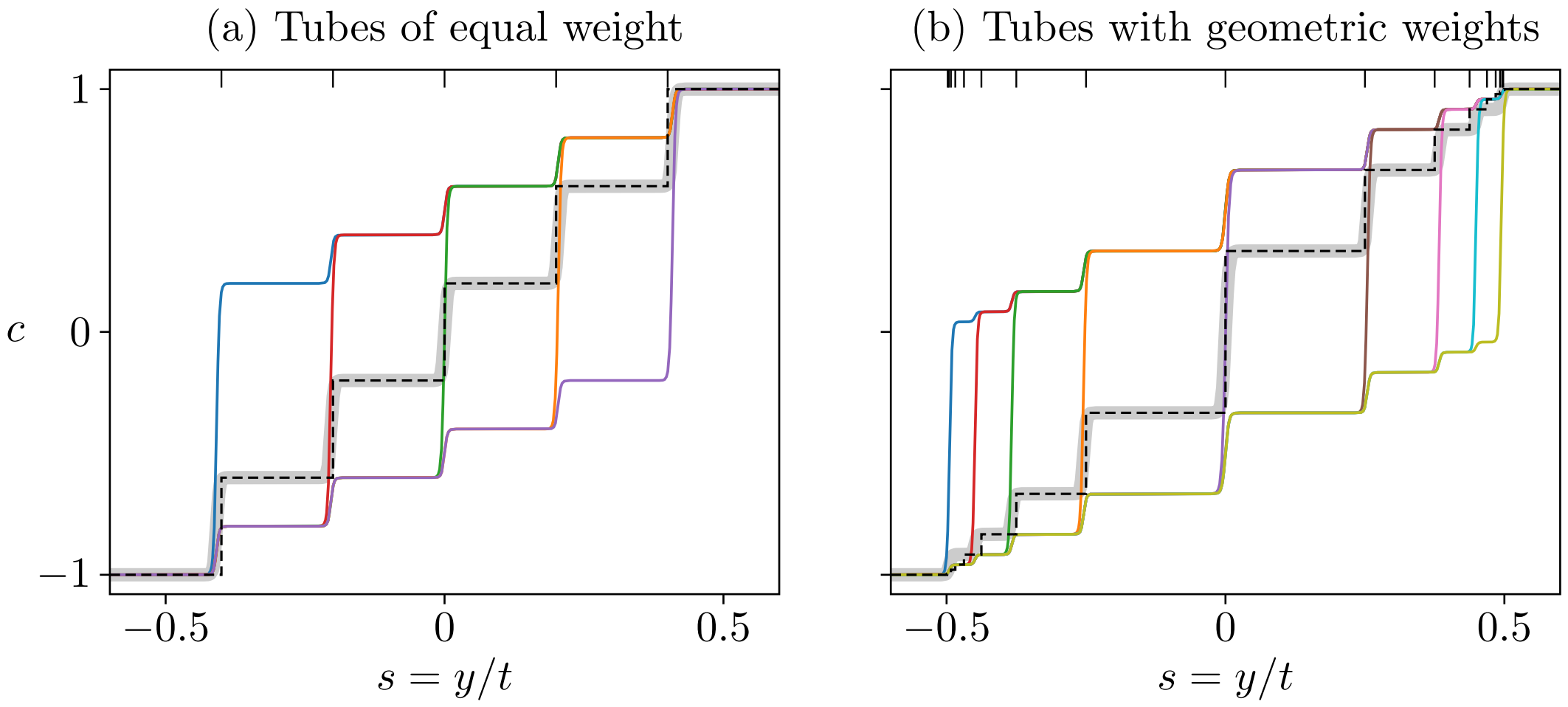}
\caption{Numerical solutions of Examples~\ref{ex:equal-tubes}
and~\ref{ex:geometric} at $t=1000$, plotted against $s=y/t$. (a)~$N=5$ tubes
of equal weight. (b)~Geometric weights with $q=\tfrac12$, computed for nine
tubes (Subsection~\ref{sec:examples}) and compared with the infinite terrace.
Colored: the concentrations in the tubes; grey: their average; dashed: the
averages of the states $C_k$ of Theorem~\ref{thm:B}, placed between the speeds $v_k$;
marks on the upper edge: the speeds $v_k$.}
\label{fig:intro-cascade}
\end{figure}

In Subsection~\ref{sec:examples} we consider two examples: $N$ tubes of
equal weight, and infinitely many tubes with the geometric weights
$\mu_k=\frac{1-q}{1+q}\,q^{|k|}$, $k\in\Z$, where $0<q<1$. The numerical
simulations suggest convergence of solutions of the Cauchy problem to a
terrace of Theorem~\ref{thm:B} for the initial data considered
(Figure~\ref{fig:intro-cascade}).

\section{TFE--type model on a measurable space}
\label{sec:model}

Let $(\X,\mu)$ be a probability space labeling vertical tubes, with vertical
coordinate $y\in\R$. We formulate the IPM--tubes model on a graphon in
Subsection~\ref{subsec:IPM-graphon}. Subsection~\ref{subsec:TFE-graphon-limit}
derives its formal transverse flow equilibrium (TFE) limit, states the general
evolution problem, and recovers the equivariant model~\eqref{eq:intro-TFE-graphon}.
We establish the transverse-flux closure in
Subsection~\ref{subsec:graphon-flux-solvability}. The subsequent analysis
concerns the equivariant model.

\subsection{IPM--tubes model on a graphon}
\label{subsec:IPM-graphon}

We first formulate an incompressible porous medium (IPM) tubes model on a
weighted measurable network, generalizing the two-tubes model
of~\cite{two-tubes-2025-SIMA} and the model with $N$ tubes on a cycle
of~\cite{n-tubes-2024-Oberwolfach}.
The measure $\mu$ describes the relative cross-sectional weights of the tubes.
In particular, for a finite collection $\X=\{x_1,\ldots,x_N\}$, the weight of
tube $i$ is $\mu_i:=\mu(\{x_i\})>0$, with $\sum_i \mu_i=1$.
The edges carry two prescribed symmetric measurable functions
\[
l,\nu:\X\times\X\longrightarrow[0,\infty).
\]
Here $l(x_1,x_2)$ is the distance between the tubes, interpreted as the length
of their transverse connection, and $\nu(x_1,x_2)$ describes the cross-sectional
size of that connection per unit vertical length.
The value $\nu(x_1,x_2)=0$ means that the corresponding connection is absent; we
require $l(x_1,x_2)>0$ whenever $\nu(x_1,x_2)>0$.
Only the ratio $\nu/l$ enters the equations below; it is the conductance $K$
of Section~\ref{sec:model-main-results}, the graphon.
The functions $l$ and $\nu$ remain arbitrary prescribed data, independent of $y$
and $t$; no metric structure on $\X$ or special form of either kernel is
assumed.

We specify the normalization of the edge sections relative to the vertex
weights.
All connection sections are measured relative to the same reference area as the
tube weights.
The kernel $\nu$ is a section density with respect to $\mu\otimes\mu$: for
disjoint measurable families of tubes $A,B\subset\X$, their total connection
section is
\[
\int_A\int_B \nu(x_1,x_2)\,d\mu(x_2)\,d\mu(x_1).
\]
Thus, in the finite case, the section of the connection between tubes $i$ and
$j$ is $\sigma_{ij}=\mu_i\mu_j\nu(x_i,x_j)$.
Conversely, any prescribed symmetric sections $\sigma_{ij}\geq0$ are represented
by $\nu(x_i,x_j)=\sigma_{ij}/(\mu_i\mu_j)$.

The unknowns are the concentration $c(x,y,t)$, the vertical velocity $u(x,y,t)$,
the pressure $p(x,y,t)$, and the transverse volume flux density
$w(x_1,x_2,y,t)$.
The sign convention is that $w(x_1,x_2,y,t)>0$ corresponds to flow from tube
$x_1$ to tube $x_2$.
We write Darcy's law in the normalized form
\begin{align}
u(x,y,t)&=-\partial_y p(x,y,t)-c(x,y,t),
\label{eq:IPM-graphon-darcy-y}\\
w(x_1,x_2,y,t)&=
\frac{\nu(x_1,x_2)}{l(x_1,x_2)}
\bigl(p(x_1,y,t)-p(x_2,y,t)\bigr).\notag
\end{align}
We interpret $\nu/l = 0$ on the set $\{\nu=0\}$.
In particular, $w$ vanishes on absent connections and satisfies
$
w(x_2,x_1,y,t)=-w(x_1,x_2,y,t).
$
The incompressibility condition is
\begin{equation*}
\partial_y u(x,y,t)+
\int_\X w(x,x_2,y,t)\,d\mu(x_2)=0.
\end{equation*}

We retain diffusion in the vertical direction, with diffusion coefficient
normalized to one, and use the upstream concentration for transport through each
transverse connection.
The concentration balance is then
\begin{equation}
\partial_t c
+\partial_y(uc)
-\partial_{yy}^2 c
=-\int_\X \Big[
w^+(x,x_2,y,t)c(x,y,t)
+w^-(x,x_2,y,t)c(x_2,y,t)
\Big]\,d\mu(x_2),
\label{eq:IPM-graphon-concentration}
\end{equation}
where $w^+=\max\{0,w\}$ and $w^-=\min\{0,w\}$.
Thus an outgoing flux carries the concentration of tube $x$, whereas an incoming
flux carries the concentration of the neighboring tube.
We suppress the common variables $y,t$ inside integrals over the tube
variables and differences between tubes when convenient.

In order to study equations~\eqref{eq:IPM-graphon-darcy-y}--\eqref{eq:IPM-graphon-concentration} we need to supplement them
with initial concentration $c(x,y,0)=c_0(x,y)$ and
behaviour at $y\to\pm\infty$. This would constitute the IPM-tubes problem on
the graphon. In present paper we do not study properties of IPM system and leave those details for further research. For corresponding condition in TFE problem see Remark \ref{rem:TFE-boundary}.

For clarity, in the finite case write $c_i=c(x_i,y,t)$, $u_i=u(x_i,y,t)$,
$p_i=p(x_i,y,t)$ and $l_{ij}=l(x_i,x_j)$.
The volume flux through a connection is
\[
Q_{ij}:=\mu_i\mu_j w(x_i,x_j,y,t)
=\frac{\sigma_{ij}}{l_{ij}}(p_i-p_j),
\qquad Q_{ji}=-Q_{ij},
\]
with $Q_{ij}=0$ when $\sigma_{ij}=0$.
Multiplying the balance equations by $\mu_i$ gives
\begin{align*}
\mu_i\partial_y u_i+\sum_j Q_{ij}&=0,\\
\mu_i\bigl(\partial_t c_i+\partial_y(u_ic_i)-\partial_{yy}^2c_i\bigr)
&=-\sum_j\bigl(Q_{ij}^+c_i+Q_{ij}^-c_j\bigr).
\end{align*}
These are the volume and concentration balances for tubes of weights $\mu_i$
connected by sections $\sigma_{ij}$.

As before
$
\bar c(y,t):=\int_\X c(x,y,t)\,d\mu(x).
$
Antisymmetry of $w$ implies that the transverse exchanges cancel upon
integration over $\X$.
Consequently, whenever these integrations and differentiations are justified,
\[
\partial_y\int_\X u\,d\mu=0,
\qquad
\partial_t\bar c+\partial_y\int_\X uc\,d\mu
=\partial_{yy}^2\bar c.
\]
For the closed system with zero total vertical flux, the first identity is
supplemented by $\int_\X u\,d\mu=0$.
Averaging~\eqref{eq:IPM-graphon-darcy-y} then yields $\partial_y\bar p=-\bar c$.
The formal equilibrium limit relating this IPM formulation to a graphon TFE
model is described in Subsection~\ref{subsec:TFE-graphon-limit}.

\subsection{Formal derivation of the TFE model}
\label{subsec:TFE-graphon-limit}

We derive the limiting flow relations, state the general graphon TFE
problem, and recover its equivariant specialization.

We keep the tube weights $\mu$ and the connection sections $\nu$ fixed and
shorten all transverse connections by setting
\[
l_\eta(x_1,x_2)=\eta l(x_1,x_2),
\qquad \eta>0.
\]
Write
\begin{equation}
K(x_1,x_2):=\frac{\nu(x_1,x_2)}{l(x_1,x_2)},
\qquad
(\mathcal L_K f)(x):=
\int_\X K(x,x_2)\bigl(f(x)-f(x_2)\bigr)\,d\mu(x_2),
\label{eq:graphon-laplacian-definition}
\end{equation}
with the same convention $K=0$ on $\{\nu=0\}$ as in
Subsection~\ref{subsec:IPM-graphon}.
Thus $\mathcal L_K$ is the weighted graphon Laplacian, wherever the integral is
defined.
At this formal stage, $K$ is arbitrary; for bounded conductances, the function
spaces on which $\mathcal L_K$ acts are specified in
Subsection~\ref{subsec:graphon-flux-solvability}.

The scaled IPM system is obtained from
\eqref{eq:IPM-graphon-darcy-y}--\eqref{eq:IPM-graphon-concentration} by
replacing the transverse Darcy law with
\begin{equation}
w_\eta(x_1,x_2)=
\frac{K(x_1,x_2)}{\eta}
\bigl(p_\eta(x_1)-p_\eta(x_2)\bigr).
\label{eq:IPM-scaled-darcy-transverse}
\end{equation}
For this formal derivation, we impose zero total vertical flux,
$\int_\X u_\eta(x,y,t)\,d\mu(x)=0$.
Only the transverse conductance is multiplied by $\eta^{-1}$;
the tube weights, time scale, and vertical diffusion coefficient are unchanged.
Substituting the scaled transverse law and
$u_\eta=-\partial_y p_\eta-c_\eta$ into incompressibility
gives the pressure equation
\begin{equation}
\mathcal L_K p_\eta
=\eta\bigl(\partial_{yy}^2p_\eta+\partial_yc_\eta\bigr).
\label{eq:IPM-scaled-pressure}
\end{equation}

\begin{definition}
\label{def:connected-graphon}
The graphon $K$ is \emph{connected} if, for every measurable $A\subset\X$ with
$0<\mu(A)<1$,
\[
\int_A\int_{\X\setminus A}K(x_1,x_2)\,d\mu(x_2)\,d\mu(x_1)>0.
\]
Thus every partition into two families of positive measure has a connection of
positive total conductance.
\end{definition}

\begin{lemma}
\label{lem:graphon-connected-functions}
The graphon $K$ is connected in the sense of
Definition~\ref{def:connected-graphon} if and only if, for every measurable
function $h:\X\to\R$,
\begin{equation}
K(x_1,x_2)\bigl(h(x_1)-h(x_2)\bigr)=0
\quad\text{for $(\mu\otimes\mu)$-a.e.\ pair}\quad
\Longrightarrow\quad h\text{ is constant $\mu$-a.e.}
\label{eq:graphon-connected-functions}
\end{equation}
\end{lemma}

\begin{proof}
If $h$ is not almost everywhere constant, some set $A=\{h>a\}$ has measure
strictly between zero and one.
The edge condition~\eqref{eq:graphon-connected-functions} forces $K=0$ almost
everywhere across this cut, contradicting connectedness.
Conversely, a zero-conductance cut gives the nonconstant solution
$h=\mathbf{1}_A$.
\end{proof}

For the limit calculation, we assume that the graphon is connected.
As $\eta\to0^+$, we look formally for limits
\[
c_\eta(x,y,t)\longrightarrow c_{\mathrm{TFE}}(x,y,t),
\qquad
u_\eta(x,y,t)\longrightarrow u_{\mathrm{TFE}}(x,y,t),
\]
with a finite transverse flux and a leading pressure limit $p_0$.
We concentrate on the pressure relations that determine the limiting flow.
Multiplying~\eqref{eq:IPM-scaled-darcy-transverse} by $\eta$ and passing
formally to the leading order gives 
\begin{equation*}
K(x_1,x_2)\bigl(p_0(x_1,y,t)-p_0(x_2,y,t)\bigr)=0
\quad\text{for $(\mu\otimes\mu)$-a.e.\ $(x_1,x_2)$}.
\end{equation*}
By~\eqref{eq:graphon-connected-functions}, the leading pressure is independent
of the tube label $x$.
We therefore write it as $p_0=p_0(y,t)$ and seek the expansion
\begin{equation}
p_\eta(x,y,t)
=p_0(y,t)+\eta q(x,y,t)+o(\eta).
\label{eq:IPM-pressure-expansion}
\end{equation}
This formal expansion is assumed compatible with differentiation in $y$
and with the weighted graphon integrals.
Substitution into~\eqref{eq:IPM-scaled-darcy-transverse} gives the limiting
flux
\[
w_{\mathrm{TFE}}(x_1,x_2,y,t)
=K(x_1,x_2)\bigl(q(x_1,y,t)-q(x_2,y,t)\bigr).
\]
The vertical Darcy law~\eqref{eq:IPM-graphon-darcy-y} implies
$
u_{\mathrm{TFE}}(x,y,t)
=-\partial_y p_0(y,t)-c_{\mathrm{TFE}}(x,y,t).
$
Averaging over $\X$ and using zero total vertical flux and $\mu(\X)=1$, we
obtain
$
\partial_y p_0(y,t)=-\bar c_{\mathrm{TFE}}(y,t).
$
Consequently, $u_{\mathrm{TFE}}=\bar c_{\mathrm{TFE}}-c_{\mathrm{TFE}}$.

Finally, since $p_0$ is independent of $x$, we have $\mathcal L_Kp_0=0$.
Substituting~\eqref{eq:IPM-pressure-expansion}
into~\eqref{eq:IPM-scaled-pressure} and comparing the terms of order
$\eta$ gives
\begin{equation}
\mathcal L_K q
=\partial_{yy}^2p_0+\partial_yc_{\mathrm{TFE}}
=\partial_y(c_{\mathrm{TFE}}-\bar c_{\mathrm{TFE}}).
\label{eq:TFE-graphon-corrector-general}
\end{equation}
Introduce the centered corrector $\tilde{q}:=q-\bar q$.
This normalization gives zero $\mu$-mean and leaves all transverse
differences, hence the flux and $\mathcal L_K q$, unchanged.
For a finite connected network, the corrector equation with this normalization
determines $\tilde{q}$ uniquely.
For a general measurable kernel, its solvability in the chosen function class
requires separate analysis.
The present calculation motivates the TFE model and does not establish
convergence of the IPM solutions.

Together with the concentration balance, these relations yield the graphon
TFE model. We drop the subscript TFE and write $c,u,w$ for the limiting
variables. For both problems below, we prescribe
$
c_0\in\BUC^1\bigl(\R;L^\infty(\X,\mu)\bigr)
$.

\textbf{General graphon.} Let
$
d_K(x):=\int_\X K(x,x_2)\,d\mu(x_2)
$
be the total transverse conductance of tube $x$. We assume that the
prescribed conductance is independent of $y,t$ and satisfies
\begin{equation}
\begin{gathered}
K\in L^\infty(\X^2,\mu\otimes\mu),\qquad K\ge0,\qquad
K(x_1,x_2)=K(x_2,x_1),\\
K\text{ is connected (Def.~\ref{def:connected-graphon})},\qquad
\operatorname*{ess\,inf}_{x\in\X}d_K(x)>0.
\end{gathered}
\label{cond:graphon-conductance}
\end{equation}
The \emph{graphon TFE problem} is
\begin{subequations}
\label{eq:TFE-general-problem}
\begin{align}
&\partial_t c+\partial_y(uc)-\partial_{yy}^2c
=-\int_\X\bigl[w^+(x,x_2)c(x)+w^-(x,x_2)c(x_2)\bigr]\,d\mu(x_2),
\label{eq:TFE-general-concentration}\\
&u(x,y,t)=\bar c(y,t)-c(x,y,t),
\label{eq:TFE-general-velocity}\\
&\begin{aligned}
w(x_1,x_2,y,t)&=K(x_1,x_2)\bigl(\tilde{q}(x_1,y,t)-\tilde{q}(x_2,y,t)\bigr),\\
&\int_\X\tilde{q}(x,y,t)\,d\mu(x)=0,
\end{aligned}
\label{eq:TFE-general-flux}\\
&\partial_yu(x,y,t)+\int_\X w(x,x_2,y,t)\,d\mu(x_2)=0,
\label{eq:TFE-general-incompressibility}\\
&c(x,y,0)=c_0(x,y).
\label{eq:TFE-general-initial}
\end{align}
\end{subequations}
The evolution equations hold for $y\in\R$, $t>0$, and almost everywhere in the
tube variables.
The solvability of the transverse flux relation is established in
Subsection~\ref{subsec:graphon-flux-solvability}.

\textbf{Equivariant graphon.}
Recall from Section~\ref{sec:model-main-results} that the
constant-conductance case $K(x_1,x_2)\equiv\kappa>0$ is called equivariant.
Since $\mathcal L_K\tilde{q}=\kappa\tilde{q}$ for a mean-zero corrector,
\eqref{eq:TFE-graphon-corrector-general} gives
\[
\tilde{q}(x,y,t)=\frac{1}{\kappa}\partial_y\bigl(c(x,y,t)-\bar c(y,t)\bigr).
\]
Substituting this corrector into~\eqref{eq:TFE-general-flux} gives the flux
formula in~\eqref{eq:intro-TFE-graphon-velocity-flux}. Thus the
\emph{equivariant TFE problem} is precisely system~\eqref{eq:intro-TFE-graphon},
supplemented with the initial condition $c(x,y,0)=c_0(x,y)$.
The velocity and flux relations imply the incompressibility
condition~\eqref{eq:intro-TFE-graphon-incompressibility} and zero total vertical flux.
In particular, the evolution of $c$ and the fields $u,w$ are independent of
$\kappa$.
The term \emph{equivariant} reflects invariance under measure-preserving
relabelings of $\X$, with the initial concentration relabeled in the same way.
The results in the following sections concern this equivariant problem;
its precise mild-solution formulation is given in
Definition~\ref{def:mild} in Section~\ref{sec:wp}.

\subsection{Existence and uniqueness of the transverse flux}
\label{subsec:graphon-flux-solvability}

In this subsection we establish existence and uniqueness of the transverse flux in
\eqref{eq:TFE-general-problem}. For $2\le p\le\infty$, write
\[
L^p_0(\mu):=\left\{g\in L^p(\X,\mu):\int_\X g\,d\mu=0\right\}.
\]

For bounded symmetric $K$, formula~\eqref{eq:graphon-laplacian-definition}
defines a bounded linear operator
\begin{equation}
\mathcal L_K :L^p(\mu)\longrightarrow L^p_0(\mu), \quad \|\mathcal L_Kf\|_{L^p(\mu)}
\le 2\|K\|_{L^\infty(\mu\otimes\mu)}\|f\|_{L^p(\mu)},\qquad 2\le p\le\infty.
\label{eq:graphon-laplacian-spaces}
\end{equation}
Indeed, $\mathcal L_Kf=d_Kf-\int_\X K(\cdot,x_2)f(x_2)\,d\mu(x_2)$, and each
term has $L^p$ norm at most $\|K\|_{L^\infty}\|f\|_{L^p}$, using $\mu(\X)=1$ and
$\|f\|_{L^1}\le\|f\|_{L^p}$.
Symmetry of $K$ and Fubini's theorem give $\int_\X\mathcal L_Kf\,d\mu=0$, which
explains the mean-zero codomain.
These operators agree on their common domains, and we use the same symbol
$\mathcal L_K$ for all of them and for their restrictions to $L^p_0(\mu)$.
In particular, the operator on $L^\infty(\mu)$ is the restriction of the
operator on $L^2(\mu)$, with its range viewed in $L^\infty_0(\mu)$.

\begin{theorem}
\label{thm:graphon-flux-solvability}
Assume that the prescribed conductance satisfies~\eqref{cond:graphon-conductance}.
Then for every $g\in L^\infty_0(\mu)$, there is a unique pair
$\tilde{q}\in L^\infty_0(\mu)$ and $w\in L^\infty(\X^2,\mu\otimes\mu)$
satisfying, almost everywhere,
\begin{equation}
w(x_1,x_2)=K(x_1,x_2)\bigl(\tilde{q}(x_1)-\tilde{q}(x_2)\bigr),
\qquad
\int_\X w(x,x_2)\,d\mu(x_2)=g(x).
\label{eq:graphon-transverse-flow}
\end{equation}
The solution depends linearly and continuously on $g$: for a constant $C_K$
independent of~$g$,
\[
\|\tilde{q}\|_{L^\infty(\mu)}+\|w\|_{L^\infty(\mu\otimes\mu)}
\le C_K\|g\|_{L^\infty(\mu)}.
\]
\end{theorem}

The proof is given in Appendix~\ref{app:graphon-flux}, which is based on classical Fredholm alternative argument, with the main emphasis that we need $L^{\infty}$ version instead of $L^2$.

Under the assumptions of Theorem~\ref{thm:graphon-flux-solvability}, whenever
$c$ has a strong $L^\infty$ derivative in $y$, the function
$g=\partial_y(c-\bar c)$ belongs to $L^\infty_0(\mu)$.
Applying the theorem with this $g$ uniquely determines the mean-zero
corrector $\tilde q$ and the bounded transverse flux $w$.
Thus~\eqref{eq:TFE-general-problem} is a closed evolution problem for $c$.

\section{Proof of Theorem~\ref{thm:A}: global well-posedness}\label{sec:gwp}\label{sec:wp}

This section proves Theorem~\ref{thm:A}. Theorem~\ref{thm:global} restates it in the
notation of this section.
Subsection~\ref{subsec:wp-setting} introduces the function spaces, the heat
semigroup and mild solutions, states Theorem~\ref{thm:global} and gives the
scheme of its proof. Subsection~\ref{sec:B-properties} collects the
properties of the nonlinear term. Subsection~\ref{sec:wp-main} proves local
well-posedness (Theorem~\ref{thm:local}), and Subsection~\ref{sec:mp} proves
the maximum principle (Theorem~\ref{thm:mp}).
Subsection~\ref{subsec:wp-global-proof} derives a uniform bound of vertical derivative
(Lemma~\ref{lem:apriori}) and completes the proof of
Theorem~\ref{thm:global}.

\subsection{Functional setting, mild solutions and global well-posedness}
\label{subsec:wp-setting}

Recall from Section~\ref{sec:model-main-results} that the tube variables
$x$, $x_1$, $x_2$ are points of the probability space
$(\X, \mathscr{F}, \mu)$.
Denote
\[
  \begin{aligned}
    \linfty &:= L^\infty(\X,\mu),
    &\quad X_2 &:= L^\infty(\X\times\X,\mu\otimes\mu),
    \vphantom{\sup_{y\in\R}} \\ 
    \E &:= \BUC(\R; \linfty),
    &\quad \norm{f}_\E &:= \sup_{y\in\R}\norm{f(y)}_\linfty, \\
    \Ea &:= \BUC^1(\R; \linfty),
    &\quad \norm{f}_{{\Ea}} &:= \norm{f}_\E + \norm{\partial_y f}_\E,
  \end{aligned}
\]
where $\partial_y f$ denotes the strong $\linfty$-valued derivative and $\BUC(\R;\linfty)$ denotes the space of bounded, uniformly continuous
functions $f:\R\to\linfty$.

A real number is identified with the constant function on $\X$ or
$\X\times\X$. The mean operator $f\mapsto\bar f$, with the notation of
Subsection~\ref{subsec:IPM-graphon}, is a positive linear map
$\linfty\to\R$ of norm one. For $g\in X_2$, the scalar partial
integral $x\mapsto\int_\X g(x,x_2)\dmu(x_2)$, defined for almost every $x$,
gives a positive linear map $X_2\to\linfty$ of norm one; in particular,
\begin{equation}
  \left\|\int_\X g(\cdot,x_2)\dmu(x_2)\right\|_\linfty
  \le\norm g_{X_2}.
  \label{eq:transverse-integral-bound}
\end{equation}
Regarding $f(x)$ or $f(x_2)$ as a function on $\X\times\X$ defines
norm-preserving linear maps $\linfty\to X_2$.
Identities in the tube variables hold almost everywhere for every fixed
$y$, with the exceptional null set allowed to depend on $y$.
Integrals over the tube variables are scalar Lebesgue integrals.
The following lemma is an immediate consequence of boundedness and linearity.

\begin{lemma}
\label{lem:bounded-operators}
Let $Y,Z$ be Banach spaces and $\Lambda\colon Y\to Z$ a bounded linear
operator. Its pointwise action, $(\Lambda f)(y):=\Lambda(f(y))$, defines
bounded linear maps
$\Lambda\colon\BUC(\R;Y)\to\BUC(\R;Z)$ and
$\Lambda\colon\BUC^1(\R;Y)\to\BUC^1(\R;Z)$,
each with the same operator norm as $\Lambda\colon Y\to Z$.
For $f\in\BUC^1(\R;Y)$ holds
$
  \partial_y(\Lambda f)=\Lambda(\partial_y f).
$

\end{lemma}

We define the operator
$A = \partial_{yy}\colon D(A)\to\E$ with domain
$
D(A) := \BUC^2(\R; \linfty)
$
and the nonlinear map $B\colon\Ea\to\E$, $B(c) = B_1(c) + B_2(c)$:
\begin{align}
  B_1(c)(x,y) &:= -\partial_y\bigl[(\cbar(y)-c(x,y))\, c(x,y)\bigr],
  \label{eq:B1}\\
  B_2(c)(x,y) &:=
  \int_{\X}\bigl[-w^+(x,x_2,y)\,c(x,y)
    - w^-(x,x_2,y)\,c(x_2,y)\bigr]\dmu(x_2),
  \label{eq:B2}
\end{align}
with $w(x,x_2,y)=\partial_yc(x,y)-\partial_yc(x_2,y)$ as in
\eqref{eq:intro-TFE-graphon-velocity-flux}.
Here $B_2(c)$ is the exchange term in~\eqref{eq:intro-TFE-graphon-concentration},
written without $t$. System~\eqref{eq:intro-TFE-graphon}, with initial condition
$c(0)=c_0$, takes the abstract form (Cauchy problem):
\begin{equation}
  \partial_t c(t) = A\,c(t) + B(c(t)), \qquad c(0) = c_0.
  \label{eq:abstract}
\end{equation}
Here $A$ is the square of the generator $\partial_y$ of the translation group
on $\E$, and therefore it generates a $C_0$-semigroup on $\E$, given by
convolution with the Gaussian kernel \cite{ABHN}; this is the heat semigroup
$T(t)$ of \eqref{eq:Tt} (see Proposition~\ref{prop:semigroup}).
Solutions of \eqref{eq:abstract} are understood in the mild sense (see Section \ref{sec:mild}).

\subsubsection{Heat semigroup, mild solutions and the Duhamel formula}
\label{sec:mild}

The heat semigroup $T(t)\colon\E\to\E$, $t\ge0$, is defined by the
Gaussian convolution:
\begin{equation}
  (T(t)f)(y) := \int_\R G_t(y-z)\,f(z)\,dz \;\in \linfty,
  \qquad
  G_t(z) := \frac{1}{\sqrt{4\pi t}}\,e^{-z^2/4t},
  \label{eq:Tt}
\end{equation}
where the integral is a Bochner integral in $\linfty$
(Lemma~\ref{lem:integrals}), and $T(0)f = f$.

The integrals in the heat and Duhamel formulas have the form
$\int_D\rho(z)\,g(z)\,dz$, with a scalar weight $\rho$ and a bounded continuous
function $g$ with values in one of the spaces $\linfty$, $X_2$, $\E$, $\Ea$.
The weight may be unbounded; this covers the integrable singularity of the
$\Ea$-valued Duhamel integrand. The following lemma collects the properties
of Bochner integrals used below; see \cite[Chapter~II]{Diestel-Uhl},
\cite[Section~1.1]{ABHN} and \cite[Section~1.2]{HNVW}.

\begin{lemma}\label{lem:integrals}
Let $Y$ be a Banach space, $D\subseteq\R$ an interval, $g\colon D\to Y$ bounded
and continuous, and $\rho\in L^1(D)$. Then $\rho g$ is Bochner integrable: $g$ is continuous, hence strongly measurable, and
$\norm{\rho g}_Y\le|\rho|\sup_D\norm g_Y$ is integrable), and the following
properties hold.
\begin{enumerate}[label=(\alph*),itemsep=1pt]
  \item \textup{(norm bound, \cite[Theorem~1.1.4]{ABHN})}
    \[
      \Bigl\lVert\int_D\rho\,g\,dz\Bigr\rVert_Y
      \le\int_D|\rho(z)|\,\norm{g(z)}_Y\,dz
      \le\norm{\rho}_{L^1}\sup_{z\in D}\norm{g(z)}_Y .
    \]
  \item \textup{(linearity, \cite[Section~1.1]{ABHN})}
    The integral is linear in $g$ and in $\rho$ and additive under splitting
    $D$ at finitely many points; for a constant $g\equiv v\in Y$,
    \[
      \int_D\rho\,v\,dz=\Bigl(\int_D\rho\,dz\Bigr)v .
    \]
  \item\label{it:operator-integrals}
    \textup{(bounded operators, \cite[Proposition~1.1.6]{ABHN})}
    Let $Z$ be a Banach space and $\Lambda\colon Y\to Z$ a bounded linear
    operator. For any Bochner-integrable $h\colon D\to Y$, the function
    $\Lambda h$ is Bochner integrable and
    \begin{equation}
      \Lambda\left(\int_D h(s)\,ds\right)
      =\int_D\Lambda h(s)\,ds.
      \label{eq:operator-integral}
    \end{equation}
  \item \textup{(translation and reflection, \cite[Proposition~1.2.6]{HNVW})}
    For $D=\R$,
    \[
      \int_\R\rho(z)\,g(z)\,dz=\int_\R\rho(a+\epsilon z')\,g(a+\epsilon z')\,dz' ,
      \qquad a\in\R,\ \epsilon=\pm1 .
    \]
  \item \textup{(fundamental theorem of calculus, \cite[Proposition~1.2.3]{ABHN})}
    If $g\in C^1([a,b];Y)$, then
    $
      g(b)-g(a)=\int_a^bg'(s)\,ds .
    $
\end{enumerate}
\end{lemma}

The following proposition collects the properties of the heat semigroup
$T(t)$. They are direct consequences of
the theory of Bochner convolution and strongly continuous semigroups on
Banach spaces in \cite{ABHN}, \cite[Chapter~1]{Pazy}, \cite[Chapter~II]{Engel-Nagel}.

\begin{proposition}
\label{prop:semigroup}
The family $\{T(t)\}_{t\ge0}$ defined by \eqref{eq:Tt}
satisfies the following properties.
\begin{enumerate}
  \item[\textnormal{(S1)}] \textbf{Semigroup law:}
    $T(t_1+t_2) = T(t_2)\,T(t_1)$ on $\E$
    for all $t_1, t_2 \ge 0$.
  \item[\textnormal{(S2)}] \textbf{Strong continuity:}
    $\norm{T(t)f - f}_\E \to 0$ as $t \to 0^+$
    for all $f \in \E$.
  \item[\textnormal{(S3)}] \textbf{Contraction:}
    $\norm{T(t)f}_\E \le \norm{f}_\E$ for all $t \ge 0$.
  \item[\textnormal{(S4)}] \textbf{Smoothing estimate:}
    There exists a constant $C_0>0$ such that, for every $f \in \E$ and
    $t > 0$, $T(t)f \in \Ea$ and
    \begin{equation}
        \norm{\partial_y T(t)f}_\E
        \le \frac{C_0}{\sqrt{t}}\,\norm{f}_\E,
        \qquad 
        \norm{T(t)f}_{{\Ea}}
        \le \left(1 + \frac{C_0}{\sqrt{t}}\right)\norm{f}_\E.
      \label{eq:smoothing}
    \end{equation}
  \item[\textnormal{(S5)}] \textbf{Invariance of $\Ea$:}
    For every $f\in\Ea$ and every $t\ge0$ one has 
    \begin{equation}
      T(t)f\in\Ea,
      \qquad
      \partial_y\bigl(T(t)f\bigr)=T(t)\,\partial_yf,
      \qquad
      \norm{T(t)f}_{\Ea}\le\norm{f}_{\Ea}.
      \label{eq:T-on-Ehalf}
    \end{equation}
    Moreover $t\mapsto T(t)f$ is continuous from $[0,\infty)$ into $\Ea$.
\end{enumerate}
\end{proposition}

We fix a constant $C_0>0$ satisfying (S4) for the remainder of this section.

Properties (S1)--(S4) describe $T(t)$ as a semigroup on $\E$. The fixed-point
argument is run in the smaller space $\Ea$, so we also need (S5): $\Ea$ is
invariant under the flow and $T(t)$ is a contraction there. This holds because
$T(t)$ acts by convolution in $y$ and therefore commutes with translations,
hence with $\partial_y$.

\begin{definition}[Mild solution]
\label{def:mild}
Let $c_0\in\Ea$. A function $c \in C([0,t_0];{\Ea})$ is a \emph{mild solution}
of \eqref{eq:abstract} on $[0,t_0]$ with datum $c_0$ if it satisfies the
Duhamel integral equation
\begin{equation}
  c(t) = T(t)\,c_0
    + \int_0^t T(t-s)\,B(c(s))\,ds,
  \qquad t \in [0,t_0].
  \label{eq:duhamel}
\end{equation}
\end{definition}

Here $s\mapsto B(c(s))$ is continuous into $\E$, because $B\colon\Ea\to\E$ is
locally Lipschitz (Lemma~\ref{lem:B-lipschitz}); hence, by (S1)--(S3), the
integrand in \eqref{eq:duhamel} is continuous into $\E$.

\begin{lemma}[Restart identity]\label{lem:restart}
Let $c$ be a mild solution on $[0,t_0]$, and let $0\le t<t+h\le t_0$. Then
\begin{equation}\label{eq:restart}
  c(t+h)=T(h)\,c(t)+\int_t^{t+h}T(t+h-s)\,B(c(s))\,ds ,
\end{equation}
that is, $c(t+\cdot)$ is a mild solution with datum $c(t)$. Conversely, if
$c$ is a mild solution on $[0,t]$ and $v$ is a mild solution on $[0,h]$ with
datum $c(t)$, then $c$, continued by $c(t+\tau):=v(\tau)$ for
$0\le\tau\le h$, is a mild solution on $[0,t+h]$.
\end{lemma}

\begin{proof}
Write \eqref{eq:duhamel} at time $t+h$ and split the integral at $s=t$. By
(S1) and Lemma~\ref{lem:integrals}, the terms up to time $t$ equal
$T(h)\bigl[T(t)c_0+\int_0^tT(t-s)B(c(s))\,ds\bigr]=T(h)c(t)$, which proves
\eqref{eq:restart}. The converse is the same computation read in reverse;
see also \cite{Lunardi}.
\end{proof}

\subsubsection{Main result and scheme of the proof}

\begin{theorem}[Global well-posedness]
\label{thm:global}
Let $c_0\in\Ea$. Then the equivariant TFE system
\eqref{eq:intro-TFE-graphon},
equivalently \eqref{eq:abstract}, has a unique global mild solution
$c\in C([0,\infty);\Ea)$ with initial datum $c_0$
(Definition~\ref{def:mild}). Moreover:
\begin{enumerate}[label=(\roman*),itemsep=1pt]
\item if $a\le c_0\le b$, then
$a\le c(t)\le b$ for all $t\ge0$; in particular
$\norm{c(t)}_\E\le\norm{c_0}_\E$;
\item the solution satisfies
\begin{equation}
  \sup_{t\ge0}\norm{c(t)}_{\Ea}\ \le\ R\bigl(\norm{c_0}_{\Ea}\bigr),
  \label{eq:global-bound}
\end{equation}
where $R\colon[0,\infty)\to[0,\infty)$ is a nondecreasing function, given
explicitly in Remark~\ref{rem:Rexplicit};
\item for every $r,T>0$, the solution map $c_0\mapsto c$ is Lipschitz
continuous from the ball of radius $r$ in $\Ea$ into $C([0,T];\Ea)$.
\end{enumerate}
\end{theorem}

\begin{remark}\label{rem:TFE-boundary}
For system~\eqref{eq:intro-TFE-graphon}, the requirement
$c\in C([0,\infty);\Ea)$ serves as an analogue of a boundary
condition at infinity: it imposes boundedness and uniform continuity
in $y$, without prescribing limits as $y\to\pm\infty$.
\end{remark}

\emph{Scheme of the proof.}
We first establish the properties of $B\colon\Ea\to\E$ needed for the
proof: well-definedness, local Lipschitz continuity, the bilinear growth
bound, and the boundary-layer and tangency estimates arising from the
upwind flux (Subsection~\ref{sec:B-properties}). We then prove
Theorem~\ref{thm:global} in four steps.
\begin{enumerate}[label=\textbf{Step~\arabic*.},leftmargin=*,itemsep=1pt]
\item \emph{Local well-posedness.}
The smoothing estimate and the Lipschitz and growth bounds for $B$ yield
a local mild solution by a contraction argument
(Theorem~\ref{thm:local}). For all initial data with
$\norm{c_0}_{\Ea}\le r$, the solution exists on a common interval
$[0,t^*(r)]$.
\item \emph{Maximum principle.}
The nonlinearity $B$ satisfies the Nagumo tangency condition. An integral
inequality for mild solutions then shows that bounds $a\le c_0\le b$ on the
initial datum are preserved by the solution (Theorem~\ref{thm:mp}); in
particular, $\norm{c(t)}_\E\le\norm{c_0}_\E$.
\item \emph{From the maximum principle to a uniform $\Ea$-bound.}
With $\norm{c(t)}_\E$ controlled by Step~2, the bilinear growth estimate
for $B$ becomes linear in $\norm{\partial_yc(t)}_\E$. Applying the
Duhamel formula and the smoothing estimate on intervals of fixed length
then bounds this derivative on every time interval on which the solution
exists, by a constant that does not depend on the interval.
Together with the maximum principle, this gives a uniform $\Ea$-bound
depending only on the initial $\Ea$-norm (Lemma~\ref{lem:apriori}).
\item \emph{Global existence and dependence on the initial datum.}
The uniform bound from Step~3 allows us to restart Step~1 at any time
with a common positive existence time. Hence the solution exists and is
unique for all times. The same bound and the contraction estimate of
Step~1 give the Lipschitz dependence on the initial datum, which completes
the proof of Theorem~\ref{thm:global}.
\end{enumerate}

\subsection{Properties of the nonlinear term \texorpdfstring{$B(c)$}{B(c)}}
\label{sec:B-properties}

For $f\in\E$ denote
\begin{equation}\label{eq:UL}
  U[f]:=\sup_{y\in\R}\ \esssup_{x\in\X}f(x,y),
  \qquad
  L[f]:=\inf_{y\in\R}\ \essinf_{x\in\X}f(x,y).
\end{equation}

We first record elementary facts used throughout this subsection. In \eqref{eq:B2}, the factors $c(x,y)$ and $c(x_2,y)$ are regarded as
elements of $X_2$ for each fixed $y$. 

\textbf{The mean.} For $c\in\Ea$, the mean $\cbar$ belongs to
$\BUC^1(\R;\R)$ by Lemma~\ref{lem:bounded-operators}, applied to
the mean operator. Identifying it with a constant function of $x$, we have
$\cbar\in\Ea$ and, for every $y\in\R$,
\begin{equation}
  \abs{\cbar(y)}\le\norm{c(y)}_\linfty,
  \qquad
  \partial_y\cbar(y)=\overline{\partial_yc}(y).
  \label{eq:mean-facts}
\end{equation}

\textbf{Bounds for the mean.} By \eqref{eq:mean-facts} and the triangle
inequality, for every $y$,
\begin{equation}
  \norm{\cbar(y)-c(y)}_\linfty\le2\norm{c(y)}_\linfty,
  \qquad
  \norm{\partial_y\cbar(y)-\partial_yc(y)}_\linfty
    \le2\norm{\partial_yc(y)}_\linfty .
  \label{eq:mean-bounds}
\end{equation}

\textbf{Products.} For $f,g\in\linfty$ the pointwise product $fg$ lies in
$\linfty$, and $\norm{fg}_\linfty\le\norm f_\linfty\norm g_\linfty$.
This is the reason for the choice $\linfty=L^\infty(\X,\mu)$: the terms of
$B$ are quadratic in $c$ and $\partial_yc$, and for $1\le p<\infty$ the
product of two $L^p$ functions need not belong to $L^p$.

\begin{lemma}\label{lem:Bwell}
Let $c\in\Ea$. Then \eqref{eq:B1} and \eqref{eq:B2} define elements $B_1(c), B_2(c) \in \E$, and
\begin{equation}
  B_1(c)=-\bigl(\partial_y\cbar-\partial_yc\bigr)\,c
        -\bigl(\cbar-c\bigr)\,\partial_yc .
  \label{eq:B1-expanded}
\end{equation}
\end{lemma}

\begin{proof}
By \eqref{eq:mean-facts}, $\cbar\in\Ea$.
The product rule gives $(\cbar-c)c\in\Ea$ and
\eqref{eq:B1-expanded}, so $B_1(c)\in\E$.

Since $c,\partial_yc\in\E$,
Lemma~\ref{lem:bounded-operators},
applied to the two coordinate extensions, shows that the functions
$c(x,y)$, $c(x_2,y)$ and $w(x,x_2,y)$, viewed as $X_2$-valued functions
of $y$, belong to $\BUC(\R;X_2)$.
The maps $r\mapsto r^\pm$ are Lipschitz,
and products of bounded uniformly continuous $X_2$-valued functions
are bounded and uniformly continuous. Thus the integrand belongs to
$\BUC(\R;X_2)$. Applying the same lemma to the bounded partial integral
$X_2\to\linfty$ gives $B_2(c)\in\E$.
\end{proof}

\begin{remark}\label{rem:reflection}
The reflection $(Sc)(x,y):=-c(x,-y)$ satisfies $B(Sc)=S\,B(c)$ for
$c\in\Ea$ by \eqref{eq:B1-expanded} and \eqref{eq:B2}, and $U[Sc]=-L[c]$.
By Lemma~\ref{lem:integrals}(d) with $a=0$, $\epsilon=-1$, and since the
Gaussian kernel is even, $T(t)S=S\,T(t)$; therefore
\eqref{eq:operator-integral} shows that $S$ maps mild solutions to
mild solutions.
\end{remark}

\subsubsection{Lipschitz properties}
\label{sec:lipschitz}

We prove that $B$ is locally Lipschitz, estimating the transport term $B_1$
and the exchange term $B_2$ separately, and then establish a bilinear growth
bound.

\begin{lemma}[Lipschitz estimate on $B$]
\label{lem:B-lipschitz}
The map $B:\Ea\to\E$ is locally Lipschitz. For every $R>0$ and all
$c_1,c_2\in\Ea$ with $\norm{c_1}_{\Ea}\le R$ and $\norm{c_2}_{\Ea}\le R$,
\begin{equation}
  \begin{aligned}
    \norm{B_1(c_1)-B_1(c_2)}_\E&\le4R\,\norm{c_1-c_2}_{\Ea},\\
    \norm{B_2(c_1)-B_2(c_2)}_\E&\le2R\,\norm{c_1-c_2}_{\Ea},
  \end{aligned}
  \label{eq:B12-lip}
\end{equation}
and therefore
\begin{equation}
  \norm{B(c_1)-B(c_2)}_\E\ \le\ 6R\,\norm{c_1-c_2}_{\Ea}.
  \label{eq:B-lip}
\end{equation}
\end{lemma}

\begin{proof}
We estimate the differences of $B_1$ and $B_2$ in turn and add their bounds.
Throughout we use that each summand of $\norm\cdot_{\Ea}$ is bounded by the
total, so that $\norm{c_i}_\E\le R$ and $\norm{\partial_yc_i}_\E\le R$ for
$i=1,2$. The mean is linear and commutes with $\partial_y$
\eqref{eq:mean-facts}, so $\bar c_1-\bar c_2=\overline{c_1-c_2}$, and the bounds
\eqref{eq:mean-bounds} apply to $c_1$, $c_2$ and $c_1-c_2$ alike.

\emph{Step 1: the transport term $B_1$.} Using \eqref{eq:B1-expanded}, we expand
$B_1(c_1)-B_1(c_2)$, add and subtract
$\partial_y(\bar c_1-c_1)\,c_2$ and
$(\bar c_2-c_2)\,\partial_yc_1$, and regroup:
\begin{align*}
  B_1(c_1)-B_1(c_2)
  &=\underbrace{-\partial_y\bigl(\bar c_1-c_1\bigr)\cdot(c_1-c_2)}_{I_1}
    +\underbrace{-c_2\cdot\partial_y\bigl(\overline{c_1-c_2}-(c_1-c_2)\bigr)}_{I_2}\\
  &\quad+\underbrace{-\partial_yc_1\cdot\bigl(\overline{c_1-c_2}-(c_1-c_2)\bigr)}_{I_3}
    +\underbrace{-\bigl(\bar c_2-c_2\bigr)\cdot\partial_y(c_1-c_2)}_{I_4}.
\end{align*}
Each term $I_j$ is a product of two elements of $\linfty$. The product
inequality $\norm{fg}_\linfty\le\norm f_\linfty\norm g_\linfty$ and
\eqref{eq:mean-bounds} give, for every $y$,
\begin{align*}
  \norm{I_1(y)}_\linfty
  &\le2\norm{\partial_yc_1(y)}_\linfty\norm{(c_1-c_2)(y)}_\linfty
    \le2R\,\norm{c_1-c_2}_\E,\\
  \norm{I_2(y)}_\linfty
  &\le2\norm{c_2(y)}_\linfty\norm{\partial_y(c_1-c_2)(y)}_\linfty
    \le2R\,\norm{\partial_y(c_1-c_2)}_\E,\\
  \norm{I_3(y)}_\linfty
  &\le2\norm{\partial_yc_1(y)}_\linfty\norm{(c_1-c_2)(y)}_\linfty
    \le2R\,\norm{c_1-c_2}_\E,\\
  \norm{I_4(y)}_\linfty
  &\le2\norm{c_2(y)}_\linfty\norm{\partial_y(c_1-c_2)(y)}_\linfty
    \le2R\,\norm{\partial_y(c_1-c_2)}_\E .
\end{align*}
Summing and taking the supremum over $y$,
\[
  \norm{B_1(c_1)-B_1(c_2)}_\E
  \le4R\bigl(\norm{c_1-c_2}_\E+\norm{\partial_y(c_1-c_2)}_\E\bigr)
  =4R\,\norm{c_1-c_2}_{\Ea},
\]
which is the first estimate in \eqref{eq:B12-lip}.

\emph{Step 2: the exchange term $B_2$.} Fix $y$, and let
\[
w_i(x,x_2,y)=\partial_yc_i(x,y)-\partial_yc_i(x_2,y),\qquad i=1,2,
\]
be the transverse fluxes associated with $c_i$ as in
\eqref{eq:intro-TFE-graphon-velocity-flux}.
We split the difference first in the flux and then in the concentration.
Since $\abs{w_1^+-w_2^+}+\abs{w_1^--w_2^-}=\abs{w_1-w_2}$ and
$\abs{w_2^+}+\abs{w_2^-}=\abs{w_2}$, the bound
\eqref{eq:transverse-integral-bound} implies
\begin{equation*}
  \norm{\bigl(B_2(c_1)-B_2(c_2)\bigr)(y)}_\linfty
  \le\norm{(w_1-w_2)(y)}_{X_2}\norm{c_1(y)}_\linfty
  \quad+\norm{w_2(y)}_{X_2}\norm{(c_1-c_2)(y)}_\linfty.
\end{equation*}
The formula for $w_i$ and the triangle inequality give
\begin{equation*}
  \norm{(w_1-w_2)(y)}_{X_2}
  \le2\norm{\partial_y(c_1-c_2)(y)}_\linfty, \qquad
  \norm{w_2(y)}_{X_2}\le2\norm{\partial_yc_2(y)}_\linfty.
\end{equation*}
Substitution yields
\begin{equation}
    \norm{\bigl(B_2(c_1)-B_2(c_2)\bigr)(y)}_\linfty
    \le2\,\norm{c_1(y)}_\linfty
      \norm{\partial_y(c_1-c_2)(y)}_\linfty
    +2\,\norm{\partial_yc_2(y)}_\linfty
      \norm{(c_1-c_2)(y)}_\linfty.
  \label{eq:B2-pointwise-lip}
\end{equation}
This estimate holds for arbitrary $c_1,c_2\in\Ea$ and every $y\in\R$.
Using the bounds on their $\Ea$-norms, we obtain
\begin{equation*}
  \norm{B_2(c_1)-B_2(c_2)}_\E
  \le2\norm{c_1}_\E\norm{\partial_y(c_1-c_2)}_\E
    +2\norm{\partial_yc_2}_\E\norm{c_1-c_2}_\E
  \le2R\,\norm{c_1-c_2}_{\Ea}.
\end{equation*}
Taking the supremum over $y$ we get the second inequality in \eqref{eq:B12-lip}. Adding the two estimates
implies \eqref{eq:B-lip}.
\end{proof}

\begin{lemma}
\label{lem:B-growth}
$B(0)=0$ and for every $c\in\Ea$,
\begin{equation}
  \norm{B_1(c)}_\E\le4\,\norm{c}_\E\,\norm{\partial_yc}_\E,
  \quad
  \norm{B_2(c)}_\E\le2\,\norm{c}_\E\,\norm{\partial_yc}_\E,
  \quad
  \norm{B(c)}_\E\le6\,\norm{c}_{\Ea}^{\,2}.
  \label{eq:B12-bilinear}
\end{equation}
\end{lemma}

\begin{proof}
Equations \eqref{eq:mean-bounds}, \eqref{eq:B1-expanded}
and the product inequality in $\E$ give the first bound in
\eqref{eq:B12-bilinear}.
For $B_2$, we have $B_2(0)=0$ by \eqref{eq:B2}. Taking $c_1=c$, $c_2=0$
in \eqref{eq:B2-pointwise-lip} and then the supremum over $y$ gives the
second bound in \eqref{eq:B12-bilinear}.
Adding the two bounds and using
$\norm{c}_\E,\norm{\partial_yc}_\E\le\norm{c}_{\Ea}$ gives the third bound.
Taking $c=0$ yields $B(0)=0$.
\end{proof}

\subsubsection{The key identity}\label{sec:key}

\begin{lemma}\label{lem:key}
Let $c\in\Ea$. Then for every $y\in\R$ and a.e.\ $x\in\X$,
\begin{equation}\label{eq:key}
B(c)(x,y)=\Gamma_{\mathrm{loc}}(x,y)+\Gamma_{\mathrm{nl}}(x,y),
\end{equation}
with the local and nonlocal terms
\begin{align*}
\Gamma_{\mathrm{loc}}(x,y)&:=\partial_yc(x,y)\bigl(c(x,y)-\bar{c}(y)\bigr),
  \qquad
\Gamma_{\mathrm{nl}}(x,y):=\int_\X\gamma(x,x_2,y)\,d\mu(x_2),\\
\gamma(x,x_2,y)&:=\bigl(\partial_yc(x,y)-\partial_yc(x_2,y)\bigr)^{-}\,
\bigl(c(x,y)-c(x_2,y)\bigr),
\end{align*}
where $r^-=\min\{0,r\}$. In particular, $\gamma(x,x_2,y)\le0$ if
$c(x,y)\ge c(x_2,y)$: the flow that enters tube $x$ from a tube $x_2$ with
a smaller concentration does not increase the concentration in $x$.
\end{lemma}

\begin{proof}
For each fixed $y$, the flux formula \eqref{eq:intro-TFE-graphon-velocity-flux} and
\eqref{eq:mean-facts} give, for a.e.\ $x$,
\[
  \int_\X w(x,x_2,y)\dmu(x_2)
  =\partial_yc(x,y)-\partial_y\bar c(y).
\]
Since $w^+=w-w^-$, \eqref{eq:B2} and the definition of $\gamma$ yield
\begin{align*}
  B_2(c)(x,y)
  &=-c(x,y)\int_\X w(x,x_2,y)\dmu(x_2)
    +\int_\X\gamma(x,x_2,y)\dmu(x_2)\\
  &=-c(x,y)\bigl(\partial_yc(x,y)-\partial_y\bar c(y)\bigr)
    +\Gamma_{\mathrm{nl}}(x,y).
\end{align*}
Adding $B_1(c)$ from \eqref{eq:B1-expanded} cancels
$c(\partial_yc-\partial_y\bar c)$ and gives \eqref{eq:key}.
The sign statement follows from $w^-\le0$
and $c(x,y)-c(x_2,y)\ge0$ at the pairs under consideration.
\end{proof}

\subsubsection{Boundary-layer estimates and the Nagumo tangency condition}
\label{sec:boundary}

Fix $c\in\Ea$ (not necessarily a solution), and define
$U:=U[c]$, $L:=L[c]$.
The following lemma replaces the classical fact that the derivative vanishes
at an interior maximum: the extremal values $U$ and $L$ need not be attained,
so we work near them.

\begin{lemma}\label{lem:level}
For every $\alpha>0$ there exists $\delta>0$, depending only on $\alpha$ and on
the modulus of uniform continuity of $y\mapsto\partial_yc(y)\in \linfty$, such
that for every $y\in\R$:
\begin{align}
c(x,y)>U-\delta&\ \Longrightarrow\ |\partial_yc(x,y)|\le\alpha
\qquad\text{for a.e. }x,\label{eq:levelU}\\
c(x,y)<L+\delta&\ \Longrightarrow\ |\partial_yc(x,y)|\le\alpha
\qquad\text{for a.e. }x.\label{eq:levelL}
\end{align}
\end{lemma}

\begin{proof}
Since $\partial_yc$ is uniformly continuous, there is $\tau>0$, depending only
on $\alpha$ and on its modulus of continuity, such that
$\norm{\partial_yc(y+s)-\partial_yc(y)}_\linfty\le\alpha/2$ for all $y\in\R$
and $|s|\le\tau$. We show that the lemma holds with $\delta:=\alpha\tau/2$.
It suffices to prove \eqref{eq:levelU}. Indeed, $c\in\Ea$ is arbitrary, and
\eqref{eq:levelU} for $-c$ is \eqref{eq:levelL}, because $U[-c]=-L$ and
$\partial_y(-c)$ has the same modulus of continuity as $\partial_yc$.

Fix $y\in\R$. All identities and inequalities below are between elements of
$\linfty$, i.e.\ they hold for a.e.\ $x\in\X$.
Since $c\in\Ea=\BUC^1(\R;\linfty)$, the fundamental theorem of calculus
(Lemma~\ref{lem:integrals}(e)), applied to $s\mapsto c(y+s)$ and
$s\mapsto c(y-s)$ on $[0,\tau]$, gives
\begin{align*}
  c(y+\tau)-c(y)
  &=\tau\,\partial_yc(y)
    +\int_0^\tau\bigl(\partial_yc(y+s)-\partial_yc(y)\bigr)\,ds,\\
  c(y-\tau)-c(y)
  &=-\tau\,\partial_yc(y)
    -\int_0^\tau\bigl(\partial_yc(y-s)-\partial_yc(y)\bigr)\,ds .
\end{align*}
By the choice of $\tau$ and the norm bound Lemma~\ref{lem:integrals}(a), both
integrals have norm at most $\alpha\tau/2$ in $\linfty$. Since
$c(y+\tau)\le U$ and $c(y-\tau)\le U$ by the definition of $U$, we get
\[
  \tau\,\partial_yc(y)\le U-c(y)+\frac{\alpha\tau}{2},
  \qquad
  -\tau\,\partial_yc(y)\le U-c(y)+\frac{\alpha\tau}{2},
\]
and hence
\[
  |\partial_yc(x,y)|\ \le\ \frac{U-c(x,y)}{\tau}+\frac\alpha2 \qquad \mbox{for a.e.\ $x\in\X$} .
\]
If $c(x,y)>U-\delta$, then $(U-c(x,y))/\tau<\alpha/2$ and
$|\partial_yc(x,y)|<\alpha$, which is \eqref{eq:levelU}.
\end{proof}

\begin{lemma}\label{lem:boundary}
For every $\varepsilon>0$ there exists $\delta>0$ (depending only on
$\varepsilon$, $\operatorname{osc}:=U-L$ and the modulus of continuity of
$\partial_yc$) such that for every $y\in\R$ and a.e.\ $x\in\X$:
\begin{align}
c(x,y)>U-\delta&\ \Longrightarrow\ B(c)(x,y)\le\varepsilon,\label{eq:bdryU}\\
c(x,y)<L+\delta&\ \Longrightarrow\ B(c)(x,y)\ge-\varepsilon.\label{eq:bdryL}
\end{align}
\end{lemma}

\begin{proof}
We prove the upper boundary estimate by bounding the local and nonlocal
terms, then obtain the lower estimate by reflection.
Set $\alpha:=\varepsilon/(\operatorname{osc}+1)$, let $\delta_0>0$ be given
by Lemma~\ref{lem:level} for this $\alpha$, and choose
$\delta:=\min\{\delta_0,1/2\}$.
Fix $y\in\R$. All inequalities below are in $\linfty$ or $X_2$ at this
fixed $y$.

\emph{Step 1: bounds for the local term.}
Define the indicator
\[
  \chi_U:=\mathbf1_{\{c(y)>U-\delta\}}\quad\text{in }\linfty.
\]
By Lemma~\ref{lem:level} and $\delta\le\delta_0$,
$\chi_U|\partial_yc(y)|\le\alpha\chi_U$.
Note that $|c(y)-\bar c(y)|\le\operatorname{osc}$.
The local term in \eqref{eq:key} therefore satisfies
$
  \chi_U|\Gamma_{\mathrm{loc}}(y)|\le\alpha\operatorname{osc}\,\chi_U.
$

\emph{Step 2: the upper boundary estimate.}
Where $\chi_U(x)=1$ and $\gamma(x,x_2,y)>0$, the sign of the first factor
of $\gamma$ gives
$U\ge c(x_2,y)>c(x,y)>U-\delta$.
Both derivative values are therefore bounded in absolute value by $\alpha$,
and the concentration difference is at most $\delta$.
Since $\gamma\le0$ on the rest of the upper layer, we obtain in $X_2$ the inequality
\[
  \chi_U(x)\gamma(x,x_2,y)\le2\alpha\delta\,\chi_U(x).
\]
Integrating in $x_2$ preserves this inequality and gives, for a.e.\ $x$,
\begin{align*}
  \chi_U(x)\Gamma_{\mathrm{nl}}(x,y)
  =\int_\X\chi_U(x)\gamma(x,x_2,y)\dmu(x_2)
  \le2\alpha\delta\,\chi_U(x).
\end{align*}
Together with the local bound and \eqref{eq:key}, this proves $
  \chi_UB(c)(y)\le\alpha(\operatorname{osc}+2\delta)\chi_U
  \le\varepsilon\chi_U,
$
which is \eqref{eq:bdryU}.

\emph{Step 3: the lower boundary estimate.}
Apply \eqref{eq:bdryU} to $Sc$ from Remark~\ref{rem:reflection}.
Reflection preserves $\operatorname{osc}$ and the modulus of continuity of
$\partial_yc$, so the same choice of $\delta$ applies. Since $U[Sc]=-L[c]$
and $B(Sc)=S\,B(c)$, the upper estimate at $(x,-y)$ implies~\eqref{eq:bdryL}.
\end{proof}

The following lemma establishes Nagumo's \emph{tangency condition}
(also called the \emph{subtangential condition}) \cite{Nagumo} for $B$:
for each fixed $c\in\Ea$, the Euler step $c+hB(c)$ violates the bounds
$L[c]\le f\le U[c]$ only by $o(h)$ as $h\downarrow0$.
For tangency criteria for flow invariance in similar settings, see
\cite{Brezis, CCS,Amann78}.

\begin{lemma}\label{lem:tangency}
Let $c\in\Ea$ and $\varepsilon>0$, and let $\delta>0$ be given by
Lemma~\ref{lem:boundary} for this $\varepsilon$. Then for every $h>0$ with
$h\norm{B(c)}_\E\le\delta$, for every $y\in\R$ and a.e.\ $x\in\X$:
\begin{equation}\label{eq:tangency}
L-\varepsilon h\ \le\ c(x,y)+h\,B(c)(x,y)\ \le\ U+\varepsilon h .
\end{equation}
Consequently, for every such $h$,
\begin{equation}\label{eq:54}
U[c+hB(c)]\ \le\ U[c]+\varepsilon h
\qquad\text{and}\qquad
L[c+hB(c)]\ \ge\ L[c]-\varepsilon h .
\end{equation}
\end{lemma}

\begin{proof}
Fix $y\in\R$ and $h>0$ with $h\norm{B(c)}_\E\le\delta$. For a.e.\ $x$,
the inequality \eqref{eq:bdryU} holds and
$|B(c)(x,y)|\le\norm{B(c)}_\E$; we consider only such $x$.

\emph{Upper bound.} If $c(x,y)>U-\delta$, then $B(c)(x,y)\le\varepsilon$ by
\eqref{eq:bdryU}, so $c(x,y)+hB(c)(x,y)\le U+\varepsilon h$. If
$c(x,y)\le U-\delta$, then
\[
c(x,y)+hB(c)(x,y)\le(U-\delta)+h\norm{B(c)}_\E\le U .
\]
In both cases $c(x,y)+hB(c)(x,y)\le U+\varepsilon h$.

\emph{Lower bound.} Apply the upper bound to $Sc$ at $(x,-y)$, using
Remark~\ref{rem:reflection}. The same $\delta$ applies by the
proof of Lemma~\ref{lem:boundary}, and $\norm{B(Sc)}_\E=\norm{B(c)}_\E$,
so the condition on $h$ is unchanged. This gives
$c(x,y)+hB(c)(x,y)\ge L-\varepsilon h$ and proves \eqref{eq:tangency}.

\emph{Consequences.} Taking the essential supremum and infimum over $x$,
then the supremum and infimum over $y$, proves \eqref{eq:54}.
\end{proof}

\subsection{Local well-posedness}\label{sec:wp-main}

We prove local well-posedness by a contraction argument for the
Duhamel map; for the general semigroup framework
\cite{sellyou2002}.
Recall the fixed constant $C_0>0$ from (S4). For the local existence time, we abbreviate the time
weight produced by the smoothing estimate \eqref{eq:smoothing},
\begin{equation}
  \theta(t):=\int_0^t\Bigl(1+\frac{C_0}{\sqrt{t-s}}\Bigr)ds
  = t+2C_0\sqrt t ,
  \label{eq:theta-wp}
\end{equation}
which is a continuous, strictly increasing bijection of $[0,\infty)$ onto
itself with $\theta(0)=0$.

\begin{theorem}
\label{thm:local}
Let $r>0$. For every $c_0\in\Ea$ with
$\norm{c_0}_{\Ea}\le r$ the following holds.
\begin{enumerate}[label=(\roman*),itemsep=2pt]
\item on the common time interval $[0,t^*]$, where
\begin{equation}
  t^*=t^*(r):=\theta^{-1}\Bigl(\frac1{24r}\Bigr)>0,
  \label{eq:Tstar}
\end{equation}
system \eqref{eq:abstract} has a unique mild solution
$c\in C([0,t^*];\Ea)$ in the sense of Definition~\ref{def:mild}, and
$\sup_{0\le t\le t^*}\norm{c(t)}_{\Ea}\le2r$;
\item consequently every $c_0\in\Ea$ determines a unique \emph{maximal}
mild solution
\[
  c\in C\bigl([0,T_{\max});\Ea\bigr),
  \qquad T_{\max}=T_{\max}(c_0)\in(0,+\infty] .
\]
\end{enumerate}
\end{theorem}

\begin{proof}[Proof of Theorem~\ref{thm:local}]
We obtain the solution as a fixed point of the Duhamel map (Steps~1--3),
then prove uniqueness (Step~4) and construct the maximal solution
(Step~5).

\emph{Step 1: the fixed-point setting.}
Fix $r>0$, let $\norm{c_0}_{\Ea}\le r$, and let $t^*=t^*(r)$ be given by
\eqref{eq:Tstar}.
Consider the set
\[
  \mathcal M:=\Bigl\{c\in C\bigl([0,t^*];\Ea\bigr):\
    c(0)=c_0,\ \ \sup_{0\le t\le t^*}\norm{c(t)}_{\Ea}\le 2r\Bigr\},
\]
equipped with the distance
$
  d(c,\tilde c):=\sup_{0\le t\le t^*}\norm{c(t)-\tilde c(t)}_{\Ea}.
$
It is nonempty ($c\equiv c_0$ belongs to it, as $\norm{c_0}_{\Ea}\le r$) and
a closed subset of the Banach space $C([0,t^*];\Ea)$. Define the Duhamel map
\begin{equation}
  (\Phi c)(t):=T(t)\,c_0+\int_0^tT(t-s)\,B(c(s))\,ds .
  \label{eq:Phi-wp}
\end{equation}
For $c\in\mathcal M$, the map $s\mapsto B(c(s))$ is continuous into $\E$ by
Lemma~\ref{lem:B-lipschitz} and bounded by $24r^2$ by \eqref{eq:B12-bilinear}.
By (S4) and (S5), the integrand $s\mapsto T(t-s)B(c(s))$ is continuous from
$[0,t)$ into $\Ea$, with $\Ea$-norm at most $24r^2\bigl(1+C_0(t-s)^{-1/2}\bigr)$.
Writing it as $\rho(s)g(s)$ with $\rho(s)=(t-s)^{-1/2} \in L^1$ and the bounded
continuous function $g(s)=(t-s)^{1/2}T(t-s)B(c(s))$, we see from
Lemma~\ref{lem:integrals} that the integral in \eqref{eq:Phi-wp} exists in
$\Ea$. By Lemma~\ref{lem:integrals}(c), applied to the inclusion
$\Ea\hookrightarrow\E$ and to $\partial_y\colon\Ea\to\E$, it coincides with
the $\E$-valued integral of Definition~\ref{def:mild}, and $\partial_y$
commutes with it. Hence the fixed points of $\Phi$ in $\mathcal M$ are exactly
the mild solutions on $[0,t^*]$ that lie in $\mathcal M$.

\emph{Step 2: $\Phi$ maps $\mathcal M$ into itself.}
Let $c\in\mathcal M$. By \eqref{eq:T-on-Ehalf},
$
  \norm{T(t)c_0}_{\Ea}\le\norm{c_0}_{\Ea}\le r.
$
For the Duhamel term, the growth estimate \eqref{eq:B12-bilinear} gives
$\norm{B(c(s))}_\E\le 24r^2$ for every $s\le t^*$, so the smoothing estimate
\eqref{eq:smoothing} and \eqref{eq:theta-wp} yield
\begin{equation}
  \Bigl\|\int_0^tT(t-s)B(c(s))\,ds\Bigr\|_{\Ea}
  \le\int_0^t\Bigl(1+\frac{C_0}{\sqrt{t-s}}\Bigr)\norm{B(c(s))}_\E\,ds
  \le 24\,r^2\,\theta(t).
  \label{eq:duhamel-bound}
\end{equation}
For $t\le t^*$ we have $\theta(t)\le\theta(t^*)=1/(24r)$ by
\eqref{eq:Tstar}, so the right-hand side of
\eqref{eq:duhamel-bound} is at most $r$. Adding the two contributions,
$
  \sup_{0\le t\le t^*}\norm{(\Phi c)(t)}_{\Ea}\le r+r=2r .
$
Moreover, $\Phi c$ is continuous into $\Ea$. The free term is continuous by
(S5). For the Duhamel term $J(t):=\int_0^tT(t-s)B(c(s))\,ds$ and
$0\le a\le t$, the semigroup law gives
$J(t)=T(t-a)J(a)+\int_a^tT(t-s)B(c(s))\,ds$, where the first term is
continuous in $t$ by (S5) and the second has $\Ea$-norm at most
$24r^2\theta(t-a)$, as in \eqref{eq:duhamel-bound}. Since $\theta(\tau)\to0$
as $\tau\downarrow0$, $J$ is continuous. Thus $\Phi(\mathcal M)\subset\mathcal M$.

\emph{Step 3: $\Phi$ is a contraction.}
Let $c,\tilde c\in\mathcal M$. The two free terms $T(t)c_0$ cancel, so by
\eqref{eq:smoothing} and the Lipschitz estimate \eqref{eq:B-lip} with $R=2r$,
for every $t\le t^*$, the following holds
\begin{equation*}
  \norm{(\Phi c)(t)-(\Phi\tilde c)(t)}_{\Ea}
  \le\int_0^t\Bigl(1+\frac{C_0}{\sqrt{t-s}}\Bigr)
      12r\,\norm{c(s)-\tilde c(s)}_{\Ea}\,ds
  \le 12r\,\theta(t^*)\,d(c,\tilde c).
\end{equation*}
By \eqref{eq:Tstar} the factor $12r\,\theta(t^*)$ equals
$\tfrac12$, which implies
$
  d\bigl(\Phi c,\Phi\tilde c\bigr)\le\tfrac12\,d(c,\tilde c).
$
By the Banach fixed point theorem, $\Phi$ has a unique fixed point
$c\in\mathcal M$, which is a mild solution of \eqref{eq:abstract} on $[0,t^*]$.
This proves the existence and norm bound in~(i).

\emph{Step 4: uniqueness in $C([0,t^*];\Ea)$.}
Let $c,\tilde c\in C([0,t^*];\Ea)$ be mild solutions with datum $c_0$, both
bounded in $\Ea$ by some $R\ge2r$. The computation of Step~3, with $6R$ in
place of $12r$, gives $c=\tilde c$ on $[0,\delta]$ as soon as
$6R\,\theta(\delta)<1$. Since $\delta$ depends only on $R$, the restart
identity \eqref{eq:restart} lets us repeat this on $[\delta,2\delta]$,
$[2\delta,3\delta]$, \dots, which is the standard argument (see e.g.\
\cite{Yagi}). This completes~(i). The same reasoning
gives uniqueness on any common compact interval of two mild solutions.

\emph{Step 5: the maximal solution~(ii).} Set
\[
  T_{\max}:=\sup\bigl\{\,T>0:\ \eqref{eq:abstract}
    \text{ has a mild solution in } C\bigl([0,T];\Ea\bigr)\,\bigr\} .
\]
By~(i) we have $T_{\max}\ge t^*>0$. By the uniqueness of
Step~4, applied on the intersection of their intervals of definition, any two
mild solutions with datum $c_0$ coincide there; hence all of them patch
together into a single mild solution
$c\in C\bigl([0,T_{\max});\Ea\bigr)$, which is maximal by construction and
unique.
\end{proof}

\subsection{Maximum principle}\label{sec:mp}

We prove Theorem~\ref{thm:mp} using the tangency estimate
(Lemma~\ref{lem:tangency}) and the integral inequality
(Proposition~\ref{prop:benilan}).
Throughout this subsection $c$ denotes a mild solution of
\eqref{eq:abstract} on an interval $[0,t_0]$ with datum $c_0\in\Ea$
(Definition~\ref{def:mild}), so that the Duhamel formula \eqref{eq:duhamel}
holds on $[0,t_0]$.
We use the levels $U[f]$ and $L[f]$ defined in \eqref{eq:UL}.

\begin{theorem}[Maximum principle]\label{thm:mp}
Let $c$ be a mild solution on $[0,t_0]$ with datum $c_0\in\Ea$. Then the
functions
$
t\mapsto U[c(t)]$ and $t\mapsto -L[c(t)]
$
are nonincreasing on $[0,t_0]$. In particular, for all $t\in[0,t_0]$:
\begin{enumerate}[label=(\roman*),itemsep=1pt]
\item \emph{(invariance of bounds)} if $a\le c_0(x,y)\le b$ for a.e.\ $x$
and all $y$, then $a\le c(x,y,t)\le b$ for a.e.\ $x$ and all $y$; in particular
$-1\le c_0\le1$ implies $-1\le c(t)\le1$;
\item \emph{(norm estimate)} $\norm{c(t)}_\E\le\norm{c_0}_\E$.
\end{enumerate}
\end{theorem}

For $f,g\in\E$ define the right derivative of the norm of $\E$ at $f$ in the direction $g$:
\begin{equation}\label{eq:bracket}
  [f,g]_+:=\lim_{h\downarrow0}\frac{\norm{f+hg}_\E-\norm{f}_\E}{h}.
\end{equation}
Since $h\mapsto\norm{f+hg}_\E$ is convex, the quotient in \eqref{eq:bracket}
is nondecreasing in $h>0$; hence the limit exists, it is the infimum of the
quotient over $h>0$, and $\abs{[f,g]_+}\le\norm{g}_\E$. In particular, if $f$
and $g$ depend continuously on a real parameter $\sigma$, then
$\sigma\mapsto[f(\sigma),g(\sigma)]_+$ is an infimum of continuous functions,
hence upper semicontinuous and measurable, and it is bounded on compact
intervals. This is the bracket $[f,g]_+$ of \cite[\S2.1.2]{CGK22}; in
\cite[(4.3) and Proposition~3.7]{Barbu10} it is denoted by $[f,g]_s$.

\begin{proposition}
\label{prop:benilan}
Let $g\in D(A)$. Then for all $0\le s\le t\le t_0$,
\begin{equation}\label{eq:benilan}
  \norm{c(t)-g}_\E\ \le\ \norm{c(s)-g}_\E
  +\int_s^t\bigl[c(\sigma)-g,\ B(c(\sigma))+Ag\bigr]_+\,d\sigma .
\end{equation}
\end{proposition}
\begin{proof}
The inequality follows directly from \cite[\S2.2.2]{CGK22}.
By \eqref{eq:duhamel}, on $[0,t_0]$ the solution $c$ is given by
the Duhamel formula for the linear inhomogeneous problem
\[
  \partial_tu(t)=Au(t)+B(c(t)),\qquad u(0)=c_0,
\]
in which $t\mapsto B(c(t))$ is a given function, continuous from $[0,t_0]$
into $\E$ by Lemma~\ref{lem:B-lipschitz}. This is problem (2.6) of
\cite{CGK22} with $w(t)=B(c(t))$, where the operator of \cite{CGK22} is our
$-A$. It is m-accretive, because $A$ generates the $C_0$-semigroup of
contractions $T(t)$ \cite[\S2.2.1(d)]{CGK22}. Hence
the function given by the Duhamel formula, that is, $c$, satisfies inequality
(2.7) of \cite{CGK22} on $[0,t_0]$ \cite[\S2.2.2(c) and Remark~2.4(c)]{CGK22}.
With $\alpha=0$, $y=g$ and $v=-Ag$, inequality (2.7) is \eqref{eq:benilan}.
\end{proof}

\begin{proof}[Proof of Theorem~\ref{thm:mp}]
We first prove that $t\mapsto U[c(t)]$ is nonincreasing.
Inequalities between elements of $\E$, such as $f\ge\lambda$, hold for
a.e.\ $x$ and all $y$. By the definition of the norm of $\E$ and
\eqref{eq:UL}, for $f\in\E$ and a constant $\lambda$,
\begin{equation}\label{eq:norm-level}
  \norm{f-\lambda}_\E=U[f]-\lambda
  \qquad\text{if } f\ge\lambda .
\end{equation}

\emph{Step 1: the bracket is nonpositive at a fixed state.}
Let $f\in\Ea$ and $\lambda\in\R$ be such that $f-\lambda\ge1$. We show that
\begin{equation}\label{eq:sign-bracket}
  \bigl[f-\lambda,\ B(f)\bigr]_+\le0 .
\end{equation}
Let $\varepsilon>0$. If $h>0$ is sufficiently small, then
$f+hB(f)\ge\lambda$, and \eqref{eq:norm-level} and
Lemma~\ref{lem:tangency} give
\[
  \norm{f-\lambda+hB(f)}_\E-\norm{f-\lambda}_\E
  =U[f+hB(f)]-U[f]\le\varepsilon h .
\]
Dividing by $h$ and letting $h\downarrow0$, we obtain
$[f-\lambda,B(f)]_+\le\varepsilon$ by \eqref{eq:bracket}. Since
$\varepsilon$ is arbitrary it implies \eqref{eq:sign-bracket}.

\emph{Step 2: the maximal level does not increase.}
Fix $0\le s\le t\le t_0$ and put
$\lambda:=-1-\sup_{0\le\sigma\le t}\norm{c(\sigma)}_\E$, so that
$c(\sigma)-\lambda\ge1$ for all $\sigma\in[0,t]$. The constant function
$\lambda$ belongs to $D(A)$, and $A\lambda=0$. Hence \eqref{eq:benilan} with
$g=\lambda$, followed by \eqref{eq:sign-bracket} with $f=c(\sigma)$, implies
\[
  \norm{c(t)-\lambda}_\E
  \le\norm{c(s)-\lambda}_\E
    +\int_s^t\bigl[c(\sigma)-\lambda,\ B(c(\sigma))\bigr]_+\,d\sigma
  \le\norm{c(s)-\lambda}_\E .
\]
By \eqref{eq:norm-level}, this is $U[c(t)]-\lambda\le U[c(s)]-\lambda$, that
is, $U[c(t)]\le U[c(s)]$.

Applying this result to the reflected solution $Sc$ of
Remark~\ref{rem:reflection}, with $U[Sc(t)]=-L[c(t)]$, shows that
$t\mapsto -L[c(t)]$ is also nonincreasing. Assertions~(i) and~(ii)
follow from the definitions of $U$ and $L$ and the identity
$\norm{f}_\E=\max\{U[f],-L[f]\}$.
\end{proof}

\subsection{Uniform bound and proof of global well-posedness}
\label{subsec:wp-global-proof}

We first derive an $\Ea$-bound for mild solutions from
the $\E$-bound of the maximum principle (Lemma~\ref{lem:apriori}); the bound
does not depend on the length of the time interval. We then
prove Theorem~\ref{thm:global}. Recall the fixed constant $C_0>0$ from
(S4).

\begin{lemma}\label{lem:apriori}
Let $c_0\in\Ea$ and let $c$ be a mild solution on $[0,t_0]$
with datum $c_0$. Put $m:=\norm{c_0}_\E$ and $\beta_0:=\norm{\partial_yc_0}_\E$.
Then
\begin{equation}\label{eq:Rdef}
  \sup_{0\le t\le t_0}\norm{c(t)}_{\Ea}
  \ \le\ \mathcal R(m,\beta_0)
  :=m+2\max\bigl\{\beta_0,\ C_0m,\ 24C_0^2m^2\bigr\} .
\end{equation}
The bound does not depend on $t_0$.
\end{lemma}

\begin{proof}
By the maximum principle, Theorem~\ref{thm:mp}(ii),
\begin{equation}
  \norm{c(t)}_\E\le m
  \qquad\text{for all } t\in[0,t_0].
  \label{eq:apriori-E}
\end{equation}
Choose $h:=1$ if $m=0$, and otherwise
\begin{equation}\label{eq:h-choice}
  h:=\min\Bigl\{1,\ \frac{1}{\bigl(24C_0m\bigr)^{2}}\Bigr\},
  \qquad\text{so that}\qquad
  12C_0m\sqrt h\le\tfrac12 .
\end{equation}
Denote
$
  \beta(t):=\norm{\partial_y c(t)}_{\E}$,
  so that $
  \norm{c(t)}_{\Ea}=\norm{c(t)}_{\E}+\beta(t)\le m+\beta(t)
$
by \eqref{eq:apriori-E}. By the first two bounds in \eqref{eq:B12-bilinear}
and \eqref{eq:apriori-E},
\begin{equation}\label{eq:Bbound-along}
  \norm{B(c(s))}_{\E}
  \le
  6\norm{c(s)}_{\E}\norm{\partial_yc(s)}_{\E}
  \le
  6m\,\beta(s),
  \qquad 0\le s\le t_0.
\end{equation}
Since $c\in C([0,t_0];\Ea)$, the quantity
$\beta^*:=\sup_{0\le t\le t_0}\beta(t)$ is finite. In the Duhamel formulas below,
the integrals are also $\Ea$-valued and $\partial_y$ commutes with them (Step~1
of the proof of Theorem~\ref{thm:local}), so the norm bound
Lemma~\ref{lem:integrals}(a) applies to $\partial_y$ of the integrals. We also
use $\int_a^t(t-s)^{-1/2}\,ds=2\sqrt{t-a}$.

\textbf{Small times:} $0\le t\le\min\{h,t_0\}$. From the Duhamel formula
\eqref{eq:duhamel},
\[
  c(t)=T(t)c_0+\int_0^t T(t-s)B(c(s))\,ds.
\]
Taking one derivative in $y$,
using $\norm{\partial_yT(t)c_0}_\E=\norm{T(t)\partial_yc_0}_\E\le \beta_0$
(by (S5)) for the first term, and (S4) together with \eqref{eq:Bbound-along} for the integrand, we get
\[
  \beta(t)
  \le
  \beta_0
  +
  6C_0m
  \int_0^t (t-s)^{-1/2}\beta(s)\,ds
  \le
  \beta_0+12C_0m\sqrt h\,\beta^*
  \le
  \beta_0+\tfrac12 \beta^*,
\]
the last step by \eqref{eq:h-choice}.

\textbf{Later times:} $h\le t\le t_0$. By the restart identity \eqref{eq:restart}
at time $t-h$,
\[
  c(t)
  =
  T(h)c(t-h)
  +
  \int_{t-h}^t T(t-s)B(c(s))\,ds.
\]
Taking one derivative in $y$ and using (S4) for both terms, together with
\eqref{eq:apriori-E} and \eqref{eq:Bbound-along},
\begin{align*}
  \beta(t)
  &\le
  C_0h^{-1/2}\norm{c(t-h)}_{\E}
  +
  6C_0m
  \int_{t-h}^t (t-s)^{-1/2}\beta(s)\,ds\\
  &\le
  C_0h^{-1/2}m
  +
  12C_0m\sqrt h\,\beta^*
  \le
  C_0h^{-1/2}m+\tfrac12 \beta^* .
\end{align*}

 Combining the two cases, for every $t\in[0,t_0]$, we get
$
  \beta(t)\le\max\bigl\{\beta_0,\ C_0h^{-1/2}m\bigr\}+\tfrac12 \beta^* .
$
Taking the supremum over $t\in[0,t_0]$ and absorbing (recall $\beta^*<\infty$),
\[
  \sup_{0\le t\le t_0}\beta(t)
  \le
  2\max\bigl\{\beta_0,\ C_0h^{-1/2}m\bigr\}.
\]
This bound does not depend on $t_0$. By \eqref{eq:h-choice},
$h^{-1/2}=\max\{1,\,24C_0m\}$, and
$
  C_0h^{-1/2}m=\max\bigl\{C_0m,\ 24C_0^2m^2\bigr\}.
$
Hence
$\norm{c(t)}_{\Ea}\le m+\beta(t)\le\mathcal R(m,\beta_0)$ for all $t\in[0,t_0]$,
which is~\eqref{eq:Rdef}.
\end{proof}

\begin{remark}\label{rem:Rexplicit}
The bound $\mathcal R(m,\beta_0)$ in \eqref{eq:Rdef} is nondecreasing in each of
$m=\norm{c_0}_\E$ and $\beta_0=\norm{\partial_yc_0}_\E$. Put
$r:=\norm{c_0}_{\Ea}$. Since $m,\beta_0\le r$ and
$\max\{r,C_0r\}=\max\{1,C_0\}r$ for $r\ge0$, it is bounded by a
nondecreasing function of the $\Ea$-norm alone, with $C_0$ fixed:
\begin{multline*}
  \mathcal R(m,\beta_0)\le\mathcal R(r,r)
  =r+2\max\bigl\{r,\ C_0r,\ 24C_0^2r^2\bigr\} =\\
  =\max\bigl\{(1+2\max\{1,C_0\})r,\ r+48C_0^2r^2\bigr\}=:R(r).
\end{multline*}
\end{remark}

We now deduce global well-posedness from the uniform $\Ea$-estimate.

\begin{proof}[Proof of Theorem~\ref{thm:global}]
By Theorem~\ref{thm:local}(ii), $c_0\in\Ea$ determines a unique maximal mild
solution
\[
  c\in C\bigl([0,T_{\max});\Ea\bigr),
  \qquad 0<T_{\max}\le\infty .
\]
Its restriction to $[0,T']$ is a mild solution for every $T'<T_{\max}$. By
Lemma~\ref{lem:apriori}, applied on these intervals, and
Remark~\ref{rem:Rexplicit},
\[
  \norm{c(t)}_{\Ea}\le R\bigl(\norm{c_0}_{\Ea}\bigr)
  \qquad\text{for all } t\in[0,T_{\max}).
\]
Set $M:=1+R\bigl(\norm{c_0}_{\Ea}\bigr)$ and $\delta:=t^*(M)>0$,
where $t^*(M)$ is given by \eqref{eq:Tstar}. Since
$\norm{c(t_0)}_{\Ea}<M$ for every $t_0<T_{\max}$,
Theorem~\ref{thm:local}(i), applied at time $t_0$ with datum $c(t_0)$,
provides a mild solution on $[t_0,t_0+\delta]$. The time $\delta$ depends
only on the original initial datum and is independent of $t_0$.

Suppose that $T_{\max}<\infty$, and choose $t_0\in[0,T_{\max})$ with
$t_0+\delta>T_{\max}$. By uniqueness, the restarted solution agrees with
$c$ on their common interval. Lemma~\ref{lem:restart}
allows the two solutions to be joined into a mild solution with initial
datum $c_0$ on $[0,t_0+\delta]$, contradicting maximality.
Thus $T_{\max}=\infty$. Uniqueness on every bounded time interval follows
from Theorem~\ref{thm:local}, so the global mild solution is unique.
This proves the existence and uniqueness of the global mild solution.

Finally, since $T_{\max}=\infty$, the bound above is
\eqref{eq:global-bound}. Theorem~\ref{thm:mp}, applied on $[0,T']$ for every
$T'>0$, gives the preservation of concentration bounds by its item~(i) and
$\norm{c(t)}_\E\le\norm{c_0}_\E$ for all $t\ge0$ by its item~(ii).
This proves~(i) and~(ii).

It remains to prove~(iii). Let $r>0$ and $T>0$, and let $c$ and $\tilde c$ be
the global mild solutions with initial data $c_0$ and $\tilde c_0$ in the
ball of radius $r$ in $\Ea$. Set $h:=\theta^{-1}\bigl(1/(12R(r))\bigr)$,
where $\theta$ is the time weight~\eqref{eq:theta-wp}. Since $R$ is
nondecreasing, \eqref{eq:global-bound} gives
$\norm{c(t)}_{\Ea}\le R(r)$ and $\norm{\tilde c(t)}_{\Ea}\le R(r)$ for all
$t\ge0$. Fix $t\ge0$ and $0\le\tau\le h$, and subtract the restart
identities~\eqref{eq:restart} of the two solutions on $[t,t+\tau]$. The free
term $T(\tau)\bigl(c(t)-\tilde c(t)\bigr)$ is estimated
by~\eqref{eq:T-on-Ehalf}, and the integral term as in Step~3 of the proof of
Theorem~\ref{thm:local}, by~\eqref{eq:smoothing} and the Lipschitz
estimate~\eqref{eq:B-lip} on the ball of radius $R(r)$:
\begin{align*}
  \norm{c(t+\tau)-\tilde c(t+\tau)}_{\Ea}
  &\le\norm{c(t)-\tilde c(t)}_{\Ea}
    +6R(r)\,\theta(\tau)\sup_{t\le s\le t+h}\norm{c(s)-\tilde c(s)}_{\Ea}\\
  &\le\norm{c(t)-\tilde c(t)}_{\Ea}
    +\tfrac12\sup_{t\le s\le t+h}\norm{c(s)-\tilde c(s)}_{\Ea},
\end{align*}
because $\theta(\tau)\le\theta(h)=1/(12R(r))$. Both solutions are bounded, so
the supremum is finite, and taking the supremum over $\tau\in[0,h]$ on the
left gives
\[
  \sup_{t\le s\le t+h}\norm{c(s)-\tilde c(s)}_{\Ea}
  \le2\,\norm{c(t)-\tilde c(t)}_{\Ea}.
\]
Applying this successively on the intervals $[jh,(j+1)h]$, $j=0,1,\dots$, we
see that the difference is at most $2^{j+1}\norm{c_0-\tilde c_0}_{\Ea}$ on the
$j$-th interval. Since $j\le t/h$ there, we get
\[
  \sup_{0\le t\le T}\norm{c(t)-\tilde c(t)}_{\Ea}
  \le2^{1+T/h}\,\norm{c_0-\tilde c_0}_{\Ea},
\]
which implies~(iii).
\end{proof}

\section{Proof of Theorem~\ref{thm:B}: propagating terraces}
\label{sec:TW-TFE-main}\label{sec:PT-TFE-main}

This section proves Theorem~\ref{thm:B} and studies the propagating terraces
constructed in the proof. Subsection~\ref{sec:three-tube-waves} proves
Lemma~\ref{lem:three-tube-transition}, which gives a traveling wave in the
model with three tubes; this wave is the core technical element of the
construction. Subsection~\ref{sec:cascade-construction}
proves Theorem~\ref{thm:B}: each wave is a three-tube wave, with one profile for
each of three groups of tubes, and the speed formula gives the ordering
and extreme speeds. Subsection~\ref{sec:cascade-properties} collects
the properties of the terraces in Lemma~\ref{lem:terrace-properties},
with their interpretation,
and studies the averaged staircase and the staircase in each tube, with
their limits for small weights. Subsection~\ref{sec:examples} compares the
terraces with numerical solutions in two examples.

\subsection{Traveling waves in the three-tube model}
\label{sec:three-tube-waves}

This subsection proves Lemma~\ref{lem:three-tube-transition}. We write the model with three
tubes and the dynamical system for its traveling waves
(\S\ref{subsec:TW-TFE-dyn-sis-derivation}), find heteroclinic orbits of
this system explicitly (\S\ref{subsec:TW-TFE-dyn-sis-analysis}), and choose
the speed that gives the transition of the lemma
(\S\ref{subsec:three-tube-proof}).

\begin{lemma}[Three-tube model]\label{lem:three-tube-transition}
Let $\mu_1$, $\mu_2$, $\mu_3$ satisfy
\begin{equation}\label{eq:three-tube-weights}
 \mu_1,\mu_3\ge0,\qquad 0<\mu_2<1,\qquad \mu_1+\mu_2+\mu_3=1,
\end{equation}
and let $b_1>b_2$. The three-tube system
\eqref{eq:3-tubes-TFE-c-1}--\eqref{eq:3-tubes-TFE-w} with weights
$\mu_1$, $\mu_2$, $\mu_3$ has a traveling wave with speed
\begin{equation}\label{eq:three-tube-transition-speed}
 v=\frac{\mu_1-\mu_3}{2}(b_1-b_2)
\end{equation}
connecting the concentration states
$
 (b_1,b_2,b_2)\xrightarrow{TW}(b_3,b_3,b_4),
$
where
\begin{equation}\label{eq:a3-a4}
 b_3=b_1+\mu_2(b_1-b_2),\qquad
 b_4=b_2+\mu_2(b_1-b_2).
\end{equation}
Its three concentration profiles are nondecreasing, and their first
derivatives tend to zero at both ends. If $\mu_1=0$ or $\mu_3=0$, the two
components of positive weight form a traveling wave of the model with two
tubes of these weights.
\end{lemma}

\subsubsection{The three-tube traveling-wave system}
\label{subsec:TW-TFE-dyn-sis-derivation}

Let $\X=\{x_1,x_2,x_3\}$ and put $\mu_i:=\mu(\{x_i\})$, $i=1,2,3$.
Throughout this subsection we assume~\eqref{eq:three-tube-weights}.
To simplify the notations, let us write (here $i,j\in\{1,2,3\}$)
\begin{align*}
    c_i(y,t):=c(x_i,y,t), \qquad u_i(y,t)=u(x_i,y,t),\qquad
    w_{ij}(y,t)=w(x_i,x_j,y,t).
\end{align*}
Then system~\eqref{eq:intro-TFE-graphon} corresponds to the
``three-tubes TFE model with measure''. This model can be seen as a
generalization of the two-tubes TFE model considered
in~\cite{two-tubes-2025-SIMA}. In this particular case,
system~\eqref{eq:intro-TFE-graphon} can be written as:
\begin{align}
\label{eq:3-tubes-TFE-c-1}
    \partial_t c_1
+ &\partial_y \bigl(u_1c_1 \bigr)
-\partial_{yy}^2 c_1
=
 -\mu_2 \bigl[
   w^+_{12}c_1+w^-_{12}c_2\bigr] -\mu_3\bigl[w^+_{13}c_1+w_{13}^-c_3\bigr],
   \\
   \label{eq:3-tubes-TFE-c-2}
   \partial_t c_2
+ &\partial_y \bigl(u_2c_2 \bigr)
-\partial_{yy}^2 c_2
=
 -\mu_1 \bigl[
   w^+_{21}c_2+w^-_{21}c_1\bigr] -\mu_3\bigl[w^+_{23}c_2+w_{23}^-c_3\bigr],
   \\
   \label{eq:3-tubes-TFE-c-3}
   \partial_t c_3
+ &\partial_y \bigl(u_3c_3 \bigr)
-\partial_{yy}^2 c_3
=
 -\mu_1 \bigl[
   w^+_{31}c_3+w^-_{31}c_1\bigr] -\mu_2\bigl[w^+_{32}c_3+w_{32}^-c_2\bigr],
\end{align}
where the vertical component of the fluid velocity $u_i=u_i(y,t)$ is equal to
\begin{align}
\label{eq:3-tubes-TFE-u}
    u_1=\bar{c}-c_1,
    \qquad
    u_2=\bar{c}-c_2,\qquad u_3=\bar{c}-c_3,\qquad
    \bar{c}=\mu_1c_1+\mu_2c_2+\mu_3c_3;
\end{align}
and the interflow functions $w_{ij}=w_{ij}(y,t)$ are defined as
\begin{equation}
\label{eq:3-tubes-TFE-w}
    w_{12}=\partial_y(c_1-c_2),\quad
    w_{23}=\partial_y(c_2-c_3),\quad
    w_{31}=\partial_y(c_3-c_1),\quad
    w_{ji}=-w_{ij}.
\end{equation}
If $\mu_1=0$ or $\mu_3=0$, the component of zero weight drops out of the
equations for the two components of positive weight.
We are looking for a traveling wave solution $c_{i}(y,t)=\tilde{c}_{i}(y-vt)$,
$i=1,2,3$,
 of the system~\eqref{eq:3-tubes-TFE-c-1}--\eqref{eq:3-tubes-TFE-c-3},
 connecting the states $(c_1^-, c_2^-,c_3^-)\in\mathbb{R}^3$ and $(c_1^+,
 c_2^+,c_3^+)\in\mathbb{R}^3$ and moving with the speed $v\in\mathbb{R}$
 (for simplicity we omit tildas)
\begin{align}
\label{eq:TW-3-tubes-xi}
 &c_{i}(y,t) = c_{i}(\xi),
& &\xi  = y - vt, & & c_{i}(\pm\infty) = c_{i}^\pm,\qquad  i=1,2,3.
\end{align}
We write $u_i^\pm:=\sum_{j=1}^3\mu_jc_j^\pm-c_i^\pm$ for the
velocities~\eqref{eq:3-tubes-TFE-u} at these states.
\begin{remark}
\label{rem:RH}
    Multiply equations~\eqref{eq:3-tubes-TFE-c-1},
    \eqref{eq:3-tubes-TFE-c-2}, \eqref{eq:3-tubes-TFE-c-3} by $\mu_1$,
    $\mu_2$, $\mu_3$ and add them. The exchange terms cancel, and the mean
    concentration $\bar{c}$ satisfies
    \[
     \partial_{t}\bar{c}+\partial_y(\mu_1u_1c_1+\mu_2u_2c_2+\mu_3u_3c_3)
     =\partial_{yy}^2\bar{c}.
    \]
    For a traveling wave~\eqref{eq:TW-3-tubes-xi} with
    $\partial_\xi c_i(\pm\infty)=0$, integration over $\xi\in\mathbb{R}$ gives
    \[
     v\sum_{i=1}^3\mu_i(c_i^+-c_i^-)
     =\sum_{i=1}^3\mu_i(u_i^+c_i^+-u_i^-c_i^-).
    \]
    So two states with different means determine the speed, as in the
    Rankine--Hugoniot condition for hyperbolic conservation
    laws~\cite[Section~8.1]{Dafermos-2005}.
\end{remark}

Substituting~\eqref{eq:TW-3-tubes-xi} into
\eqref{eq:3-tubes-TFE-c-1}--\eqref{eq:3-tubes-TFE-w} gives three
second-order equations for the profiles $c_i(\xi)$. With
$d_i:=\partial_\xi c_i$ they become a system of six first-order equations,
which we call the \emph{traveling wave dynamical system}.

\begin{lemma}
\label{lem:TW-TFE}
Let $v\in\mathbb{R}$, $c_i\in C^2(\mathbb{R})$ and $d_i:=\partial_\xi c_i$,
$i=1,2,3$. The functions \mbox{$c_i(y-vt)$} solve
equations~\eqref{eq:3-tubes-TFE-c-1}--\eqref{eq:3-tubes-TFE-w} if and only
if $(c_1,c_2,c_3,d_1,d_2,d_3)$ solves the traveling wave dynamical system
\begin{equation}
\label{eq:6dim-dyn-sys-TFE-general}
\left\{
\begin{aligned}
   \partial_\xi c_i&=d_i,
   \\
   \partial_\xi
   d_i&=-vd_i+\mathop{\smash[b]{\sum_{k\ne i}}}\mu_k(c_k-c_i)\bigl[d_i+(d_i-d_k)^-\bigr],
\end{aligned}
\right.
\rule[-27.5pt]{0pt}{0pt}
\qquad i=1,2,3,
\end{equation}
where $r^-:=\min\{r,0\}\le0$, as for $w^-$ in~\eqref{eq:intro-TFE-graphon-concentration}.
\end{lemma}
\begin{proof}
The calculation below uses the same cancellation between the transport and
transverse exchange terms as in the proof of Lemma~\ref{lem:key}.
    The equations $\partial_\xi c_i=d_i$ hold by the definition of $d_i$. We show that
    equation~\eqref{eq:3-tubes-TFE-c-1} is equivalent to the equation
    for~$\partial_\xi d_1$; the other two equations are treated in the same
    way. For $c_i(y,t)=c_i(\xi)$ with $\xi=y-vt$,
    equation~\eqref{eq:3-tubes-TFE-c-1} reads
    \begin{align}
\label{eq:dynsys-1}
    \partial_{\xi\xi}c_1=-v\partial_\xi c_1+c_1\partial_\xi u_1+u_1\partial_\xi
    c_1+ \mu_2 \bigl[
   w^+_{12}c_1+w^-_{12}c_2\bigr] +\mu_3\bigl[w^+_{13}c_1+w_{13}^-c_3\bigr].
\end{align}
Since $w_{1k}=d_1-d_k$ and $w_{1k}^+=w_{1k}-w_{1k}^-$ for $k=2,3$,
\begin{align*}
    \mu_2 \bigl[
   w^+_{12}c_1+w^-_{12}c_2\bigr]&=c_1\mu_2(d_1-d_2)-\mu_2(c_1-c_2)(d_1-d_2)^-;
   \\
   \mu_3\bigl[w^+_{13}c_1+w_{13}^-c_3\bigr]
   &=c_1\mu_3(d_1-d_3)-\mu_3(c_1-c_3)(d_1-d_3)^-.
\end{align*}
Another observation
\begin{align*}
    c_1\partial_\xi u_1&=c_1(\mu_1d_1+\mu_2d_2+\mu_3d_3-d_1)
=c_1\mu_2(d_2-d_1)+c_1\mu_3(d_3-d_1);
    \\
    u_1\partial_\xi c_1&=d_1\mu_2(c_2-c_1)+d_1\mu_3(c_3-c_1).
\end{align*}
By these identities, \eqref{eq:dynsys-1} is the equation for
$\partial_\xi d_1$.
\end{proof}

\subsubsection{The heteroclinic construction}
\label{subsec:TW-TFE-dyn-sis-analysis}

In this subsubsection we make preliminary analysis of the traveling wave dynamical
system~\eqref{eq:6dim-dyn-sys-TFE-general} and find some heteroclinic
trajectories that we will use to construct a propagating terrace (see
Subsection~\ref{sec:cascade-construction}).

The set of fixed points for the system~\eqref{eq:6dim-dyn-sys-TFE-general} for
any $v\in\mathbb{R}$ coincides with the set
\begin{align*}
    M:=\{(c_1,c_2,c_3,d_1,d_2,d_3)\in\mathbb{R}^6: d_1=d_2=d_3=0\}.
\end{align*}

In order to analyze the system~\eqref{eq:6dim-dyn-sys-TFE-general}, we assume
that the interflow functions \( w_{ij} \) do not change sign.
This assumption will be verified \emph{a posteriori} along each heteroclinic
orbit under consideration.
Notice that, due to formula~\eqref{eq:3-tubes-TFE-w}, we obtain
$    w_{12}+w_{23}+w_{31}=0,
$
thus, without loss of generality, we can assume
\begin{align}
\label{eq:assumption-fixed-peretok}
w_{23},\,w_{31}\geq0 \text{ and }w_{12}\leq0 \text{ (or equivalently, }
w_{21}\geq0).
\end{align}
 In this case, the traveling wave dynamical
 system~\eqref{eq:6dim-dyn-sys-TFE-general} can be simplified
\begin{align}
\label{eq:6dim-dyn-sys-TFE}
\begin{cases}
    \begin{split}
   \partial_\xi c_1&=d_1,
   \\
   \partial_\xi c_2&=d_2,
   \\
   \partial_\xi c_3&=d_3,
   \\
   \partial_\xi d_1&=d_1(u_1-v)-\mu_2(d_1-d_2)(c_1-c_2)-\mu_3(d_1-d_3)(c_1-c_3),
   \\
   \partial_\xi d_2&=d_2(u_2-v),
   \\
   \partial_\xi d_3&=d_3(u_3-v)-\mu_2(d_3-d_2)(c_3-c_2).
\end{split}
\end{cases}
\end{align}

For a given left state $(c_1^-,c_2^-,c_3^-)\in\mathbb{R}^3$ and a speed
$v\in\mathbb{R}$, we look for the right states
$(c_1^+,c_2^+,c_3^+)\in\mathbb{R}^3$ for which the dynamical
system~\eqref{eq:6dim-dyn-sys-TFE} has a heteroclinic orbit
\begin{equation}
\label{eq:trajectory}
(c_1,c_2,c_3,d_1,d_2,d_3)(\xi)\to(c_1^\pm,c_2^\pm,c_3^\pm,0,0,0)
\quad\text{as }\xi\to\pm\infty.
\end{equation}

\begin{lemma}
    \label{lem:3-tubes-heteroclinic-orbits}
For any $(c_1^-,c_2^-,c_3^-)\in\mathbb{R}^3$ and any $v<u_2^-$
there exists a heteroclinic orbit~\eqref{eq:trajectory}
of the
system~\eqref{eq:6dim-dyn-sys-TFE} such that
the following relation is valid:
\begin{align*}
c_1(\xi)-c_1^-
=
\frac{\mu_2}{\mu_2+1}(c_2(\xi) - c_2^-)
=
c_3(\xi) - c_3^-, \qquad \xi\in\mathbb{R}.
\end{align*}
Moreover, the assumption~\eqref{eq:assumption-fixed-peretok} is valid on the
whole orbit. Also the right state $(c_1^+,c_2^+,c_3^+)$
in~\eqref{eq:trajectory} has the following form
\begin{equation}
\label{eq:c-plus}
(c_1^+,c_2^+,c_3^+)=(c_1^-,c_2^-,c_3^-)
+\frac{2(u_2^--v)}{1-\mu_2}\,(\mu_2,\,\mu_2+1,\,\mu_2).
\end{equation}
\end{lemma}
\begin{proof}
    We construct this orbit explicitly. In particular, we would like to prove
    that there exists a function $\alpha:\mathbb{R}\to\mathbb{R}$, $\alpha\in
    C^2(\mathbb{R})$, such that the following ansatz provides a solution for the
    system~\eqref{eq:6dim-dyn-sys-TFE}:
    \begin{align}
    \label{eq:ansatz-cd}
          \begin{pmatrix}
    c_1(\xi)
    \\
    c_2(\xi)
    \\
    c_3(\xi)
    \end{pmatrix}
    =
    \begin{pmatrix}
    c_1^-
    \\
    c_2^-
    \\
    c_3^-
    \end{pmatrix}
    +\alpha(\xi)
    \begin{pmatrix}
    \mu_2
    \\
    \mu_2+1
    \\
    \mu_2
    \end{pmatrix},
    \qquad
      \begin{pmatrix}
    d_1(\xi)
    \\
    d_2(\xi)
    \\
    d_3(\xi)
    \end{pmatrix}
    =
    \partial_\xi \alpha(\xi)
    \begin{pmatrix}
    \mu_2
    \\
    \mu_2+1
    \\
    \mu_2
    \end{pmatrix}.
    \end{align}
The present proof verifies the chosen ansatz directly. For the
solution to meet the condition~\eqref{eq:trajectory} as $\xi\to-\infty$, the
function $\alpha(\xi)$ must fulfill
    \begin{align}
    \label{eq:alpha}
        \lim\limits_{\xi\to-\infty}\alpha(\xi)=0, \qquad
        \lim\limits_{\xi\to-\infty}\partial_\xi\alpha(\xi)=0.
    \end{align}

First, we show how to obtain
the explicit formula for $\alpha(\xi)$, see~\eqref{eq:alpha-explicit}. Secondly,
we check that the ansatz~\eqref{eq:ansatz-cd} with the function
$\alpha(\xi)$, defined in~\eqref{eq:alpha-explicit}, provides the solution to
the system~\eqref{eq:6dim-dyn-sys-TFE}.

Along the ansatz~\eqref{eq:ansatz-cd}, since $\mu_1+\mu_2+\mu_3=1$,
\[
\bar c=\bar c(-\infty)+\alpha\bigl(\mu_1\mu_2+\mu_2(\mu_2+1)+\mu_3\mu_2\bigr)
=\bar c(-\infty)+2\mu_2\alpha ,
\]
and therefore, with $u_i=\bar c-c_i$,
\begin{align}
\label{eq:u-ansatz}
u_1=u_1^-+\mu_2\alpha,\qquad u_2=u_2^-+(\mu_2-1)\alpha,\qquad
u_3=u_3^-+\mu_2\alpha .
\end{align}

Let us find a formula for $\alpha(\xi)$. Putting~\eqref{eq:ansatz-cd} for $c_2,
d_2$ into the system~\eqref{eq:6dim-dyn-sys-TFE} and using~\eqref{eq:u-ansatz},
we get a second order equation on $\alpha(\xi)$
\begin{align}
\label{eq:d1-ansatz}
    \partial_\xi d_2(\xi)
    =
    (\mu_2+1) \partial_{\xi\xi}\alpha(\xi)
    =
    (\mu_2+1)  \partial_\xi\alpha(\xi)\cdot (u_2^--v+(\mu_2-1)\alpha(\xi)).
\end{align}
Notice that this equation can be easily integrated. Indeed, integrating once
from $-\infty$ to $\xi$ and taking into account~\eqref{eq:alpha}, we get
\begin{align*}
    \partial_{\xi}\alpha(\xi)
    =
    \frac{(u_2^--v+(\mu_2-1)\cdot\alpha(\xi))^2-(u_2^--v)^2}{2(\mu_2-1)}.
\end{align*}
Or, equivalently, the equation on $\alpha(\xi)$ is of logistic-type:
\begin{align}
\label{eq:d1-ansatz-3}
    \partial_{\xi}\alpha(\xi)
    =
    \frac{1}{2}\alpha(\xi)(2u_2^--2v+(\mu_2-1)\cdot\alpha(\xi)),
\end{align}
and can be integrated using the separation of variables. Finally, we get
\begin{align}
\label{eq:alpha-explicit}
    \alpha(\xi)=\frac{2(u_2^--v)}{1-\mu_2}\cdot\frac{1}{1+C\cdot
    e^{-(u_2^--v)\xi}},
\end{align}
for an arbitrary constant $C>0$. Notice that
\begin{align*}
\lim\limits_{\xi\to+\infty}\alpha(\xi)
=
\frac{2(u_2^--v)}{1-\mu_2},
\end{align*}
which is finite and positive since $v<u_2^-$ and $\mu_2<1$.
By~\eqref{eq:ansatz-cd}, this gives the formula~\eqref{eq:c-plus} for the
right state.

It remains to check the equations for $d_1$ and $d_3$ in
\eqref{eq:6dim-dyn-sys-TFE}; the equations for $c_1,c_2,c_3$ hold by the
definition of the ansatz, and the equation for $d_2$ is~\eqref{eq:d1-ansatz},
which holds since differentiating~\eqref{eq:d1-ansatz-3} gives it back.
Along the ansatz, $d_1=d_3=\mu_2\partial_\xi\alpha$,
$d_1-d_2=d_3-d_2=-\partial_\xi\alpha$,
$d_1-d_3=0$, and
\[
c_1-c_2=(c_1^--c_2^-)-\alpha,\qquad c_3-c_2=(c_3^--c_2^-)-\alpha .
\]
By~\eqref{eq:u-ansatz} and $u_1^-+c_1^-=u_2^-+c_2^-$, the right-hand side of
the equation for $d_1$ equals
$$
\mu_2\partial_\xi\alpha\,\bigl(u_1^-+\mu_2\alpha-v\bigr)
+\mu_2\partial_\xi\alpha\,\bigl((c_1^--c_2^-)-\alpha\bigr)
=\mu_2\partial_\xi\alpha\,\bigl(u_2^--v+(\mu_2-1)\alpha\bigr)
=\mu_2\partial_{\xi\xi}\alpha=\partial_\xi d_1 ,
$$
where the last line uses~\eqref{eq:d1-ansatz}. Similarly, the right-hand
side of the equation for $d_3$ equals
\[
\mu_2\partial_\xi\alpha\,\bigl(u_3^-+\mu_2\alpha-v\bigr)
+\mu_2\partial_\xi\alpha\,\bigl((c_3^--c_2^-)-\alpha\bigr)
=\mu_2\partial_\xi\alpha\,\bigl(u_2^--v+(\mu_2-1)\alpha\bigr)
=\partial_\xi d_3 .
\]
Hence the ansatz solves~\eqref{eq:6dim-dyn-sys-TFE}. Note that no condition on
the left state $(c_1^-,c_2^-,c_3^-)$ is needed.

The relation~$d_1(\xi)=d_3(\xi)$ implies $w_{13}(\xi)=d_1(\xi)-d_3(\xi)=0$. Due
to formula~\eqref{eq:alpha-explicit} and assumption $v<u_2^-$, we also get that
\begin{align*}
    w_{23}(\xi)=d_2(\xi)-d_3(\xi)=\partial_\xi\alpha\geqslant0;\qquad
    w_{12}=d_1(\xi)-d_2(\xi)=-\partial_\xi\alpha\leqslant0.
\end{align*}
Thus, the assumption~\eqref{eq:assumption-fixed-peretok} is valid on the orbit.
\end{proof}

\begin{remark}
\label{rem:linear-ansatz}
The ansatz~\eqref{eq:ansatz-cd} used above belongs to the affine class
\begin{equation*}
c_i(\xi)=c_i^-+a_i\alpha(\xi),\qquad
d_i(\xi)=a_i\alpha'(\xi),\qquad i=1,2,3,
\end{equation*}
where $a_i\in\mathbb R$ and $\alpha\in C^2(\mathbb R)$.
Our construction takes $a=(\mu_2,\mu_2+1,\mu_2)$ and uses the equivariant
structure. Extending this construction to general graphons requires separate
analysis.
\end{remark}

\subsubsection{Proof of Lemma~\ref{lem:three-tube-transition}}
\label{subsec:three-tube-proof}

\begin{proof}
Fix the weights of Lemma~\ref{lem:three-tube-transition}, $b_1>b_2$ and the left state
$(b_1,b_2,b_2,0,0,0)\in\mathbb{R}^6$. By
Lemma~\ref{lem:3-tubes-heteroclinic-orbits}, for any $v<u_2^-$ there exists a
heteroclinic orbit satisfying the condition $w_{13}=0$, for which the
relation~\eqref{eq:c-plus} holds (with $c_1^-=b_1$, $c_2^-=b_2$ and
$c_3^-=b_2$). This relation defines the following curve in $\mathbb{R}^3$,
parametrized by the speed $v\in\mathbb{R}$:
\begin{align*}
    v\mapsto (c_1^+(v),c_2^+(v),c_3^+(v))\in\mathbb{R}^3.
\end{align*}
Imposing the constraint $c_1^+=c_2^+$ on the first two components
of~\eqref{eq:c-plus} yields a uniquely determined expression for the speed
$v\in\mathbb{R}$ in terms of $\mu_1,\mu_2,b_1,b_2$:
\begin{align*}
    v=u_2^--\frac{1}{2}(1-\mu_2)(b_1-b_2).
\end{align*}
Observe that the condition \(b_1>b_2\) implies \(v<u_2^-\), and hence all the
assumptions of Lemma~\ref{lem:3-tubes-heteroclinic-orbits} are satisfied.
Substituting the expression for \(v\) into the first and the third
components of~\eqref{eq:c-plus}, we immediately obtain the
expressions~\eqref{eq:a3-a4} for
\(b_3\) and \(b_4\).
Since $u_2^-=\mu_1(b_1-b_2)$, the displayed expression for $v$ becomes
\[
 v=\Bigl(\mu_1-\frac{1-\mu_2}{2}\Bigr)(b_1-b_2)
   =\frac{\mu_1-\mu_3}{2}(b_1-b_2),
\]
which proves \eqref{eq:three-tube-transition-speed}.
Along this orbit, formula~\eqref{eq:alpha-explicit} reduces to
\[
 \alpha(\xi)=\frac{b_1-b_2}
 {1+C\exp\bigl(-\tfrac12(1-\mu_2)(b_1-b_2)\xi\bigr)},\qquad C>0.
\]
It is increasing from $0$ to $b_1-b_2$; its first and second derivatives
are bounded and uniformly continuous, and its first derivative tends to
zero at both ends. Formula~\eqref{eq:ansatz-cd} therefore gives
nondecreasing traveling profiles with the asserted limits.
Their convergence is uniform across the three components, so it is
also convergence in the weighted $L^\infty$ norm.
\end{proof}

\subsection{Construction of propagating terraces}
\label{sec:cascade-construction}

We prove Theorem~\ref{thm:B} by lifting the three-tube waves of
Lemma~\ref{lem:three-tube-transition} to the partition. We then establish
the ordering of their speeds and determine the end states and extreme
speeds of the finite and bi-infinite terraces.
Fix a partition as in Theorem~\ref{thm:B} and use its notation.
Write $B_k:=\X\setminus A_k$. In the finite case put
$A_0:=\varnothing$, so $B_0=\X$.

\textbf{Scheme of the construction.}
For each $k$, group the tubes into $A_{k-1}$, $E_k$ and $B_k$,
with weights $a_{k-1}$, $\mu_k$ and $1-a_k$, respectively.
Apply Lemma~\ref{lem:three-tube-transition} with these weights and
$(b_1,b_2)=(a_{k-1},a_{k-1}-1)$.
Assigning each tube the profile of its group gives a wave
from $C_{k-1}$ to $C_k$: the integrals over $\X$ reduce to
the weighted sums of the three-tube model.
The speed formula~\eqref{eq:three-tube-transition-speed}
gives~\eqref{eq:vk-formula} and the strict ordering of successive
wave speeds, so the waves form a terrace.

\begin{proof}[Proof of Theorem~\ref{thm:B}]
We first construct the waves between consecutive plateaus, then show that
their speeds are strictly ordered, and finally determine the end states
and extreme speeds of the finite and bi-infinite terraces.
The argument treats $I=\{1,\ldots,N\}$ and $I=\mathbb Z$ together.

\begin{figure}[htbp]
\centering
\begin{tikzpicture}[x=1cm,y=1cm,>=stealth]

\def\L{-6}
\def\R{6}
\def\kcenl{-1}
\def\kcenr{1}

\draw (\L,2) -- (\R,2);
\draw (\L,1) -- (\R,1);
\draw (\L,0) -- (\R,0);
\draw (\L,-1) -- (\R,-1);
\draw (\L,-2) -- (\R,-2);

\draw (\L+1,2.5) -- (\L+1,-2.5);
\draw (\R-1,2.5) -- (\R-1,-2.5);

\draw[dashed] (\kcenl,1.0) -- (\kcenl,-1.0);
\draw[dashed] (\kcenr,1.0) -- (\kcenr,-1.0);

\node at (0,2.3) {$1$};
\node at (3,2.3) {$1$};
\node at (-3,2.3) {$1$};
\node at (\L+0.5,2.3) {$1$};
\node at (\R-0.5,2.3) {$0$};
\node at (\L+1.5,2.3) {$\dots$};
\node at (\R-1.5,2.3) {$\dots$};
\node at (\L+4.5,2.3) {$\dots$};
\node at (\R-4.5,2.3) {$\dots$};

\node at (0,-2.3) {$-1$};
\node at (3,-2.3) {$-1$};
\node at (-3,-2.3) {$-1$};
\node at (\L+0.5,-2.3) {$0$};
\node at (\R-0.5,-2.3) {$-1$};
\node at (\L+1.5,-2.3) {$\dots$};
\node at (\R-1.5,-2.3) {$\dots$};
\node at (\L+4.5,-2.3) {$\dots$};
\node at (\R-4.5,-2.3) {$\dots$};

\node at (-3,0.5) {$a_k$};
\node at (-3,-0.5) {$a_{k-1}$};

\node at (3,0.5) {$a_k-1$};
\node at (3,-0.5) {$a_{k-1}-1$};

\node at (0,0.5) {$a_k$};
\node at (0,-0.5) {$a_{k-1}-1$};

\node[left] at (\L+0.7,0.5) {$a_k$};
\node[left] at (\L+1.0,-0.5) {$a_{k-1}$};

\node[right] at (\R-1.0,0.5) {$a_k-1$};
\node[right] at (\R-1.0,-0.5) {$a_{k-1}-1$};

\draw[decorate,decoration={brace,amplitude=6pt}]
(\L+1.1,1.1) -- (\kcenr-0.1,1.1)
node[midway,above=6pt] {$A_{k}$};

\draw[decorate,decoration={brace,amplitude=6pt}]
(\kcenr+0.1,1.1) -- (\R-1.1,1.1)
node[midway,above=6pt] {$B_{k}$};

\draw[decorate,decoration={brace,mirror,amplitude=6pt}]
(\L+1.1,-1.1) -- (\kcenl-0.1,-1.1)
node[midway,below=6pt] {$A_{k-1}$};

\draw[decorate,decoration={brace,mirror,amplitude=6pt}]
(\kcenl+0.1,-1.1) -- (\R-1.1,-1.1)
node[midway,below=6pt] {$B_{k-1}$};

\node at (\L+0.5,1.6) {$\vdots$};
\node at (\R-0.5,1.6) {$\vdots$};
\node at (\L+0.5,-1.4) {$\vdots$};
\node at (\R-0.5,-1.4) {$\vdots$};
\node at (0,1.6) {$\vdots$};
\node at (0,-1.4) {$\vdots$};

\end{tikzpicture}
\caption{Structure of the infinite propagating terrace.
The figure illustrates the ordering of the traveling waves and the corresponding
states in the reduced three-tube model.}
\label{fig:terrace}
\end{figure}
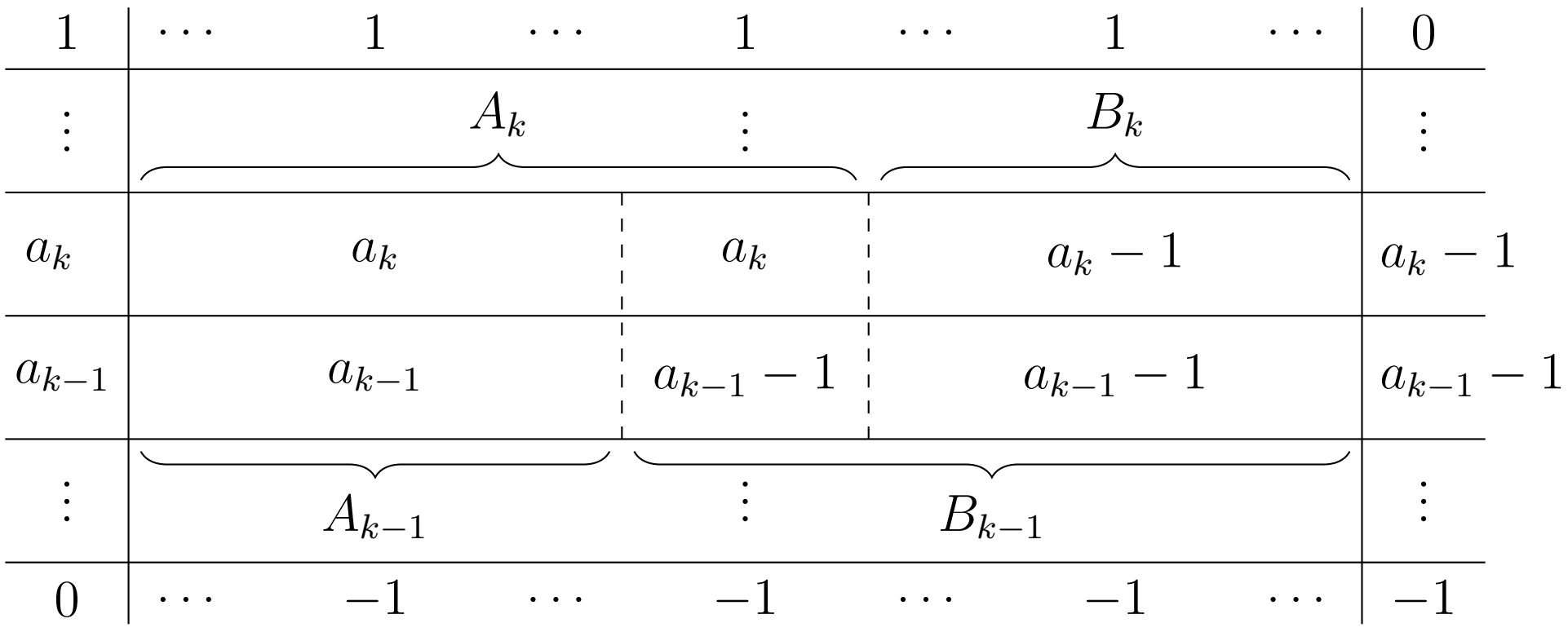

\emph{Step 1: Traveling waves between consecutive plateaus.}
Fix $k\in I$. The sets $A_{k-1}$, $E_k$ and $B_k$ form a partition of $\X$,
and their measures are $a_{k-1}$, $\mu_k$ and $1-a_k$. Here $0<\mu_k<1$: in
the finite case there are at least two sets $E_i$, and in the bi-infinite
case there are sets of positive measure on both sides of $k$. The first or
the third set may have measure zero, which Lemma~\ref{lem:three-tube-transition} allows.

Apply Lemma~\ref{lem:three-tube-transition} with the weights $a_{k-1}$, $\mu_k$, $1-a_k$ and
with $b_1=a_{k-1}$, $b_2=a_{k-1}-1$. Then $b_1-b_2=1$, and
\eqref{eq:a3-a4} gives $b_3=a_k$, $b_4=a_k-1$. So the three-tube model with
these weights has a traveling wave
$(\tilde c_1,\tilde c_2,\tilde c_3)(\xi)$ connecting
$(a_{k-1},\,a_{k-1}-1,\,a_{k-1}-1)$ to $(a_k,\,a_k,\,a_k-1)$. Let $v_k$ be
its speed. We lift this wave to $\X$ and obtain the wave $TW_k$: every tube
of a set gets the profile of the corresponding tube,
\begin{equation}\label{eq:3toX}
c_k(x,\xi):=
\begin{cases}
\tilde c_1(\xi),&x\in A_{k-1},\\
\tilde c_2(\xi),&x\in E_k,\\
\tilde c_3(\xi),&x\in B_k.
\end{cases}
\end{equation}

We check that $c(x,y,t):=c_k(x,y-v_kt)$ solves
\eqref{eq:intro-TFE-graphon}.
The equation at a tube $x$ involves the other tubes only through integrals
over $\X$. If a function $f$ on $\X$ takes the values $f_1$, $f_2$, $f_3$ on
the three sets, then
\begin{equation}\label{eq:three-sets-integral}
\int_\X f\,d\mu=a_{k-1}f_1+\mu_kf_2+(1-a_k)f_3,
\end{equation}
which is the weighted sum of the three-tube model. We use this twice.
First, $c$ is such a function, so its mean $\bar c$
in~\eqref{eq:intro-TFE-graphon-velocity-flux} is the mean of the three-tube
model~\eqref{eq:3-tubes-TFE-u}, and the velocity $u=\bar c-c$ of a tube is
the velocity of the corresponding tube. Second, fix $x$.
By~\eqref{eq:intro-TFE-graphon-velocity-flux}, the flux $w(x,x_2,y,t)$
depends only on the sets that contain $x$ and $x_2$, so the integrand of the
exchange term in~\eqref{eq:intro-TFE-graphon-concentration} is, as a
function of $x_2$, constant on each of the three sets, and it vanishes on
the set that contains $x$. Hence, by \eqref{eq:three-sets-integral}, the
exchange term is the right-hand side of the equation of the corresponding tube in
\eqref{eq:3-tubes-TFE-c-1}--\eqref{eq:3-tubes-TFE-c-3}. Therefore on each
of the three sets equation~\eqref{eq:intro-TFE-graphon-concentration} for $c$
is the equation of the corresponding tube, which the wave satisfies.

The limits of $c_k$ as $\xi\to-\infty$ are $a_{k-1}$ on $A_{k-1}$ and
$a_{k-1}-1$ on $E_k\cup B_k=B_{k-1}$, which is $C_{k-1}$. The limits as
$\xi\to+\infty$ are $a_k$ on $A_{k-1}\cup E_k=A_k$ and $a_k-1$ on $B_k$,
which is $C_k$.

For each fixed $k$, the profile has only three scalar component functions.
By the explicit construction in Lemma~\ref{lem:three-tube-transition}, these functions and
their first two derivatives are bounded and uniformly continuous.
Thus the lifted profile belongs to $\BUC^2(\R;L^\infty(\X,\mu))$.
The finite number of component limits also gives
\begin{equation}\label{eq:TW_k-1}
 C_{k-1}\xrightarrow{TW_k}C_k,\qquad
 \lim_{\xi\to-\infty}c_k(\cdot,\xi)=C_{k-1},\qquad
 \lim_{\xi\to+\infty}c_k(\cdot,\xi)=C_k
 \quad\text{in }L^\infty(\mu).
\end{equation}
Since every component is nondecreasing
between its two end values, the whole profile lies between
$C_{k-1}$ and $C_k$, and hence in $[-1,1]$.

\emph{Step 2: The waves form a terrace.}
Using~\eqref{eq:three-tube-transition-speed} with $b_1-b_2=1$ and
$a_k-a_{k-1}=\mu_k$, we obtain the speed
\begin{equation}\label{eq:vk-formula}
 v_k=\frac{a_{k-1}+a_k-1}{2},
\end{equation}
and the strict speed ordering:
\begin{equation*}
 v_{k+1}-v_k=\frac{a_{k+1}-a_{k-1}}{2}
           =\frac{\mu_k+\mu_{k+1}}{2}>0
           \qquad k,k+1\in I.
\end{equation*}

The end states match by construction, so the strict speed ordering
shows that the waves form a terrace.

\emph{Step 3: End states and extreme speeds.}
The limits of each wave are those of~\eqref{eq:TW_k-1}. For a finite
partition, $C_0=-1$ by convention, while $a_N=1$ and $A_N=\X$ modulo
a null set give $C_N=1$ in~\eqref{eq:Ck}.
Thus the terrace consists of $N$ waves and connects $-1$ to $1$.
By~\eqref{eq:vk-formula}, with $a_0=0$, $a_1=\mu_1$,
$a_{N-1}=1-\mu_N$ and $a_N=1$,
\[
 v_1=\tfrac12(\mu_1-1),\qquad v_N=\tfrac12(1-\mu_N),
\]
and hence
\[
 v_N-v_1=1-\tfrac12(\mu_1+\mu_N).
\]
This proves part~(i).

Let the partition be bi-infinite. The wave $TW_k$ has the end states
$g_k^-=C_{k-1}$ and $g_k^+=C_k$. Since $\sum_{i\in\Z}\mu_i=1$ and
$a_k=\sum_{i\le k}\mu_i$,
$a_k\to1$ as $k\to+\infty$ and $a_k\to0$ as $k\to-\infty$.
For every $1\le p<\infty$, by~\eqref{eq:Ck},
\begin{align*}
 \norm{C_k-1}_{L^p}^p
 &=a_k(1-a_k)^p+(1-a_k)(2-a_k)^p\longrightarrow0
 &&(k\to+\infty),\\
 \norm{C_k+1}_{L^p}^p
 &=a_k(1+a_k)^p+(1-a_k)a_k^p\longrightarrow0
 &&(k\to-\infty),
\end{align*}
so the terrace connects $-1$ to $1$ in the $L^p$ sense
(Definition~\ref{def:cascade}). This fails for $p=\infty$: since $0<a_k<1$,
both $A_k$ and $B_k$ have positive measure, and
$\norm{C_k-1}_{L^\infty}=2-a_k\to1$ as $k\to+\infty$,
$\norm{C_k+1}_{L^\infty}=1+a_k\to1$ as $k\to-\infty$. Finally,
\eqref{eq:vk-formula} and the limits of $a_k$ give
$v_k\to\pm\tfrac12$ as $k\to\pm\infty$.
This proves part~(ii) and completes the proof of Theorem~\ref{thm:B}.
\end{proof}

\begin{remark}[Explicit profile]\label{rem:TW_k-explicit}
In the proof above, Lemma~\ref{lem:three-tube-transition} is applied with $b_1-b_2=1$ and
$\mu_2=\mu_k$. By the ansatz~\eqref{eq:ansatz-cd} and the formula for
$\alpha$ at the end of the proof of Lemma~\ref{lem:three-tube-transition}, the
profile~\eqref{eq:3toX} of $TW_k$ is, up to a shift in $\xi=y-v_kt$,
\begin{equation*}
 c_k(x,\xi)=C_{k-1}(x)
 +\frac{\mu_k+\mathbbm{1}_{E_k}(x)}{1+\exp\bigl(-\tfrac12(1-\mu_k)\xi\bigr)} ,
\end{equation*}
where $\mathbbm{1}_{E_k}$ is the indicator of the set $E_k$.
\end{remark}

\subsection{Structure of propagating terraces}
\label{sec:cascade-properties}

\label{subsec:cascade-properties}
\label{subsec:cascade-speeds}
\label{subsec:cascade-intermediate}
\label{subsec:cascade-averages}
\label{subsec:cascade-staircase}
Here we collect the properties of the propagating terraces of
Theorem~\ref{thm:B} and say how we interpret them.
In \S\ref{sec:terrace-plateaus-speeds},
Lemma~\ref{lem:terrace-properties} lists the properties of the plateaus
and of the speeds, and
Remark~\ref{rem:terrace-interpretation} gives the interpretation of these
properties. In \S\ref{sec:terrace-staircases} we turn to the staircases
formed by the plateaus, for each tube and for the average over the tubes
(Definition~\ref{def:staircases}). Lemma~\ref{lem:limit-profiles} gives
their limits for small weights, and
Remark~\ref{rem:staircase-interpretation} the interpretation of these
limits.

\subsubsection{Plateaus and speeds}
\label{sec:terrace-plateaus-speeds}

\begin{lemma}[Properties of the terraces]\label{lem:terrace-properties}
Let $\{E_k\}_{k\in I}$, $a_k$, $C_k$ and $v_k$ be as in
Theorem~\ref{thm:B}, and let
$\bar C_k:=\int_\X C_k\,d\mu$ be the average of the plateau $C_k$ over
the tubes.
\begin{enumerate}[label=\textup{(\roman*)},itemsep=1pt,topsep=3pt]
\item \emph{Plateaus.} The average satisfies $\bar C_k=2a_k-1$. Moreover,
 $C_k=C_{k-1}+\mu_k$ outside $E_k$ and $C_k=C_{k-1}+1+\mu_k$ on $E_k$.
\item \emph{Speeds.} The speeds $v_k=\tfrac12(a_{k-1}+a_k-1)$ satisfy
 $\bar C_{k-1}+\mu_k=2v_k=\bar C_k-\mu_k$; in particular,
 $-\tfrac12<v_k<\tfrac12$.
\item \emph{Finite partitions.} If $I=\{1,\ldots,N\}$, the first and last
 waves have speeds $v_1=\tfrac12(\mu_1-1)$ and
 $v_N=\tfrac12(1-\mu_N)$, so that $v_N-v_1=1-\tfrac12(\mu_1+\mu_N)$.
 For $\X=\{1,\ldots,N\}$ and $E_k=\{k\}$ this is a terrace of the
 equivariant model with $N$ tubes of weights $\mu_1,\ldots,\mu_N$.
\item \emph{Bi-infinite partitions.} If $I=\Z$, the speeds satisfy
 $v_k\to\pm\tfrac12$ as $k\to\pm\infty$.
\item \emph{Intermediate concentrations.} If $I=\Z$, then
 \[
  C_{\mathrm{int}}^+:=\lim_{k\to+\infty}\essinf_{x\in\X}C_k(x)=0,
  \qquad
  C_{\mathrm{int}}^-:=\lim_{k\to-\infty}\esssup_{x\in\X}C_k(x)=0 ;
 \]
 we call $C_{\mathrm{int}}^\pm$ the intermediate concentrations near the
 end states $\pm1$.
\end{enumerate}
\end{lemma}

\begin{proof}
(i) By~\eqref{eq:Ck},
$\bar C_k=a_k\,\mu(A_k)+(a_k-1)\,\mu(B_k)=a_k^2-(1-a_k)^2=2a_k-1$.
Since $A_k=A_{k-1}\cup E_k$ and $a_k=a_{k-1}+\mu_k$, the difference
$C_k-C_{k-1}$ equals $\mu_k$ on $A_{k-1}$ and on $B_k$, and
$a_k-(a_{k-1}-1)=1+\mu_k$ on $E_k$.

(ii) By~\eqref{eq:vk-formula} and~(i),
$2v_k=a_{k-1}+a_k-1=\bar C_k-\mu_k=\bar C_{k-1}+\mu_k$. Since
$\bar C_{k-1}\ge-1$, $\bar C_k\le1$ and $\mu_k>0$, this gives
$-\tfrac12<v_k<\tfrac12$.

(iii) The formulas for the extreme speeds and their difference were
established in Step~3 of the proof of Theorem~\ref{thm:B}.
On $\X=\{1,\ldots,N\}$ with $E_k=\{k\}$, the integrals over
$\X$ in~\eqref{eq:intro-TFE-graphon} are the weighted sums of the model
with $N$ tubes.

(iv) The limiting speeds are given by Theorem~\ref{thm:B}(ii).

(v) For $k\in\Z$ both $A_k$ and $B_k$ have positive measure, so
$\essinf C_k=a_k-1$ and $\esssup C_k=a_k$ by~\eqref{eq:Ck}. The limits
of $a_k$ established in Step~3 of the proof of Theorem~\ref{thm:B} give the claim.
\end{proof}

\begin{remark}\label{rem:terrace-interpretation}
We interpret Lemma~\ref{lem:terrace-properties} as follows.
\begin{enumerate}[label=\textup{(\roman*)},itemsep=1pt,topsep=3pt]
\item \emph{Two groups of tubes.} On the plateau $C_k$ the tubes form two
 groups: the tubes of $A_k$, with concentration $a_k$, and the tubes of
 $B_k$, with concentration $a_k-1$. The wave $TW_k$ raises the
 concentration by $\mu_k$ in every tube and by $1$ more in the tubes of
 $E_k$: it moves the group $E_k$ from the lower group to the upper one.
\item \emph{Speeds and averages.} Twice the speed of $TW_k$ is the mean
 of the averages $\bar C_{k-1}$ and $\bar C_k$ of the two plateaus that
 it joins.
\item \emph{Finite partitions.} The mixing zone between the first and the
 last wave widens at the rate $v_N-v_1=1-\tfrac12(\mu_1+\mu_N)<1$.
\item \emph{Bi-infinite partitions.} The rays $y=v_kt$ accumulate at the
 rays $y=\pm\tfrac12t$, and the region between these two rays has
 width~$t$, corresponding to a spreading rate of~$1$.
\item \emph{Intermediate concentrations.} The term is taken
 from~\cite{Bakharev-et-al-2024}. There, for viscous fingering, the TFE
 estimate of the speed of the mixing zone is improved under the
 assumption that an intermediate concentration exists near the tip of
 the fingers. On a plateau $C_k$ with large $k$, the tubes of $A_k$, of
 total weight $a_k$ close to~$1$, have concentration close to~$1$, and
 the remaining tubes have concentration close to~$0$, not to~$-1$; the
 picture for $k\to-\infty$ is symmetric. This is also why the plateaus
 do not converge to the end states in $L^\infty(\mu)$ (Step~3 of the
 proof of Theorem~\ref{thm:B}).
\end{enumerate}
In all cases the speeds do not fix the shifts of the waves. Whether the
mixing zone of a solution of the Cauchy problem grows at these rates is not
known (see the discussion after Theorem~\ref{thm:B} in
Section~\ref{sec:model-main-results}).
\end{remark}

\begin{remark}
\label{rem:coarser-partitions}
Merge consecutive sets of the partition $\{E_k\}_{k\in I}$ into larger
sets, so that the new partition is again as in
Theorem~\ref{thm:B}. The plateaus of the new terrace are
among the plateaus $C_k$ of the old one and the states $\pm1$. By
\eqref{eq:vk-formula}, the new wave from $C_k$ to $C_l$, $k<l$, has speed
$\tfrac12(a_k+a_l-1)$; here $-1$ and $1$ count as plateaus with $a=0$
and $a=1$. For example, if only $E_k$ and $E_{k+1}$ are merged, the
waves $TW_k$ and $TW_{k+1}$ are replaced by one wave, of speed
$v_k+\tfrac12\mu_{k+1}=v_{k+1}-\tfrac12\mu_k$, and the other waves and
plateaus do not change. So the same model has terraces with fewer waves;
the model with $N$ tubes has terraces with $m$ waves for every
$2\le m\le N$.

If the initial data do not depend on $x$, uniqueness
(Theorem~\ref{thm:global}) preserves this property, so $u=w=0$ and
$c=\bar c$ satisfies the heat equation $\partial_t c=\partial_{yy}^2c$.
This equation admits no nonconstant bounded traveling waves, so no
propagating terrace connecting distinct states can form.
\end{remark}

\subsubsection{Staircases and the limit of small weights}
\label{sec:terrace-staircases}

We now look at a terrace in the variable $s=y/t$. In this variable the
wave $TW_k$ becomes, as $t\to\infty$, a jump at $s=v_k$: at the point
$y=st$ it tends to $C_{k-1}$ for every $s<v_k$ and to $C_k$ for every
$s>v_k$ (Definition~\ref{def:traveling-wave}). The \emph{staircase} of
the terrace is the piecewise constant function of $s$ with these jumps:
it equals the plateau $C_k$ between $v_k$ and $v_{k+1}$. It shows all
plateaus and all speeds of Theorem~\ref{thm:B} in one graph.

We use the staircases in two ways. First, they describe the terraces
with small weights. Such a terrace has many waves, and the staircases
have explicit limits (Lemma~\ref{lem:limit-profiles}): the linear
profile $2s$, $|s|<\tfrac12$, for the average over the tubes, and a
profile with one jump for each tube. Second, the
numerical solutions of Subsection~\ref{sec:examples} are compared with
the staircases. We do not prove that a solution of the Cauchy problem
approaches the staircase as $t\to\infty$ (see the discussion after
Theorem~\ref{thm:B} in Section~\ref{sec:model-main-results}).

We first define the staircases (Definition~\ref{def:staircases}) and
their limit profiles, then compare them in
Lemma~\ref{lem:limit-profiles}, and interpret the result in
Remark~\ref{rem:staircase-interpretation}. 
For similar descriptions of large-time solution profiles in terms of
intermediate states and propagation speeds,
see~\cite{fife-mcleod-1977,Iida-Lui-Ninomiya-2011,DGM-terraces-2014}.

\begin{definition}[Staircases]\label{def:staircases}
For a terrace from Theorem~\ref{thm:B} we define the following.
\begin{itemize}[itemsep=1pt,topsep=3pt]
\item The \emph{staircase in the tube} $x\in\X$ is the function
 $S_x:\R\to[-1,1]$ defined on the intervals between adjacent speeds by
 \[
  S_x(s):=C_k(x)\qquad\text{if }v_k\le s<v_{k+1},\quad k,k+1\in I.
 \]
 For a finite partition, complete this definition by $S_x(s):=-1$ for
 $s<v_1$ and $S_x(s):=1$ for $s\ge v_N$. For a bi-infinite partition,
 set $S_x(s):=-1$ for $s\le-\tfrac12$ and $S_x(s):=1$ for
 $s\ge\tfrac12$; Theorem~\ref{thm:B} ensures that the intervals $[v_k,v_{k+1})$
 cover $(-\tfrac12,\tfrac12)$.
\item The \emph{averaged staircase} is the average over the tubes,
 $S(s):=\int_\X S_x(s)\,d\mu(x)$.
\item The \emph{rank} of a tube $x\in E_j$ is $\rho(x):=a_j$.
\end{itemize}
\end{definition}

By Lemma~\ref{lem:terrace-properties}(i), the averaged staircase takes
the value $S(s)=2a_k-1$ for $v_k\le s<v_{k+1}$, so it has a jump of
height $2\mu_k$ at each $s=v_k$. In a tube $x\in E_j$, the staircase
$S_x$ has one large jump, of height $1+\mu_j$, at $s=v_j$:
by~\eqref{eq:Ck}, it takes the values $a_k-1$ before this jump and $a_k$
after it, so its other jumps have heights $\mu_k$. The rank $\rho(x)$
records the position of the tube in the terrace, and it determines the
limit profile of the tube.

\begin{figure}[t]
\centering
\includegraphics[width=\textwidth]{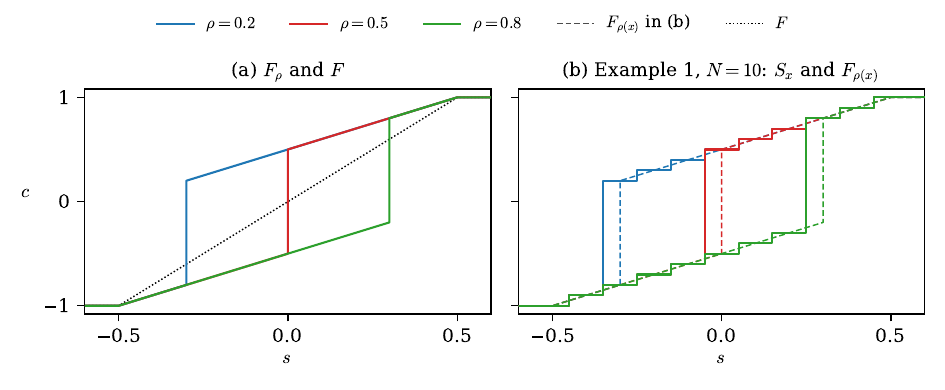}
\caption{(a)~The limit profiles $F_\rho$ of a single tube for
$\rho=0.2$, $0.5$ and $0.8$, and the limit $F$ of the average
(dotted). Outside the jump at $s=\rho-\tfrac12$, all $F_\rho$ lie on
the lines $c=s-\tfrac12$ and $c=s+\tfrac12$.
(b)~The staircases $S_x$ of Definition~\ref{def:staircases} in
Example~\ref{ex:equal-tubes} with $N=10$, for the tubes $x=2,5,8$ of
rank $\rho(x)=0.2$, $0.5$ and $0.8$ (solid), and the profiles
$F_{\rho(x)}$ (dashed). Their jumps are at distance $1/(2N)$, as in
Remark~\ref{rem:staircase-interpretation}(ii).}
\label{fig:tube-limit}
\end{figure}

\begin{figure}[t]
\centering
\includegraphics[width=\textwidth]{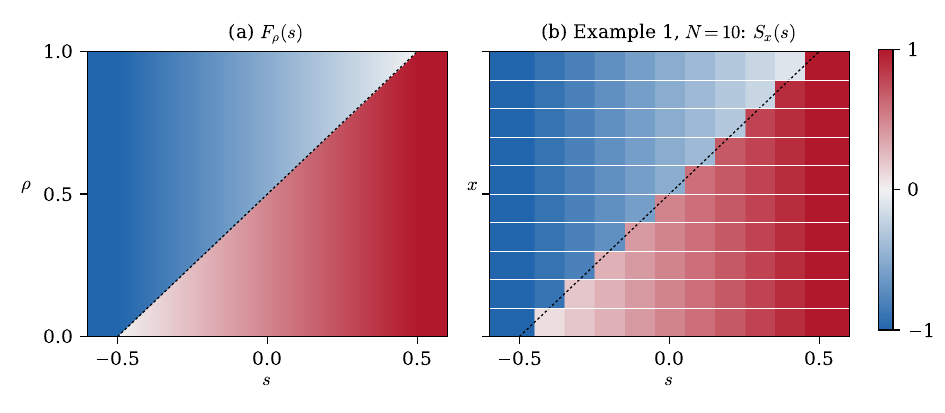}
\caption{The profiles of Figure~\ref{fig:tube-limit} as color maps,
with the colors of Figure~\ref{fig:example1}(d)--(f).
(a)~$F_\rho(s)$ over $(s,\rho)\in[-0.6,0.6]\times[0,1]$. The dashed
line $s=\rho-\tfrac12$ is the jump.
(b)~The staircases $S_x(s)$ of Example~\ref{ex:equal-tubes} with $N=10$,
on $\X=[0,1]$ with the Lebesgue measure: tube $i$ is the strip
$(i-1)/N<x\le i/N$. Each strip has its jump at $s=v_i$, where the
dashed line crosses its middle.}
\label{fig:tube-limit-map}
\end{figure}

For small weights the staircases are close to the following \emph{limit
profiles}. For $s\in\R$ and $0\le\rho\le1$ set
\begin{equation}\label{eq:limit-profiles}
 F(s):=
 \begin{cases}
 -1,&s\le-\tfrac12,\\
 2s,&-\tfrac12<s<\tfrac12,\\
 1,&s\ge\tfrac12,
 \end{cases}
 \qquad
 F_\rho(s):=
 \begin{cases}
 -1,&s<-\tfrac12,\\
 s-\tfrac12,&-\tfrac12\le s<\rho-\tfrac12,\\
 s+\tfrac12,&\rho-\tfrac12\le s<\tfrac12,\\
 1,&s\ge\tfrac12.
 \end{cases}
\end{equation}
The profile $F$ is linear between $s=-\tfrac12$ and $s=\tfrac12$. There
each $F_\rho$ lies on the lines $c=s-\tfrac12$ and $c=s+\tfrac12$ and
has one jump, of height~$1$, at $s=\rho-\tfrac12$
(Figures~\ref{fig:tube-limit}(a) and~\ref{fig:tube-limit-map}(a)).
Moreover $\int_0^1F_\rho(s)\,d\rho=F(s)$: for $|s|<\tfrac12$ this
equals $(s-\tfrac12)(\tfrac12-s)+(s+\tfrac12)^2=2s$.

\begin{lemma}[Limit of small weights]\label{lem:limit-profiles}
For a terrace from Theorem~\ref{thm:B}, let $\delta:=\sup_{k\in I}\mu_k$ be the
largest weight of the partition.
\begin{enumerate}[label=\textup{(\roman*)},itemsep=1pt,topsep=3pt]
\item \emph{Average over the tubes.} The averaged staircase satisfies
 \begin{equation}\label{eq:staircase-error}
  \sup_{s\in\R}|S(s)-F(s)|\le\delta .
 \end{equation}
\item \emph{Each tube.} For every $x\in\X$,
 \begin{equation}\label{eq:tube-L1-error}
  \int_\R\big|S_x(s)-F_{\rho(x)}(s)\big|\,ds
  \le\delta+\tfrac14\delta^2 ,
 \end{equation}
 and $|S_x(s)-F_{\rho(x)}(s)|\le\delta/2$ for all $s$ outside an
 interval of length at most $\delta/2$.
\end{enumerate}
Consequently, consider a sequence of such partitions with largest
weights $\delta_n\to0$, and let $S_n$, $S_{n,x}$ and $\rho_n$ be their
staircases and ranks. Then $S_n\to F$ uniformly on $\R$, and
$S_{n,x}\to F_\rho$ in $L^1(\R)$ for every $x\in\X$ such that
$\rho_n(x)\to\rho$.
\end{lemma}

\begin{proof}
Step~1 proves~(i), Step~2 proves~(ii), and Step~3 proves the convergence
along a sequence of partitions. Both bounds use the following relations
between the speeds and the numbers $a_k$: by
Lemma~\ref{lem:terrace-properties}(i),(ii),
\begin{equation}\label{eq:vk-ak}
 v_k=a_k-\tfrac12-\tfrac{\mu_k}2,
 \qquad
 v_{k+1}=a_k-\tfrac12+\tfrac{\mu_{k+1}}2 .
\end{equation}

\emph{Step 1: the average is close to $F$.}
Let $v_k\le s<v_{k+1}$. All these intervals lie in
$(-\tfrac12,\tfrac12)$, where $F(s)=2s$. By~\eqref{eq:vk-ak},
\[
 |S(s)-F(s)|=|2a_k-1-2s|
 \le\max\{\mu_k,\mu_{k+1}\}\le\delta.
\]
In the bi-infinite case $S=F$ outside this open interval.
For a finite partition with $N$ sets, the two remaining intervals
inside it are $(-\tfrac12,v_1)$ and $[v_N,\tfrac12)$.
There the errors are at most $\mu_1$ and $\mu_N$, respectively, since
$v_1=(\mu_1-1)/2$ and $v_N=(1-\mu_N)/2$.
Outside $[-\tfrac12,\tfrac12]$ the two functions agree.
This proves~\eqref{eq:staircase-error}.

\emph{Step 2: each tube is close to its limit profile.}
Let $x\in E_j$, so $\rho(x)=a_j$. By~\eqref{eq:vk-ak}, the jump of
$S_x$, at $v_j$, and the jump of $F_{a_j}$, at
$a_j-\frac12$, are at distance $\mu_j/2\le\delta/2$. Call $W$ the
interval $[v_j,a_j-\tfrac12)$ between them.

Let $s\in[v_k,v_{k+1})\setminus W$. If $k<j$, then $x\in B_k$ and
$s<v_j<a_j-\tfrac12$, so $S_x(s)=a_k-1$ and $F_{a_j}(s)=s-\tfrac12$.
If $k\ge j$, then $x\in A_k$ and $s\ge a_j-\tfrac12$, so
$S_x(s)=a_k$ and $F_{a_j}(s)=s+\tfrac12$. In both cases
\eqref{eq:vk-ak} gives
\[
 |S_x(s)-F_{a_j}(s)|=|a_k-\tfrac12-s|
 \le\max\{\mu_k,\mu_{k+1}\}/2\le\delta/2 .
\]
For a finite partition with $N$ sets, the intervals
$[-\tfrac12,v_1)$ and $[v_N,\tfrac12)$ remain. On the first,
$S_x=-1$ and $F_{a_j}(s)=s-\frac12\in[-1,-1+\frac{\mu_1}2)$, since
$v_1<a_1-\tfrac12\le a_j-\tfrac12$. On the second, outside $W$,
$S_x=1$ and $F_{a_j}(s)=s+\frac12\in[1-\frac{\mu_N}2,1)$.
Outside $[-\tfrac12,\tfrac12)$ both functions equal $\pm1$.
This proves the bound $\delta/2$ outside $W$.

On $W$ we have $S_x(s)=a_j$ and $F_{a_j}(s)=s-\tfrac12$, so the
difference is at most $1+\mu_j/2\le1+\delta/2$. The difference vanishes
outside $[-\tfrac12,\tfrac12)$. Hence
\[
 \int_\R|S_x-F_{a_j}|\,ds\le\frac\delta2\cdot1
 +\Big(1+\frac\delta2\Big)\frac\delta2=\delta+\frac{\delta^2}4 .
\]

\emph{Step 3: sequences of partitions.}
The uniform convergence $S_n\to F$ follows
from~\eqref{eq:staircase-error}. The profiles $F_\rho$ and $F_{\rho'}$
differ only between $\rho-\frac12$ and $\rho'-\frac12$, by exactly $1$,
so $\int_\R|F_\rho-F_{\rho'}|\,ds=|\rho-\rho'|$. With
\eqref{eq:tube-L1-error} this gives
\[
 \norm{S_{n,x}-F_\rho}_{L^1(\R)}
 \le\delta_n+\tfrac14\delta_n^2+|\rho_n(x)-\rho|\longrightarrow0
\]
whenever $\rho_n(x)\to\rho$.
\end{proof}

\begin{remark}\label{rem:staircase-interpretation}
We interpret Lemma~\ref{lem:limit-profiles} as follows.
\begin{enumerate}[label=\textup{(\roman*)},itemsep=1pt,topsep=3pt]
\item \emph{Average over the tubes.} For a terrace with small weights
 the averaged staircase $S(y/t)$ is close to the linear profile $2y/t$
 between the rays $y=\pm\tfrac12t$, whatever the partition; this
 corresponds to the spreading rate~$1$ of
 Remark~\ref{rem:terrace-interpretation}(iv).
\item \emph{Each tube.} For a terrace with small weights the staircase
 $S_x$ of a tube of rank $\rho$ is close to $F_\rho$: for
 $|s|<\tfrac12$ it follows the line $c=s-\tfrac12$ up to
 $s=\rho-\tfrac12$, jumps there by~$1$, and then follows the line
 $c=s+\tfrac12$. It is close in $L^1(\R)$ but not uniformly in~$s$: for
 $x\in E_j$ the jump of $S_x$, of height $1+\mu_j$, is at distance
 $\mu_j/2$ from the jump of $F_{\rho(x)}$, so
 $\sup_s|S_x(s)-F_{\rho(x)}(s)|>1$ for every partition
 (Figure~\ref{fig:tube-limit}(b)).
\end{enumerate}
Whether the profiles $F_\rho(y/t)$ are related to solutions of the model
with a continuum of tubes is a subject for future research.
\end{remark}

\subsection{Examples and numerical simulations}
\label{sec:examples}
\label{subsec:cascade-examples}

We illustrate the propagating terraces of Theorem~\ref{thm:B} with
two partitions: $N$ tubes of equal weight (\S\ref{sec:ex-equal}) and a
bi-infinite partition with geometric weights (\S\ref{sec:ex-geometric}).
For each partition we first list the \emph{predictions of the theory}:
the plateaus, speeds and staircases given by
Theorem~\ref{thm:B} and the lemmas of
\S\ref{sec:cascade-properties}, written out explicitly.
We then compare them with \emph{numerical
results}: solutions of the Cauchy problem for
\eqref{eq:intro-TFE-graphon} from simple initial data; for the
bi-infinite partition the computation is done with nine tubes, obtained
by merging the outer sets (Remark~\ref{rem:coarser-partitions}).
Tables~\ref{tab:example1} and~\ref{tab:example2} collect the predicted
and the computed values. In both examples we observe that there are
initial data for which the solution converges to a terrace whose
existence we proved in Theorem~\ref{thm:B}. The theory
does not say under which conditions this happens
(see the discussion after Theorem~\ref{thm:B} in
Section~\ref{sec:model-main-results}). It does not happen for all initial
data (Remark~\ref{rem:coarser-partitions}), and whether it is typical is
a subject for future research. The numerical
scheme, common to both examples, and the way the quantities are measured
are described in \S\ref{sec:ex-scheme}, where we also give the reference
to the code and the data.

\subsubsection{Finitely many tubes of equal weight}
\label{sec:ex-equal}

\begin{example}
\label{ex:equal-tubes}
Let $\X=\{1,\ldots,N\}$, $N\ge2$, with $\mu_k=1/N$ and $E_k=\{k\}$.
In this model every tube exchanges mass with every other tube at the
same rate. The theory predicts $N$ traveling waves $TW_1,\ldots,TW_N$
(Theorem~\ref{thm:B}(i)). They are described by three
sequences of numbers, $k=1,\ldots,N$:
\begin{align*}
 a_k&=\frac{k}{N}
  &&\text{concentration of the tubes $j\le k$ on the plateau $C_k$,
          see \eqref{eq:Ck};}\\
 v_k&=\frac{2k-N-1}{2N}
  &&\text{speeds of the traveling waves, see \eqref{eq:vk-formula};}\\
 \bar C_k&=\frac{2k}{N}-1
  &&\text{concentrations averaged over the tubes, see
          Lemma~\ref{lem:terrace-properties}(i).}
\end{align*}
\end{example}

\par\medskip\noindent\emph{Predictions of the theory.}
In the variable $s=y/t$ the terrace is described by its staircases
(\S\ref{sec:terrace-staircases}): the averaged staircase $S_N$ of
Definition~\ref{def:staircases} takes the value $\bar C_k$
between $v_k$ and $v_{k+1}$. The three formulas above give the following
properties of the plateaus, the speeds and the staircase.\nopagebreak
\begin{enumerate}[label=(\roman*),beginpenalty=10000]
\item \emph{Two groups of tubes.} By \eqref{eq:Ck}, on the plateau $C_k$
 the tubes $1,\ldots,k$ form the upper group, with concentration $a_k$,
 and the tubes $k+1,\ldots,N$ form the lower group, with concentration
 $a_k-1$. The wave $TW_k$ moves tube $k$ from the lower group to the
 upper one: its concentration jumps by $1+1/N$, while every other tube
 moves up by only $1/N$.
\item \emph{Speeds and the mixing zone.} The $N$ wave speeds are equally
 spaced with gap $1/N$. The first and last speeds are
 $-\tfrac12+\tfrac1{2N}$ and $\tfrac12-\tfrac1{2N}$, so the mixing zone
 between the first and the last wave grows at the rate
 $v_N-v_1=(N-1)/N$, which tends to the rate $1$ of
 Remark~\ref{rem:terrace-interpretation}(iv).
\item \emph{Limit of many tubes.} As $N\to\infty$ the staircase $S_N$
 converges uniformly to the limit profile $F$
 of~\eqref{eq:limit-profiles}: $\sup_s|S_N-F|=1/N$, so the bound of
 Lemma~\ref{lem:limit-profiles}(i) is attained, at the jumps $s=v_k$.
 A direct computation also gives $\int_\R|S_N-F|\,ds=1/(2N)$.
\end{enumerate}
For $N=2$ these formulas give $v_1=-\tfrac14$, $v_2=\tfrac14$ and the
intermediate state $C_1=(\tfrac12,-\tfrac12)$; exchanging the roles of
the two tubes gives $C_1=(-\tfrac12,\tfrac12)$. These are the two
propagating terraces of~\cite[Theorem~2.4]{two-tubes-2025-SIMA}, and
$v_2-v_1=\tfrac12$ is the growth rate of the mixing zone found there.

\begin{figure}[t]
\centering
\includegraphics[width=\textwidth]{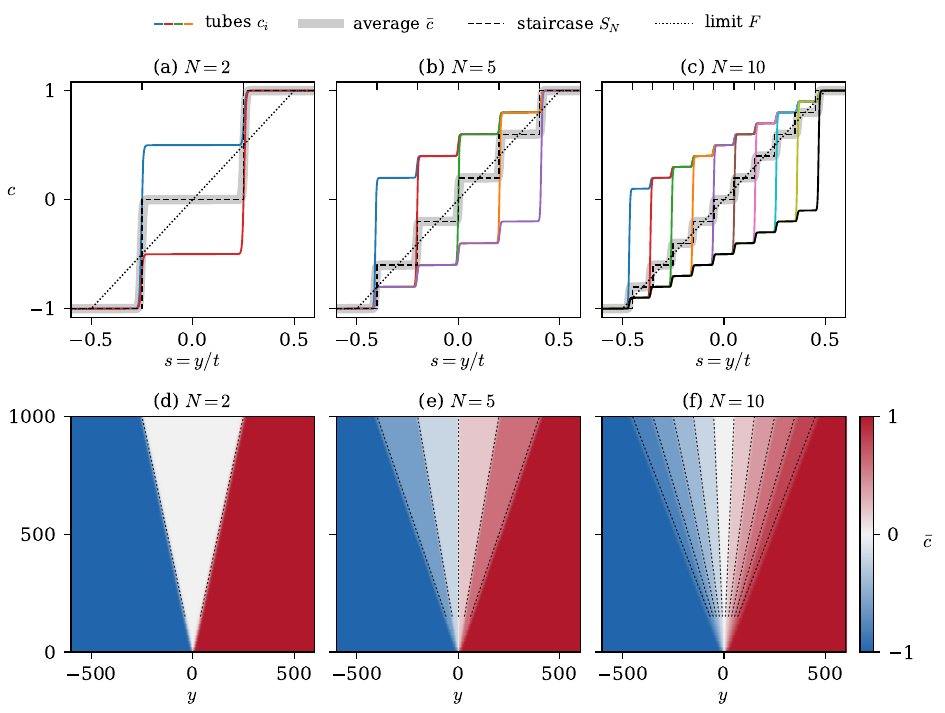}
\caption{Example~\ref{ex:equal-tubes} for $N=2$, $5$ and $10$ tubes.
(a)--(c): the solution at $t=1000$, plotted against $s=y/t$, with the
averaged staircase $S_N$ and the limit profile $F$
of~\eqref{eq:limit-profiles}. The ticks on the upper edge mark the
wave speeds $v_1,\ldots,v_N$. (d)--(f): the average $\bar c(y,t)$; the
dashed lines are the rays $y=v_kt$, drawn for $t\ge150$.}
\label{fig:example1}
\end{figure}

\par\medskip\noindent\emph{Numerical results.}
Figure~\ref{fig:example1} shows numerical solutions for $N=2,5,10$.
The initial data are $c_i(y,0)=\tanh\bigl((y-y_i)/2\bigr)$ with shifts
$y_i=2i-N-1$, $i=1,\ldots,N$.
In each case the solution forms $N$ waves with $N-1$ plateaus between
them, as predicted. The plateau values, the wave speeds and the growth
rates of the plateau lengths and of the mixing zone agree with (i)
and~(ii) up to the discretization error (Table~\ref{tab:example1}).
The order of the initial shifts decides which tube moves to the upper
group in which wave: here tube $k$ moves in wave $k$. Since all tubes are
interchangeable, any other order gives the same average. If the initial
data are equal in some tubes, these tubes stay equal for all $t$ by
symmetry and uniqueness (Theorem~\ref{thm:global}), so the terrace with
$N$ waves is not reached.
In the $(y,t)$ plane the waves follow the rays $y=v_kt$
(Figure~\ref{fig:example1}(d)--(f)). Each wave has a constant shift
from its ray, which the theory does not determine
(Remark~\ref{rem:terrace-interpretation}); this is the small offset of the
outer waves from the ticks in Figure~\ref{fig:example1}(a)--(c).
As for~(iii), the integral $\int_\R|\bar c(y,t)-S_N(y/t)|\,dy$ does not
grow in time, so in the variable $s=y/t$ the distance between the
average and the staircase $S_N$ decays like $1/t$. Accordingly, at
$t=1000$ the distance $\int_\R|\bar c(st,t)-F(s)|\,ds$ to the limit
profile is close to the value $1/(2N)$ of the staircase
(Table~\ref{tab:example1}). The measured quantities are defined in
\S\ref{sec:ex-scheme}.

\begin{table}[!htb]
\centering
\begin{tabular}{@{}llcccc@{}}
\hline
 & Quantity & Theory & $N=2$ & $N=5$ & $N=10$\\
\hline
(i) & error of the plateau values & $0$
 & $1.1\cdot10^{-5}$ & $1.5\cdot10^{-5}$ & $3.4\cdot10^{-5}$\\
(i) & growth rate of the plateau lengths & $1/N$
 & $0.500$ & $0.200$ & $0.100$\\
(ii) & error of the wave speeds & $0$
 & $1.1\cdot10^{-5}$ & $5.6\cdot10^{-6}$ & $7.0\cdot10^{-6}$\\
(ii) & growth rate of the mixing zone & $(N-1)/N$
 & $0.5000$ & $0.8000$ & $0.9000$\\
(iii) & $\int_\R|\bar c(st,t)-F(s)|\,ds$ at $t=1000$ & $1/(2N)$
 & $0.239$ & $0.093$ & $0.046$\\
\hline
\end{tabular}
\caption{Example~\ref{ex:equal-tubes}: predictions of the theory and
computed values; the quantities are defined in \S\ref{sec:ex-scheme}.
In the last row the value of the theory is that of the staircase $S_N$.}
\label{tab:example1}
\end{table}

\subsubsection{Infinitely many tubes with geometric weights}
\label{sec:ex-geometric}

\begin{example}
\label{ex:geometric}
Fix $q\in(0,1)$ and let $\X=\mathbb Z$, $E_k=\{k\}$, with
\[
 \mu_k=\frac{1-q}{1+q}\,q^{|k|},\qquad k\in\mathbb Z .
\]
The weights are positive and sum to one. The theory predicts infinitely
many traveling waves $TW_k$, $k\in\mathbb Z$, between the states $-1$
and $1$ (Theorem~\ref{thm:B}). As in
Example~\ref{ex:equal-tubes}, they are described by three sequences of
numbers, obtained by summing geometric series:
\begin{align*}
 a_k&=
 \begin{cases}
 q^{-k}/(1+q),&k\le0,\\
 1-q^{k+1}/(1+q),&k\ge0,
 \end{cases}
  &&\text{concentration of the tubes $j\le k$ on the plateau $C_k$;}\\
 v_k&=
 \begin{cases}
 -\tfrac12(1-q^{-k}),&k\le0,\\
 \tfrac12(1-q^k),&k\ge0,
 \end{cases}
  &&\text{speeds of the traveling waves;}\\
 \bar C_k&=2a_k-1
  &&\text{concentrations averaged over the tubes.}
\end{align*}
For $k=0$ the two lines of each formula give the same value.
\end{example}

\par
\begin{figure}[t]
\centering
\includegraphics[width=\textwidth]{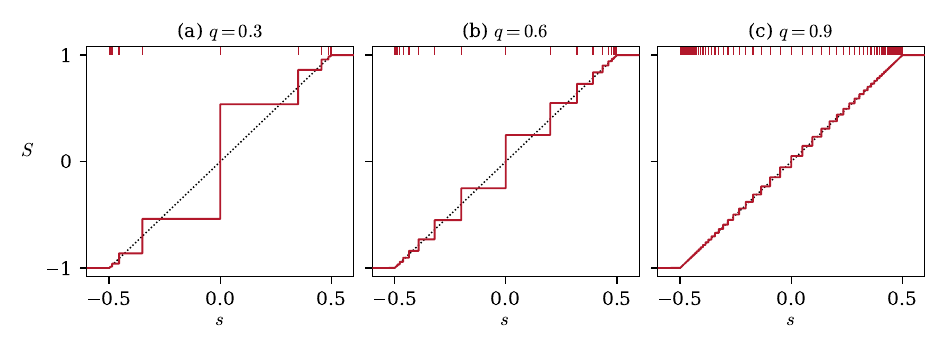}
\caption{The averaged staircase $S$ of Example~\ref{ex:geometric} (red)
for $q=0.3$, $0.6$ and $0.9$, and the limit profile $F$
of~\eqref{eq:limit-profiles} (dotted). The red ticks on the upper edge
mark the wave speeds $v_k$; they accumulate at $s=\pm\tfrac12$.}
\label{fig:example2-staircases}
\end{figure}

\medskip\noindent\emph{Predictions of the theory.}
Figure~\ref{fig:example2-staircases} shows the averaged staircase $S$ of
Definition~\ref{def:staircases} for $q=0.3$, $0.6$ and $0.9$.
Two properties are new compared with Example~\ref{ex:equal-tubes}: the
waves accumulate at $s=\pm\tfrac12$ (item~(ii)), and the plateaus tend to
the states $\pm1$ in $L^1(\mu)$ but not in $L^\infty(\mu)$
(item~(iii)).\nopagebreak
\begin{enumerate}[label=(\roman*),beginpenalty=10000]
\item \emph{The central wave.} The wave $TW_0$ is stationary, $v_0=0$.
 It moves the group $E_0$ of the largest weight $\mu_0=(1-q)/(1+q)$ to
 the upper group of tubes, and the average jumps across it from $-\mu_0$
 to~$\mu_0$.
\item \emph{Accumulation of waves.} For $k\ge0$ we have
 $\tfrac12-v_k=\tfrac12q^k$, and symmetrically for $k<0$. So the waves
 accumulate geometrically at $s=\pm\tfrac12$
 (Lemma~\ref{lem:terrace-properties}(iv)), and the mixing zone grows at
 the rate~$1$ of Remark~\ref{rem:terrace-interpretation}(iv), faster than
 the rate
 $(N-1)/N$ for $N$ tubes of equal weight.
\item \emph{Intermediate concentrations.} For $k\ge0$, on the plateau
 $C_k$ the tubes $j\le k$ have concentration $a_k$ and the tubes $j>k$
 have concentration $a_k-1=-q^{k+1}/(1+q)$, close to~$0$. Hence
 $\|C_k-1\|_{L^1(\mu)}=2q^{k+1}/(1+q)\to0$ as $k\to\infty$, while
 $\|C_k-1\|_{L^\infty(\mu)}>1$. This is the intermediate concentration
 $C_{\mathrm{int}}^+=0$ of Lemma~\ref{lem:terrace-properties}(v); the case
 $k\to-\infty$ is symmetric.
\item \emph{Limit $q\uparrow1$.} $\sup_s|S(s)-F(s)|=\mu_0=(1-q)/(1+q)$:
 the bound of Lemma~\ref{lem:limit-profiles}(i) is attained at the
 central jump $s=0$. So $S\to F$ uniformly as $q\uparrow1$
 (Figure~\ref{fig:example2-staircases}(c)).
\end{enumerate}
In terms of fingers, (iii) says that for large $k$ the tubes $j>k$ are
thin, of total weight $q^{k+1}/(1+q)$, and near the end $s=\tfrac12$ of
the mixing zone they carry concentration close to~$0$, not~$-1$, into
fluid of concentration close to~$1$. An intermediate concentration near
the tip of a finger is assumed in~\cite{Bakharev-et-al-2024} for viscous
fingers, to improve the TFE estimates of the speeds of the mixing zone;
here it follows from the formula for~$a_k$.

\par\medskip\noindent\emph{Numerical results.}
A bi-infinite terrace cannot be computed directly, so we take
$q=\tfrac12$ and merge the groups $E_k$ with $k\ge4$ into one tube, and
those with $k\le-4$ into another one
(Remark~\ref{rem:coarser-partitions}). This leaves nine tubes
$j=-4,\ldots,4$. By
Theorem~\ref{thm:B}, the plateaus $C_k$ with $-4\le k<4$
and the waves $TW_k$ with $|k|<4$ are the same as in the bi-infinite
terrace; only the two outer waves change. So the computation tests the
inner waves, for tubes of different weights, but not the limit
$k\to\pm\infty$.

\begin{figure}[t]
\centering
\includegraphics[width=\textwidth]{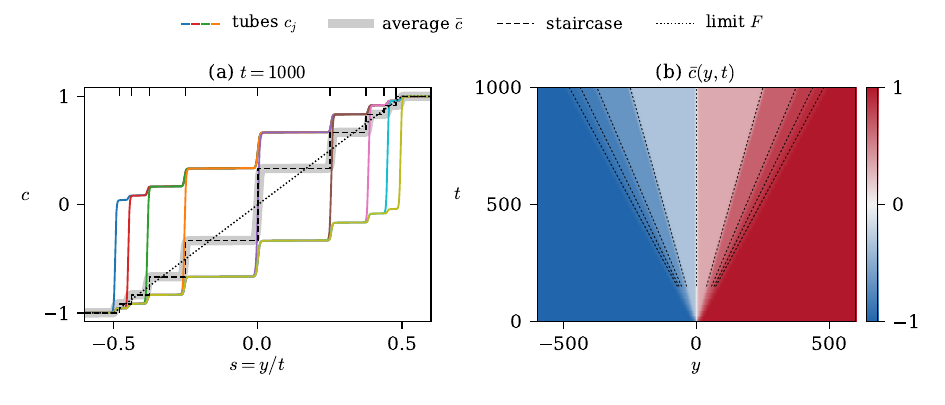}
\caption{Example~\ref{ex:geometric} for $q=\tfrac12$, truncated to nine
tubes. (a)~The solution at $t=1000$, plotted against $s=y/t$, with the
averaged staircase of the truncated partition and the limit profile $F$
of~\eqref{eq:limit-profiles}. The ticks on the upper edge mark the
wave speeds. (b)~The average $\bar c(y,t)$; the dashed lines are the rays
$y=v_kt$, drawn for $t\ge150$.}
\label{fig:example2}
\end{figure}

Figure~\ref{fig:example2} shows the solution, from initial data of the
same form as in Example~\ref{ex:equal-tubes} (\S\ref{sec:ex-scheme}), and
Table~\ref{tab:example2} lists the predicted and the computed values.
The solution forms nine waves with eight plateaus between them. The
central wave stays at $y=0$, as in~(i). The wave speeds agree with the
predicted ones up to ${4.6\cdot10^{-5}}$. From each wave to the next the
distance $\tfrac12-v_k$ is halved, up to the wave $k=3$, as in~(ii); the
outer wave $k=4$ stands for all the waves with $k\ge4$. The distance
between the first and the last wave grows at the rate $0.9584$. For the
truncated partition the theory gives $\tfrac{23}{24}=0.9583$, and for
the bi-infinite one the rate~$1$. In the middle of each plateau the
computed concentrations agree with $a_k$ and $a_k-1$ up to
${1.6\cdot10^{-4}}$, and the largest difference is on the outer
plateaus. On the plateau $C_3$ the lower group is one tube of weight
$\tfrac1{24}$, a thin finger. Its concentration is $-0.0416$, close
to~$0$, as predicted in~(iii) for the intermediate concentration
$C_{\mathrm{int}}^+=0$. Prediction~(iv) is not tested, since only one
value of $q$ is computed.

\begin{table}[!htb]
\centering
\begin{tabular}{ccccccc}
\hline
 & \multicolumn{2}{c}{speed of $TW_k$}
 & \multicolumn{2}{c}{upper group on $C_k$}
 & \multicolumn{2}{c}{lower group on $C_k$}\\
$k$ & theory, $v_k$ & computed & theory, $a_k$ & computed
 & theory, $a_k-1$ & computed\\
\hline
$0$ & $0$ & $0.00000$ & $0.66667$ & $0.66667$ & $-0.33333$ & $-0.33333$\\
$1$ & $0.25$ & $0.25000$ & $0.83333$ & $0.83334$ & $-0.16667$ & $-0.16665$\\
$2$ & $0.375$ & $0.37499$ & $0.91667$ & $0.91667$ & $-0.08333$ & $-0.08331$\\
$3$ & $0.4375$ & $0.43745$ & $0.95833$ & $0.95833$ & $-0.04167$ & $-0.04163$\\
$4$ & $0.47917$ & $0.47921$ & -- & -- & -- & --\\
\hline
\end{tabular}
\caption{Example~\ref{ex:geometric} for $q=\tfrac12$, truncated to nine
tubes: predictions of the theory and computed values for the waves
$TW_k$ and the plateaus $C_k$ with $k\ge0$; the quantities are defined
in \S\ref{sec:ex-scheme}. On $C_k$ the upper group consists of the tubes
$j\le k$ and the lower group of the tubes $j>k$. The wave $k=4$ is the
outer wave of the truncated partition. The waves and plateaus with $k<0$
are symmetric.}
\label{tab:example2}
\end{table}

\subsubsection{Numerical scheme}
\label{sec:ex-scheme}

\emph{The system.} For a partition into $N$ groups $E_i=\{i\}$ of
weights $\mu_i$, system~\eqref{eq:intro-TFE-graphon} takes the following
form for the concentrations $c_i(y,t)=c(i,y,t)$, $i=1,\ldots,N$:
\[
 \partial_t c_i+\partial_y(u_ic_i)-\partial_{yy}^2c_i=B_2(c)_i,\qquad
 u_i=\bar c-c_i,\qquad \bar c=\sum_{j=1}^N \mu_jc_j,
\]
\[
 B_2(c)_i=-\sum_{j=1}^N\mu_j\bigl(w_{ij}^+c_i+w_{ij}^-c_j\bigr),\qquad
 w_{ij}=\partial_yc_i-\partial_yc_j ,
\]
where $B_2$ is the exchange term defined in~\eqref{eq:B2}, here on
$\X=\{1,\ldots,N\}$.

\emph{Initial data and runs.} In both examples the initial data are
$c_i(y,0)=\tanh\bigl((y-y_i)/2\bigr)$, and the solution is computed up
to $t=1000$. In Example~\ref{ex:equal-tubes}, $N=2$, $5$, $10$, all
$\mu_i=1/N$ and $y_i=2i-N-1$. In Example~\ref{ex:geometric} the nine
tubes $j=-4,\ldots,4$ have the weights $\mu_j=\tfrac13\,2^{-|j|}$ for
$|j|\le3$ and $\mu_{\pm4}=\tfrac1{24}$, and the shifts $y_j=2j$; the two
outer waves then have the speeds $\pm\tfrac{23}{48}$.

\emph{Discretization in space.} We solve the system for
$y\in[-L,L]$, $L=1000$, with homogeneous Neumann conditions at $y=\pm L$. Up to
$t=1000$ the solution differs from $-1$ at $y=-L$, and from $1$ at
$y=L$, by less than $10^{-14}$, so the boundary does not influence the
waves. The grid is uniform with step $\Delta y=0.1$. The derivatives are
replaced by central differences, the transport term in flux
form~\cite[Section~I.7.2]{HundsdorferVerwer2003}. The exchange term
$B_2(c)_i$ is evaluated at each grid point with the upwind choice
in~\eqref{eq:intro-TFE-graphon-concentration}: the sign of $w_{ij}$ decides
whether $c_i$ or $c_j$ is carried between the tubes, as in the finite-volume derivation
of~\cite[Appendix~A]{two-tubes-2025-SIMA}.

\emph{Discretization in time.} Denote by $R(c)$ the discrete transport
and exchange terms and by $D$ the three-point approximation of
$\partial_{yy}^2$. One time step of length $\Delta t=0.02$ is
\[
 c^*=c^n+\Delta t\,R(c^n),\qquad
 (I-\Delta t\,D)\,c^{n+1}=c^n+\tfrac{\Delta t}2\bigl(R(c^n)+R(c^*)\bigr),
\]
that is, Heun's method for transport and exchange and the backward Euler
method for diffusion, a standard implicit-explicit
scheme~\cite[Section~IV.4]{HundsdorferVerwer2003}. Since $|u_i|\le2$,
the cell P\'eclet number $|u_i|\Delta y$ is at most $0.2$ and the
Courant number $|u_i|\Delta t/\Delta y$ is at most $0.4$.

\emph{Measured quantities.} The solution is stored every $25$ time
units, in single precision (about $10^{-7}$). The position $y_k(t)$ of
the wave $TW_k$ is the point where the average $\bar c(\cdot,t)$ crosses
the midpoint $a_{k-1}+a_k-1$ of its jump, found by linear interpolation.
The computed speed of the wave is $(y_k(1000)-y_k(500))/500$. The growth
rate of the mixing zone is measured in the same way, for the distance
between the first and the last wave. A point $y$ lies on the plateau
$C_k$ at time $t$ if $|c_i(y,t)-C_k(i)|<10^{-3}$ for every tube $i$,
where $C_k(i)$ is the value of $C_k$ in tube $i$. In all runs these
points form one interval, between the waves $TW_k$ and $TW_{k+1}$; the
growth rate of its length is also measured between $t=500$ and
$t=1000$. The error of the plateau values is the largest
$|c_i(y,t)-C_k(i)|$ over the middle half of the plateau at $t=1000$.
The errors in Table~\ref{tab:example1} and those quoted for
Example~\ref{ex:geometric} are the largest ones over all plateaus and
tubes, and over all waves. The computed concentrations in
Table~\ref{tab:example2} are the values at the middle of each plateau
at $t=1000$.

In Example~\ref{ex:equal-tubes} all $N-1$ plateaus are present from
$t=75$, $150$ and $275$ on, for $N=2$, $5$ and $10$. At $t=1000$ a
plateau covers about $88\%$, $83\%$ and $70\%$ of the distance between
its two waves; the rest is occupied by the waves. In its middle the
concentrations are constant in $y$ up to $10^{-6}$. In
Example~\ref{ex:geometric} all eight plateaus are present at $t=1000$;
the two central ones have length $216$ and the two outer ones only
$16$. These times and lengths depend on the tolerance $10^{-3}$; the
growth rates of the lengths do not. The integral
$\int_\R|\bar c(y,t)-S_N(y/t)|\,dy$ of Example~\ref{ex:equal-tubes} is
about $12.2$, $12.3$ and $17.6$ for $N=2$, $5$ and $10$, at each of the
times $t=250$, $500$ and $1000$.

\emph{Accuracy.} In the runs shown in Figures~\ref{fig:example1}
and~\ref{fig:example2} the computed
concentrations stay in $[-1,1]$ up to rounding errors
($3\cdot10^{-16}$), in agreement
with the maximum principle (Theorem~\ref{thm:mp}), and the total mass
$\int\bar c\,dy$ changes by less than $3\cdot10^{-12}$. For $N=5$ in
Example~\ref{ex:equal-tubes} we repeated the run with
$\Delta y=0.2$, $0.1$, $0.05$ and $\Delta t=0.2\,\Delta y$. The error
of the wave speeds decreases by a factor of about $4$ at each halving
($2.2\cdot10^{-5}$, $5.6\cdot10^{-6}$, $1.4\cdot10^{-6}$), and so does
the error of the plateau values
($6.1\cdot10^{-5}$, $1.5\cdot10^{-5}$, $3.8\cdot10^{-6}$);
$\bar c$
at $t=1000$ changes by less than $2\cdot10^{-4}$ from $\Delta y=0.1$ to
$\Delta y=0.05$. Formally the scheme is of first order in time, because
of the backward Euler part; the factor $4$ suggests that at these step
sizes the time error is negligible.

The code and the data of all runs are openly available on
GitHub~\cite{terrace-examples-2026}.

\appendix

\section{Solvability of the transverse flow on a graphon}
\label{app:graphon-flux}

\begin{proof}
Set $d_*:=\operatorname*{ess\,inf}_{x\in\X}d_K(x)$ and
$M_K:=\|K\|_{L^\infty(\mu\otimes\mu)}$, so that $0<d_*\le d_K\le M_K$
$\mu$-a.e.\ by~\eqref{cond:graphon-conductance}.
We first solve $\mathcal L_K\tilde{q}=g$ in $L^2_0(\mu)$ for $g\in L^2_0(\mu)$.
On $L^2(\mu)$ we write $\mathcal L_K=d_K(I-T)$, where
\[
(Tf)(x):=\frac{1}{d_K(x)}\int_\X K(x,x_2)f(x_2)\,d\mu(x_2).
\]
Since $K\in L^\infty\subset L^2(\mu\otimes\mu)$, the integral operator with
kernel $K$ is Hilbert--Schmidt, hence
compact~\cite[Theorem~2.4]{Knapp-ARA-2017};
multiplication by $1/d_K$ is bounded, so $T$ is compact on $L^2(\mu)$.

Fix $f\in L^2(\mu)$.
All integrals below are absolutely convergent because $K$ is bounded, $f\in
L^2(\mu)$, and $2|f(x_1)f(x_2)|\le |f(x_1)|^2+|f(x_2)|^2$, so Fubini's theorem
applies.
By symmetry of $K$ and Fubini's theorem, we obtain the energy identity
\begin{equation}
\begin{aligned}
\int_\X(\mathcal L_Kf)f\,d\mu
&=\int_{\X^2}K(x_1,x_2)\bigl(f(x_1)-f(x_2)\bigr)f(x_1)\,d\mu(x_1)\,d\mu(x_2)\\
&=\frac12\int_{\X^2}K(x_1,x_2)|f(x_1)-f(x_2)|^2\,d\mu(x_1)\,d\mu(x_2).
\end{aligned}
\label{eq:graphon-energy-identity}
\end{equation}
If $(I-T)f=0$, then $\mathcal L_Kf=0$, and~\eqref{eq:graphon-energy-identity}
with $K\ge0$ and~\eqref{eq:graphon-connected-functions} shows that $f$ is
constant.
Hence $\ker(I-T)=\operatorname{span}\{1\}$.
We identify the dual of the real Hilbert space $L^2(\mu)$ with $L^2(\mu)$ by
the Riesz representation, so that $T^*$ is the Hilbert adjoint of $T$.
By symmetry of $K$ and Fubini's theorem,
\[
(T^*h)(x)=\int_\X K(x,x_2)\frac{h(x_2)}{d_K(x_2)}\,d\mu(x_2),
\qquad\text{so}\qquad T^*d_K=d_K.
\]
By the Fredholm alternative~\cite[Theorem~6.6(d)]{Brezis-FA-2011},
$\dim\ker(I-T^*)=\dim\ker(I-T)=1$, hence
$\ker(I-T^*)=\operatorname{span}\{d_K\}$.
Then~\cite[Theorem~6.6(b)]{Brezis-FA-2011} gives
\[
\operatorname{Ran}(I-T)=\bigl(\ker(I-T^*)\bigr)^\perp
=\Bigl\{r\in L^2(\mu):\int_\X r\,d_K\,d\mu=0\Bigr\}.
\]
For $g\in L^2_0(\mu)$, the function $r:=g/d_K$ lies in $L^2(\mu)$ and
$\int_\X r\,d_K\,d\mu=\int_\X g\,d\mu=0$.
Thus there is $q\in L^2(\mu)$ with $(I-T)q=g/d_K$, that is,
$\mathcal L_Kq=g$; all solutions differ by constants, and
$\tilde{q}:=q-\int_\X q\,d\mu$ is the unique solution in $L^2_0(\mu)$.
The flux $w$ is then fixed by the first equation
in~\eqref{eq:graphon-transverse-flow}.
The space $L^2_0(\mu)$ is the kernel of the continuous functional
$f\mapsto\int_\X f\,d\mu$, hence a closed subspace of $L^2(\mu)$ and a Hilbert
space.
By~\eqref{eq:graphon-laplacian-spaces}, $\mathcal L_K:L^2_0(\mu)\to L^2_0(\mu)$
is a bounded bijection, so the bounded inverse
theorem~\cite[Corollary~2.7]{Brezis-FA-2011} gives
\begin{equation}
\|\tilde{q}\|_{L^2(\mu)}\le C_{K,2}\|g\|_{L^2(\mu)}.
\label{eq:graphon-L2-estimate}
\end{equation}

Now let $g\in L^\infty_0(\mu)$.
Since $\mu(\X)=1$, we have $g\in L^2_0(\mu)$ and
$\|g\|_{L^2(\mu)}\le\|g\|_{L^\infty(\mu)}$.
Rewriting $\mathcal L_K\tilde{q}=g$ gives the pointwise identity
\begin{equation}
\tilde{q}(x)=\frac{g(x)+\int_\X K(x,x_2)\tilde{q}(x_2)\,d\mu(x_2)}{d_K(x)}
\quad\text{for $\mu$-a.e.\ $x$}.
\label{eq:graphon-corrector-representation}
\end{equation}
Combining~\eqref{eq:graphon-corrector-representation} with Cauchy--Schwarz
and~\eqref{eq:graphon-L2-estimate} yields
\[
\|\tilde{q}\|_{L^\infty(\mu)}
\le\frac{\|g\|_{L^\infty(\mu)}+M_K\|\tilde{q}\|_{L^2(\mu)}}{d_*}
\le\frac{1+M_KC_{K,2}}{d_*}\|g\|_{L^\infty(\mu)},
\]
and $\|w\|_{L^\infty(\mu\otimes\mu)}\le2M_K\|\tilde{q}\|_{L^\infty(\mu)}$.
These estimates prove boundedness and continuous dependence in $L^\infty$.
Since the operators in~\eqref{eq:graphon-laplacian-spaces} agree on their common
domains, the equation $\mathcal L_K\tilde{q}=g$ now also holds in
$L^\infty_0(\mu)$.
Uniqueness follows from the $L^2$ uniqueness, since $L^\infty\subset L^2$ on
both probability spaces $(\X,\mu)$ and $(\X^2,\mu\otimes\mu)$; linearity follows
from the linear equations.
\end{proof}

\paragraph*{Acknowledgement}
The work of YP was supported by the Programa de Apoio a Novos Docentes of the
University of São Paulo (process 22.1.09345.01.2), by FAPESP grant
2026/07916-0 and by the National Council for Scientific and Technological
Development (CNPq), grant 403675/2025-1.
The work of ST was supported by FAPESP grant 2023/07076-4, by CNPq grants
404123/2023-6 and 403673/2025-9 and by a Bolsa de Produtividade em Pesquisa do
CNPq -- Nível C.

\paragraph*{AI statement}
In the preparation of this paper the authors used the generative AI tools
ChatGPT (OpenAI) and Claude (Anthropic). The tools were used in a literature search; to edit the text; and to write the codes for the numerical simulations and the
figures. The authors verified the simulation code. 

The authors take full responsibility for the content of the paper.

\addtocontents{toc}{\protect\setcounter{tocdepth}{-1}}
\addtocontents{toc}{\protect\setcounter{tocdepth}{3}}

\bibliographystyle{plain}

\end{document}